\documentclass[12pt,a4paper]{amsart}
\usepackage[T1]{fontenc}
\usepackage[utf8]{inputenc}
\usepackage{lmodern}
\usepackage{amsmath,amssymb,amsthm,mathtools}
\usepackage[a4paper,margin=2.6cm]{geometry}
\usepackage{microtype}
\usepackage{mathrsfs,esint,booktabs,array,enumitem,needspace}
\usepackage[colorlinks=true,linkcolor=black,citecolor=black,urlcolor=black,
            hyperfootnotes=false,unicode=true]{hyperref}
\usepackage{bookmark}
\hypersetup{
  pdftitle={Sharp dimension bounds for singular sets of stable solutions to fractional semilinear equations},
  pdfauthor={Yaqing Peng and Wenming Zou},
  pdfsubject={Interior estimates, higher integrability and the dimension of the singular set},
  pdfkeywords={fractional Laplacian, stable solutions, higher integrability, singular set}}
\bookmarksetup{numbered,open,openlevel=1}

\newtheorem{theorem}{Theorem}[section]

\newtheorem{lemma}[theorem]{Lemma}
\newtheorem{corollary}[theorem]{Corollary}
\theoremstyle{definition}
\newtheorem{definition}[theorem]{Definition}
\theoremstyle{remark}
\newtheorem{remark}[theorem]{Remark}

\theoremstyle{definition}

\setlist[enumerate,1]{label=\textup{(\roman*)},leftmargin=2.4em}
\allowdisplaybreaks[2]
\newcommand{\R}{\mathbb R}

\newcommand{\supp}{\operatorname{supp}}

\newcommand{\arxiv}[1]{\href{https://arxiv.org/abs/#1}{arXiv:#1}}

\newcommand{\proofstep}[1]{\par\addvspace{\medskipamount}\noindent
  \textit{#1}\enspace\ignorespaces}

\begin{document}

\title[Singular sets of stable solutions to fractional equations]
{Sharp dimension bounds for singular sets of\\
stable solutions to fractional semilinear equations}

\author{Yaqing Peng}

\author{Wenming Zou}


\begin{abstract}
Let $0<s<1$ and let $u$ be a stable energy solution of
$(-\Delta)^s u=f(u)$ in $\Omega\subset\mathbb R^n$.
Assume that $f:\mathbb R\to[0,+\infty]$ is nondecreasing and convex.
Write
\[
 S=\sup\{t:f(t)<+\infty\},\qquad
 \Sigma=\left\{x\in\Omega:
 \lim_{r\downarrow0}\operatorname*{ess\,sup}_{B_r(x)}u=S\right\}.
\]
We assume $f\in C^1((-\infty,S))$ and $u<S$ a.e. in $\Omega$.
If $S=+\infty$ or $\lim_{t\uparrow S}f(t)=+\infty$, we prove
\[
 x\in\Sigma\quad\Longrightarrow\quad
 \limsup_{r\downarrow0}r^{2s-n}\int_{B_r(x)}f'(u)\,dy
 \ge\varepsilon(n,s)>0 .
\]
Under the same endpoint condition, $f'(u)\in L^q_{\rm loc}$, $q\ge1$,
gives $\mathcal H^{n-2sq}(\Sigma)=0$ for $2sq<n$ and $\Sigma=\varnothing$
for $2sq\ge n$. We obtain explicit integrability exponents for $f(u)$ and $f'(u)$.

For $S=+\infty$ we prove sharp dimension bounds for two classes.
In the first, as $t\to\infty$, either $f'/f\to\beta\in(0,\infty)$
or $ff''/(f')^2\to1$ with $f$ eventually $C^2$.
In the second, $f(tz)/f(t)\to z^p$ for every $z>0$, with $p>1$.
The respective models are $e^t$ and $(t_+)^p$.
Let $k$ be the least dimension in which the corresponding logarithmic
or power singular solution is stable and has finite local energy.
Dimension reduction gives
\[
 \Sigma=\varnothing\quad(n<k),\qquad
 \dim_{\mathcal H}\Sigma\le n-k\quad(n\ge k).
\]
The models attain equality for every $n\ge k$. At $n=k$ their singular sets are locally finite.
We extend local finiteness under additional growth and variation assumptions.
For $s=1/2$ we find $k=9$ for $e^t$ and $k=12$ for $(t_+)^2$.
\end{abstract}

\maketitle

\section{Introduction}

Let $0<s<1$ and let $\Omega$ be a nonempty open subset of $\R^n$.
We consider stable weak solutions of
\begin{equation}\label{eq:problem}
 (-\Delta)^s u=f(u)\qquad\text{in }\Omega .
\end{equation}
No exterior boundary condition is prescribed. We impose stability only in $\Omega$.

\proofstep{The endpoint of the nonlinearity.}
Let $f:\mathbb R\to[0,+\infty]$ be nondecreasing and convex, finite somewhere.
Write
\[
 \operatorname{dom} f=\{t\in\mathbb R:f(t)<+\infty\},
\]
\begin{equation*}\tag{S}\label{eq:endpoint}
\ S=S_f:=\sup\operatorname{dom} f
          =\inf\{t\in\mathbb R:f(t)=+\infty\}\ .
\end{equation*}
Here $\inf\varnothing=+\infty$. Thus $-\infty<S\le+\infty$ and
$\operatorname{int}(\operatorname{dom}f)=(-\infty,S)$.
We assume
\[
 f\in C^1_{\mathrm{loc}}((-\infty,S)),\qquad
 u<S\quad\text{a.e. in }\Omega .
\]
For $S<\infty$ we adopt the convention
$f(S)=f(S-)$ and $f(t)=+\infty$ for $t>S$.
The value at $S$ does not enter \eqref{eq:problem}.
We use $f(S-)$ and $f'(S-)$ for the two limits as $t\uparrow S$,
also when $S=+\infty$.

Equivalently, with the following convention for the extended left derivative,
\[
 f'_-(t)=
 \begin{cases}
 f'(t),&t<S,\\
 f'(S-),&t=S<+\infty,\\
 +\infty,&t>S,
 \end{cases}
 \qquad
 S_f=\inf\{t\in\mathbb R:f'_-(t)=+\infty\}.
\]
Indeed $f'_-$ is finite at every $t<S$ and infinite at every $t>S$.
For finite $S$, the limit $f'(S-)$ may be finite or infinite.
For $p>0$ the following examples distinguish the two limits.
\[
\begin{array}{lccc}
\toprule
 f(t)\ \text{on }(-\infty,S)&S& f(S-)&f'(S-)\\
\midrule
 e^t &+\infty&+\infty&+\infty\\
 (1-t)^{-p} &1&+\infty&+\infty\\
 e^{t/2}\ (t\le0),\quad 2-\sqrt{1-t}\ (0<t<1)&1&2&+\infty\\
 e^t\ \text{restricted to }t<1&1&e&e\\
\bottomrule
\end{array}
\]
In the third row both pieces have value $1$ and slope $1/2$ at the junction.
The last row illustrates the role of the prescribed domain.

\proofstep{Two questions.}
Let $u^\sharp$ be the representative defined below by averages of the Poisson extension.
By Lemma~\ref{lem:rep}, $u^\sharp\le S$ everywhere.
As explained in Remark~\ref{pr:esssup}, the singular set defined in the abstract satisfies
\[
 \Sigma(u)=\{x\in\Omega:u^\sharp(x)=S\}.
\]
For $S=+\infty$ this is the set of points where $u$ is locally unbounded.
For $S<+\infty$ it is the contact set. In both cases we ask when a point
lies outside $\Sigma(u)$ and how large $\Sigma(u)$ can be.

For $B_{2r}(x)\Subset\Omega$, testing stability with
$\phi((\,\cdot-x)/r)$, $\phi\in C_c^\infty(B_2)$, $\phi=1$ in $B_1$, gives
\[
 D(r,x):=r^{2s-n}\int_{B_r(x)} f'(u)\,dy
 \le [\phi]^2_{\dot H^s(\mathbb R^n)}.
\]
Theorem~\ref{thm:eps} gives a lower bound at singular points if
$S=+\infty$ or $f(S-)=+\infty$. More precisely,
\[
 \limsup_{r\downarrow0}D(r,x)<\varepsilon_{n,s}
 \quad\Longrightarrow\quad
 \operatorname*{ess\,sup}_{B_\rho(x)}u<S
 \quad\text{for some }\rho>0 .
\]
Only balls centered at $x$ enter this hypothesis.
Together with higher integrability, this yields the Hausdorff estimates
in Theorem~\ref{thm:dimension}. For two classes of reactions,
Theorem~\ref{mo:main} gives sharp bounds by dimension reduction.

\subsection{Related results}

For the Laplacian, Cabr\'e, Figalli, Ros-Oton and Serra \cite{cfrs}
proved interior regularity up to dimension nine.
Figalli and Franceschini \cite{ff} related regularity to the density of $f'(u)$.
They also derived dimension bounds from nonlinear tests in the stability inequality.
The exponent $q_f$ in \eqref{hi:def} is theirs.
We adapt their pointwise criterion and test functions to the extension problem.

For the half-Laplacian, Cabr\'e and Sanz-Perela \cite{csp}
proved a universal interior H\"older estimate through dimension four.
Xiao \cite[Theorem~1.1]{xiao} obtained the optimal dimension condition for general $s$.
We use his estimate for locally bounded solutions when $S=+\infty$.
His weak Dirichlet result \cite[Theorem~9.5]{xiao} assumes a boundary modulus
for the exterior datum. We apply the interior estimate to the approximations
of Theorem~\ref{thm:approx} on balls compactly contained in $\Omega$.
Our approximation argument builds on Sanz-Perela \cite{sanz}.

For $f(t)=e^t$, Ros-Oton \cite{ro} studied the stability threshold of the logarithmic solution.
Hyder and Yang proved a monotonicity formula \cite[Theorem~1.3]{hyclass}
and the dimension bound $n-10s$ \cite[Theorem~1.1]{hyder}.
They asked whether the Hardy threshold gives a better bound.
Theorem~\ref{mo:main} gives the corresponding integer bound
in the energy class of Definition~\ref{def:class}.
Our assumption includes the interaction of each interior ball with its exterior.
In \cite{hyder} the fractional seminorm is taken over $\Omega\times\Omega$,
with a separate weighted $L^1$ assumption at infinity.

For powers, D\'avila, Dupaigne and Wei \cite{ddw} proved a monotonicity
formula and a nonexistence theorem for stable homogeneous solutions.
For nonnegative stable solutions, Peng and Zou \cite{peng} obtained
the bound $n-2s(p+1)/(p-1)$ in the supercritical case considered there.
On the common class of solutions, Theorem~\ref{mo:main}(iii) improves
this bound and allows regularly varying reactions.

\subsection{Notation and assumptions}\label{sec:setting}
Let $n\ge1$, $0<s<1$, and let $\Omega\subset\mathbb R^n$ be open. Write
\[
 d=2s,\qquad a=1-d,\qquad D_w=n+1+a,\qquad
 L=(-\Delta)^s,\qquad \widehat{Lu}(\xi)=|\xi|^d\widehat u(\xi).
\]
We use the unitary Fourier transform. For each ball $D\Subset\Omega$, set
\begin{align}
 Q_D&=\mathbb R^{2n}\setminus(D^c\times D^c),\qquad
 c_{n,s}=\frac{d\,2^{d-1}\Gamma((n+d)/2)}{\pi^{n/2}\Gamma(1-s)},\notag\\
 \mathcal E_D(v,w)&=\frac{c_{n,s}}2
 \iint_{Q_D}\frac{(v(x)-v(y))(w(x)-w(y))}{|x-y|^{n+d}}\,dx\,dy,
 \qquad [v]_D^2=\mathcal E_D(v,v).
 \label{eq:form}
\end{align}
Put $\mathcal E=\mathcal E_{\mathbb R^n}$. For $\phi=0$ a.e.\ on $D^c$,
\[
 \mathcal E(v,\phi)=\mathcal E_D(v,\phi),\qquad
 [\phi]_{\dot H^s}^2=[\phi]_D^2
 =\int_{\mathbb R^n}|\xi|^{2s}|\widehat\phi(\xi)|^2\,d\xi
\]
whenever the energies are finite. We use the spaces
\begin{align*}
 L_s^1(\mathbb R^n)&=\left\{v:\|v\|_{L_s^1}:=
 \int_{\mathbb R^n}\frac{|v(y)|}{(1+|y|)^{n+d}}\,dy<\infty\right\},\\
 H_D^s&=\{v:\|v\|_{H_D^s}^2:=\|v\|_{L^2(D)}^2+[v]_D^2<\infty\},\\
 H_{D,0}^s&=\{v\in H_D^s:v=0\ \text{a.e.\ on }D^c\}.
\end{align*}
For $\beta>0$, $H^\beta(D)$ carries the restriction norm
\[
 \|v\|_{H^\beta(D)}
 =\inf_{w|_D=v}\|(1+|\xi|^2)^{\beta/2}\widehat w\|_{L^2(\mathbb R^n)}.
\]

\begin{definition}[Stable energy solution]\label{def:class}
Let $S=S_f$ be given by \eqref{eq:endpoint}. In particular,
\[
 S_f=\sup\{t:f(t)<+\infty\},\qquad
 f\ge0,\quad f'\ge0,\quad f\in C^1_{\rm loc}((-\infty,S)),\quad
 f\ \text{convex}.
\]
Write $h=f(u)$. We say that $(u,f)\in\mathcal S_s(\Omega)$
if, for every ball $D\Subset\Omega$,
\[
 u\in H_D^s\cap L_s^1(\mathbb R^n),\qquad
 u<S\ \text{a.e.\ in }\Omega,\qquad
 h,f'(u)\in L^1_{\rm loc}(\Omega),
\]
and, for every $\phi\in C_c^\infty(\Omega)$,
\begin{equation}\label{eq:weak}
 \mathcal E(u,\phi)=\int_\Omega f(u)\phi\,dx,\qquad
 \int_\Omega f'(u)\phi^2\,dx\le[\phi]^2_{\dot H^s}.
\end{equation}
\end{definition}

The solution may change sign. Exterior values may exceed $S$.
When we write $\lambda f$ with $\lambda\ge0$, we keep the same interval
$(-\infty,S)$, including when $\lambda=0$.
By the interaction term in $[u]_D$, every such solution satisfies
\[
 \int_{\mathbb R^n}\frac{|u(y)|^2}{(1+|y|)^{n+2s}}\,dy<\infty .
\]
Indeed $|u(y)|^2\le2|u(x)-u(y)|^2+2|u(x)|^2$ and
$|x-y|\le C_D(1+|y|)$ for $x\in D$. Integrate in $x\in D$ and then in $y$.

Let $X=(y,t)\in\mathbb R^{n+1}$. We denote by $B_r(x)$ the ball in
$\mathbb R^n$ and by $\mathcal B_r(x)$ the ball centered at $(x,0)$ in
$\mathbb R^{n+1}$. Set
\[
 \mathcal B_r^+(x)=\mathcal B_r(x)\cap\{t>0\},\quad
 d\mu=t^a\,dy\,dt,\quad d\widetilde\mu=|t|^a\,dy\,dt.
\]
We omit the center for concentric balls. Write
\[
 \Delta_a=\Delta+a t^{-1}\partial_t,\qquad
 \partial_\nu^a U=-\lim_{t\downarrow0}t^a\partial_tU,\qquad
 \kappa_s=2^{1-2s}\frac{\Gamma(1-s)}{\Gamma(s)}.
\]
The Poisson extension is given by
\begin{equation}\label{eq:poisson}
 U(x,t)=(P_{s,t}*u)(x),\qquad
 P_{s,t}(y)=p_{n,s}\frac{t^d}{(|y|^2+t^2)^{(n+d)/2}},\qquad
 p_{n,s}=\frac{\Gamma((n+d)/2)}{\pi^{n/2}\Gamma(s)}.
\end{equation}
Thus $\int P_{s,t}=1$, $\Delta_a U=0$ for $t>0$ and $\partial_\nu^a U=\kappa_s h$
in $\Omega$ in the weak sense. More precisely, for $B_R\Subset\Omega$,
$U\in H^1(\mathcal B_R^+,d\mu)$ and
\begin{equation}\label{eq:ext}
 \begin{aligned}
 \int_{\mathcal B_R^+}\nabla U\cdot\nabla\zeta\,d\mu
     &=\kappa_s\int_{B_R}h\zeta_0\,dx,\\
 \kappa_s\int_{B_R}f'(u)\zeta_0^2\,dx
     &\le\int_{\mathcal B_R^+}|\nabla\zeta|^2\,d\mu,
 \end{aligned}
 \qquad \zeta_0=\zeta(\cdot,0).
\end{equation}
Here $\zeta\in C_c^\infty(\mathcal B_R^+\cup B_R)$ may meet the flat boundary.
We justify \eqref{eq:ext} for the above energy class in Lemma~\ref{lem:weak_extension}.

With $\fint_E g\,d\mu=\mu(E)^{-1}\int_E g\,d\mu$, put
\[
 A_r(U;x)=\fint_{\mathcal B_r^+(x)}U\,d\mu,\qquad
 O_r(U;x)=\fint_{\mathcal B_r^+(x)}|U-A_r(U;x)|\,d\mu .
\]
We often write $A_r(x)$ and $O_r(x)$. By Lemma~\ref{lem:rep} below,
the limit $u^\sharp(x)=\lim_{r\downarrow0}A_r(U;x)$ exists at every $x\in\Omega$.
Define
\begin{equation}\label{eq:regset}
 \operatorname{Reg}(u)=\{x\in\Omega:u^\sharp(x)<S\},\qquad
 \Sigma=\Sigma(u)=\{x\in\Omega:u^\sharp(x)=S\}.
\end{equation}

\subsection{Interior estimates and the regular set}

\begin{theorem}[Interior Sobolev estimate]\label{thm:sob}
Let $(u,f)\in\mathcal S_s(B_1)$, $U=P_{s,t}*u$ and $h=f(u)$.
Let $s<\gamma<\min\{2s,1\}$. Then, for $0<r<R\le1$,
\begin{equation}\label{so:main}
 \|u\|_{H^{s+\gamma}(B_r)}
 +\|h\|_{H^{\gamma-s}(B_r)}
 \le C(n,s,\gamma,r,R)\int_{\mathcal B_R^+}|U|\,d\mu .
\end{equation}
Here we use the restriction norm on $H^\sigma(B_r)$.
\end{theorem}

For $B_r(x)\Subset\Omega$ and $M>0$, write
\[
 D(r,x)=r^{d-n}\int_{B_r(x)} f'(u)\,dy,\qquad
 Q_r(x)=A_r(x)+M O_r(x).
\]
\begin{theorem}\label{thm:eps}
Let $(u,f)\in\mathcal S_s(\Omega)$.
\begin{enumerate}
\item There exist $M,\lambda_0>0$, depending only on $n,s$, such that
\[
 B_r(x)\Subset\Omega,\quad Q_r(x)<S,\quad r^d f'(Q_r(x))<\lambda_0
 \quad\Longrightarrow\quad u^\sharp(x)\le Q_r(x).
\]
Moreover, $\operatorname{Reg}(u)$ is open. For every nonempty $K\Subset\operatorname{Reg}(u)$,
\[
 -\infty<\inf_K u^\sharp\le \sup_K u^\sharp<S.
\]
We have $u^\sharp\in C^\alpha_{\mathrm{loc}}(\operatorname{Reg}(u))$ for every
$0<\alpha<\min\{1,d\}$.
\item If $S=\infty$, there exists $\varepsilon_\infty=\varepsilon_\infty(n,s)>0$ such that
\[
 \limsup_{r\downarrow0}D(r,x)<\varepsilon_\infty
 \quad\Longrightarrow\quad u\in L^\infty(B_\rho(x))\quad\text{for some }\rho>0.
\]
\item Let $S<\infty$ and $0<\sigma<d$.
There exists $\varepsilon_\sigma=\varepsilon(n,s,\sigma)>0$ such that
\[
 x\in\Sigma(u),\qquad \limsup_{r\downarrow0}D(r,x)<\varepsilon_\sigma
 \quad\Longrightarrow\quad
 0\le S-u^\sharp(y)\le C|y-x|^{d-\sigma}\quad\text{in }B_\rho(x)
\]
for some $C,\rho>0$.
\item Let $S<\infty$ and $f(S-)=+\infty$. There exists
$\varepsilon_*=\varepsilon_*(n,s)>0$ such that
\[
 \limsup_{r\downarrow0}D(r,x)<\varepsilon_*
 \quad\Longrightarrow\quad
 \operatorname*{ess\,sup}_{B_\rho(x)}u\le S-\eta
 \quad\text{for some }\rho,\eta>0.
\]
\end{enumerate}
\end{theorem}

By Lemma~\ref{lem:rep} and Theorem~\ref{thm:eps}(i),
\[
 u^\sharp(x)=\lim_{r\downarrow0}\operatorname*{ess\,sup}_{B_r(x)}u
 \qquad(x\in\Omega).
\]
See Remark~\ref{pr:esssup} for the proof.
Thus \eqref{eq:regset} agrees with the definition in the abstract,
\[
 \Sigma(u)=\left\{x\in\Omega:
 \lim_{r\downarrow0}\operatorname*{ess\,sup}_{B_r(x)}u=S\right\}.
\]

\subsection{Higher integrability and Hausdorff measure}

\begin{theorem}[Higher integrability]\label{thm:high}
Let $(u,f)\in\mathcal S_s(\Omega)$.
Write
\[
 \delta_*=\min\{2s,1\}-s,\qquad
 \ell_*=
 \begin{cases}
  2n/(n-2\delta_*),&2\delta_*<n,\\
  +\infty,&2\delta_*\ge n.
 \end{cases}
\]
Then $f(u)\in L^\ell_{\mathrm{loc}}(\Omega)$ for $1\le\ell<\ell_*$.

Assume in addition that $f(S-)=+\infty$ and, for some $b_0<S$,
\[
 f\in C^2((b_0,S)),\qquad f,f'>0\quad\text{on }(b_0,S).
\]
If $f'$ is bounded, then $S=+\infty$ and $u,f(u),f'(u)$ are locally bounded.
In this case put $q_f=p_{\rm src}=+\infty$.

If $f'(S-)=+\infty$, choose $b>b_0$ with $\min\{f(b),f'(b)\}>1$. Set
\begin{equation}\label{hi:def}
 J(t)=\int_b^t\sqrt{\frac{f''(z)}{f(z)}}\,dz,\qquad
 q_f=1+2\liminf_{t\uparrow S}
          \frac{\log f(t)+J(t)}{\log f'(t)} .
\end{equation}
Then
\[
 f'(u)\in L^q_{\mathrm{loc}}(\Omega)\quad (1\le q<q_f).
\]
For $q_f=1$ we have $f'(u)\in L^1_{\mathrm{loc}}(\Omega)$ by stability.
If $f'(S-)=+\infty$ and $q_f>1$, define $v(t)$ for $f'(t)>2f'(b)$ by
\begin{equation}\label{hi:half}
 v(t)=\min\{z\in[b,t]: f'(z)=\tfrac12 f'(t)\}.
\end{equation}
Then $f(u)\in L^\ell_{\mathrm{loc}}(\Omega)$ also for $1\le\ell<p_{\rm src}$, where
\begin{equation}\label{hi:src}
 p_{\rm src}=1+\liminf_{t\uparrow S}
    \frac{\log f'(t)+\log f(v(t))+2J(t)}{\log f(t)} .
\end{equation}
\end{theorem}

\begin{theorem}[Hausdorff measure and dimension]\label{thm:dimension}
Let $(u,f)\in\mathcal S_s(\Omega)$. Assume either $S=+\infty$,
or $S<+\infty$ and $f(S-)=+\infty$. If
$f'(u)\in L^q_{\mathrm{loc}}(\Omega)$ for some $1\le q<\infty$, then
\begin{equation}\label{di:strong}
 \begin{cases}
 \mathcal H^{\,n-2sq}(\Sigma)=0,&2sq<n,\\
 \Sigma=\varnothing,&2sq\ge n .
 \end{cases}
\end{equation}
In particular, if $q_f$ is defined as in Theorem~\ref{thm:high},
\begin{equation}\label{di:qf}
 \begin{cases}
 \dim_{\mathcal H}\Sigma\le n-2sq_f,&2sq_f\le n,\\
 \Sigma=\varnothing,&2sq_f>n .
 \end{cases}
\end{equation}
If $q_f=1$, \eqref{di:strong} holds with $q=1$.
\end{theorem}

\subsection{Integer codimension and local finiteness}

We next assume $S=+\infty$. For real $k>d=2s$ and $0<\alpha<k-d$, let
\begin{align*}
 A_{k,s}&=2^d\frac{\Gamma(k/2)\Gamma(1+s)}{\Gamma((k-d)/2)},\qquad
 H_{k,s}=2^d\left(\frac{\Gamma((k+d)/4)}{\Gamma((k-d)/4)}\right)^2,\\
 K_{k,s}(\alpha)&=
 2^d\frac{\Gamma((k-\alpha)/2)\Gamma((\alpha+d)/2)}
 {\Gamma(\alpha/2)\Gamma((k-\alpha-d)/2)} .
\end{align*}
For $p>1$, put $\alpha=d/(p-1)$ and
\begin{align}
 m_s&=\min\{k\in\mathbb N:k>d,\ A_{k,s}\le H_{k,s}\},\nonumber\\
 N_{s,p}&=\min\{k\in\mathbb N:k>d+2\alpha,\ pK_{k,s}(\alpha)\le H_{k,s}\}.
 \label{mo:dimensions}
\end{align}
Here $m_s$ and $N_{s,p}$ are integers. Both minima exist. Indeed, $\Gamma(z+c)/\Gamma(z)\sim z^c$ gives
$A_{k,s}+K_{k,s}(\alpha)=O(k^s)$ and $H_{k,s}\asymp k^{2s}$.

\begin{theorem}\label{mo:main}
Let $(u,f)\in\mathcal S_s(\Omega)$ with $S=+\infty$.
Write $\Sigma=\Sigma(u)$.
\begin{enumerate}
\item If $n<m_s$, then $u\in C^\eta_{\mathrm{loc}}(\Omega)$ for some $\eta=\eta(n,s)>0$.
\item Suppose $f,f'>0$ on a right half-line. Assume that one of the following limits holds as $t\to\infty$.
\begin{equation}
 \begin{aligned}
 &f'(t)/f(t)\to\beta\in(0,\infty),\\
 &f\in C^2((T,\infty))\ \text{for some }T,\qquad
 \tau(t):=f(t)f''(t)/f'(t)^2\to1 .
 \end{aligned}\label{mo:exp-cond}
\end{equation}
Then
\[
 f(u),f'(u)\in L^q_{\mathrm{loc}}(\Omega)\quad(1\le q<5),\qquad
 \dim_{\mathcal H}\Sigma\le n-m_s\quad(n\ge m_s).
\]
Suppose $n=m_s$ and $f'/f\to\beta\in(0,\infty)$. If, for some large $T$,
\begin{equation}
 F(t)=\int_T^t f(z)\,dz,\qquad
 \operatorname{Var}_{[T,\infty)}(F/f)<\infty,\label{mo:expBV}
\end{equation}
then $\Sigma$ is locally finite.
\item Suppose $f>0$ near $+\infty$ and
\begin{equation}
 \lim_{t\to\infty}\frac{f(tz)}{f(t)}=z^p\quad(z>0),\qquad p>1 .
 \label{mo:rv-cond}
\end{equation}
Set $\gamma_*=p+\sqrt{p(p-1)}$. Then
\begin{align}
 f'(u)&\in L^q_{\mathrm{loc}}(\Omega)
 &&\left(1\le q<\frac{p+2\gamma_*-1}{p-1}\right),\nonumber\\
 f(u)&\in L^\ell_{\mathrm{loc}}(\Omega)
 &&\left(1\le \ell<\frac{p+2\gamma_*-1}{p}\right).
 \label{mo:power-int}
\end{align}
Moreover,
\[
 \Sigma=\varnothing\quad(n<N_{s,p}),\qquad
 \dim_{\mathcal H}\Sigma\le n-N_{s,p}\quad(n\ge N_{s,p}).
\]
If $n=N_{s,p}$ and, for some large $T$,
\begin{equation}
 F(t)=\int_0^t f(z)\,dz,\qquad
 \operatorname{Var}_{[T,\infty)}\left(\frac{tf(t)}{F(t)}\right)<\infty,
 \label{mo:powBV}
\end{equation}
then $\Sigma$ is locally finite.
\end{enumerate}
Here $\operatorname{Var}$ denotes total variation on the indicated interval. Local finiteness means
$\#(K\cap\Sigma)<\infty$ for every compact $K\subset\Omega$.
\end{theorem}

\begin{remark}
Let $n_*(s)>2s$ solve $A_{n_*,s}=H_{n_*,s}$, as in the question following
\cite[Theorem~1.1]{hyder}. Then
\[
 m_s=\lceil n_*(s)\rceil .
\]
Indeed, put $z=(k-2s)/4>0$, $\psi=\Gamma'/\Gamma$. We have
\begin{align*}
 R(z)&=\frac{H_{k,s}}{A_{k,s}}
 =\frac{\Gamma(z+s)^2\Gamma(2z)}
 {\Gamma(z)^2\Gamma(2z+s)\Gamma(1+s)},\\
 (\log R)'(z)
 &=2\int_0^s\big(\psi'(z+t)-\psi'(2z+t)\big)\,dt>0,
\end{align*}
since $\psi'(x)=\sum_{j=0}^\infty(x+j)^{-2}$ decreases on $(0,\infty)$.
Also $\Gamma(x)\sim 1/x$ at zero and $\Gamma(x+s)/\Gamma(x)\sim x^s$
at infinity. Hence $R(0+)=0$ and $R(+\infty)=+\infty$.
This proves uniqueness and the ceiling formula, including the equality case.
\end{remark}

\begin{corollary}\label{cor:half}
Let $s=1/2$, $(u,f)\in\mathcal S_{1/2}(\Omega)$
and $S=+\infty$. Then the following statements hold.

\begin{enumerate}
\item If $n\le8$, then $\Sigma(u)=\emptyset.$

\item Assume that $f$ satisfies \eqref{mo:exp-cond}.
If $n\ge9$, then  $\dim_{\mathcal H}\Sigma(u)\le n-9.$

Moreover, if
\[
\lim_{t\to+\infty}\frac{f'(t)}{f(t)}
=\beta\in(0,+\infty)
\]
and \eqref{mo:expBV} holds, then
$\Sigma(u)$ is locally finite for $n=9$.

\item Assume that $f$ satisfies \eqref{mo:rv-cond}
with $p=2$. Then
\[
\begin{cases}
\Sigma(u)=\emptyset,& n\le11,\\[1mm]
\dim_{\mathcal H}\Sigma(u)\le n-12,& n\ge12.
\end{cases}
\]
Moreover, if \eqref{mo:powBV} holds, then
$\Sigma(u)$ is locally finite for $n=12$.
\end{enumerate}
\end{corollary}

\begin{proof}
As shown in Section~\ref{mo:half}, $m_{1/2}=9, N_{1/2,2}=12.$
The conclusion follows from Theorem~\ref{mo:main}.
\end{proof}

For $f(t)=e^t$ and $f(t)=(t_+)^p$ we have equality in the dimension estimates of
Theorem~\ref{mo:main}\,\textup{(ii), (iii)}.
In the whole space, take $k=m_s$ or $k=N_{s,p}$, respectively. For $n\ge k$ write $x=(x',x'')\in\R^k\times\R^{n-k}$.
The corresponding stable solutions are
\[
 u(x)=\log A_{k,s}-2s\log|x'|,\qquad
 u(x)=K_{k,s}(\alpha)^{1/(p-1)}|x'|^{-\alpha},
 \qquad \alpha=\frac{2s}{p-1}.
\]
In either case $\Sigma(u)=\{0\}\times\R^{n-k}$.
We verify the energy condition and stability in Section~\ref{mo:profiles}.

The exponent $q_f$ in \eqref{hi:def} gives a lower bound for integrability.
It need not be the largest exponent in a fixed dimension.
For example, for $f(t)=e^t$, we have $J(t)=t-b$ and $q_f=5$.
For $s=1/2$ and $n\le8$, Theorem~\ref{mo:main}\,\textup{(i)}
gives $e^u\in L^\infty_{\rm loc}(\Omega)$.

\subsection{Outline of the proofs}

We first prove a local approximation theorem.
For each ball $D\Subset\Omega$, we construct a sequence
of locally bounded stable solutions $u_j$ such that
\[
(-\Delta)^s u_j=\lambda_j f(u_j)
\quad\text{in }D,\qquad
\lambda_j=1-\frac1j,
\]
and
\[
u_j\uparrow u\quad\text{a.e.},\qquad
u_j\to u\quad\text{in }H_D^s.
\]
This allows us to derive a priori estimates for locally
bounded stable solutions and then pass to the limit.

A key ingredient is the interior Sobolev estimate
in Theorem~\ref{thm:sob}. More precisely, for
\[
s<\gamma<\min\{2s,1\},
\]
we prove that
\[
\|u\|_{H^{s+\gamma}(B_{1/2})}
+\|f(u)\|_{H^{\gamma-s}(B_{1/2})}
\le C\int_{\mathcal B_1^+}|U|\,d\mu,
\]
where $U$ is the Poisson extension of $u$.
The constant $C$ depends only on $n$, $s$ and $\gamma$.
This estimate is used to prove the compactness theorem
even when the nonlinearities vary with the solutions.

To prove the $\varepsilon$-regularity theorem,
we first establish a decay estimate for the mean
oscillation of $U$. The proof is by contradiction
and uses the compactness theorem.
By iteration, we obtain a pointwise upper bound for
$u^\sharp$. We then treat separately the cases
$S=+\infty$ and $S<+\infty$.

For the higher integrability estimates, we use suitable
test functions in the equation and in the stability
inequality for the extension problem.
Combining these estimates with the
$\varepsilon$-regularity theorem, we obtain the
Hausdorff dimension estimates in
Theorem~\ref{thm:dimension}.

Finally, to prove Theorem~\ref{mo:main}, we use
blow-up arguments and dimension reduction.
Under \eqref{mo:exp-cond} or \eqref{mo:rv-cond},
the rescaled equations converge to
\[
(-\Delta)^s w=e^w
\quad\text{or}\quad
(-\Delta)^s w=(w_+)^p
\quad\text{in }\mathbb R^n.
\]
We also prove that singular points are preserved
under the blow-up process.
The dimension estimates then follow from monotonicity
formulas, the fractional Hardy inequality and
dimension reduction.

\subsection{Organization of the paper}

The paper is organized as follows.
In Section~2, we collect some preliminary results
on the extension problem.
In Section~3, we prove the local approximation theorem.
Section~4 is devoted to the proof of
Theorem~\ref{thm:sob}.
In Section~5, we establish the compactness and
closedness of stable solutions.
We prove Theorems~\ref{thm:eps}, \ref{thm:high}
and \ref{thm:dimension} in Sections~6, 7 and 8,
respectively.
Finally, in Section~9, we prove Theorem~\ref{mo:main}
and discuss the sharpness of the dimension estimates.


\section{Preliminaries on the extension problem}\label{pr:sec}

We shall need two facts about the Poisson extension $U=P_{s,t}*u$.
First, for concentric balls $B_r\Subset B_R\Subset\Omega$,
\[
 \int_{B_r} \bigl(|u-c|+f(u)\bigr)\,dx
 \le C_{n,s,r,R}\int_{\mathcal B_R^+}|U-c|\,d\mu
 \qquad(c\in\mathbb R).
\]
This is Lemma~\ref{lem:local_L1}. We use it in Section~\ref{sec:sob}
to prove the interior Sobolev estimate. In Section~\ref{ep:sec} we take $c$ to be the
weighted mean of $U$ to estimate the oscillation of the trace.

Second, we need a value of $u$ at every point, including singular points.
In Lemma~\ref{lem:rep} we prove that
\[
 u^\sharp(x)=\lim_{r\downarrow0}\fint_{\mathcal B_r^+(x)}U\,d\mu
\]
exists everywhere and defines a lower semicontinuous representative of $u$.

For $n>2s$ we split $U$ into two terms. On a smaller half-ball we have
\[
 U=Z+H,\qquad
 \partial_\nu^a Z=\kappa_s f(u),\qquad \partial_\nu^a H=0
 \quad\text{on the base}.
\]
We construct $Z$ from $f(u)$ in Lemma~\ref{lem:decomposition}.
The even reflection of $H$ solves a homogeneous equation in a full ball.
This is why we first prove interior estimates for weighted harmonic functions.
For $n\le 2s$ we lift the equation to dimension two.

All nested balls in this section are concentric unless otherwise stated.
Throughout this section, $d=2s$, $a=1-d$ and $d\mu=t^a\,dx\,dt$.
For the two assertions above we only need
\[
 \begin{gathered}
 u\in H_D^s\cap L_s^1(\mathbb R^n)\quad(D\Subset\Omega\text{ a ball}),
 \qquad u<S\quad\text{a.e. in }\Omega,\\
 0\le h=f(u)\in L^1_{\rm loc}(\Omega),\qquad
 \mathcal E(u,\phi)=\int_\Omega h\phi\,dx
 \quad(\phi\in C_c^\infty(\Omega)).
 \end{gathered}
\]
Stability is needed only to transfer the stability inequality to the
extension or to a higher dimension. At the end of the section we explain
how Theorem~\ref{thm:eps}(i) identifies the singular set for stable solutions.

\subsection{The extension problem and stability}

The usual energy identity for the Poisson extension applies to data in
$H^s(\mathbb R^n)$. Here $[u]_D<\infty$ for interior balls $D$, but $u$ need not belong to
$H^s(\mathbb R^n)$.
We therefore treat the interior and exterior data separately.

\begin{lemma}[Weak extension formula]\label{lem:weak_extension}
Let $B_R\Subset D\Subset\Omega$ be balls and let $u\in H_D^s\cap L_s^1(\mathbb R^n)$.
Then $U=P_{s,t}*u$ belongs to $H^1(\mathcal B_R^+,d\mu)$ and has trace $u$
on $B_R$. For $\Phi\in C_c^\infty(\mathcal B_R^+\cup B_R)$ and
$\phi=\Phi(\cdot,0)$,
\begin{equation}\label{pr:pair}
 \int_{\mathcal B_R^+}\nabla U\cdot\nabla\Phi\,d\mu
 =\kappa_s\mathcal E(u,\phi).
\end{equation}
Suppose in addition that $Lu=h$ weakly in $D$, with $h\in L^1_{\rm loc}(D)$.
Then
\[
 \int_{\mathcal B_R^+}\nabla U\cdot\nabla\Phi\,d\mu
 =\kappa_s\int_{B_R}h\phi\,dx
\]
for every $\Phi\in H^1(\mathcal B_R^+,d\mu)\cap L^\infty(\mathcal B_R^+)$
supported in a compact subset of $\mathcal B_R^+\cup B_R$.
Here $\phi$ denotes its trace. If $h=f(u)$ and $u$ is stable in $D$, then
\[
 \kappa_s\int_{B_R}f'(u)\phi^2\,dx
 \le\int_{\mathcal B_R^+}|\nabla\Phi|^2\,d\mu .
\]
\end{lemma}

\begin{proof}
\proofstep{Step 1. Interior data.}
Take $\chi\in C_c^\infty(D)$ with $0\le\chi\le1$ and
$\chi=1$ near $\overline B_R$. Write
\[
 v=\chi u,\qquad w=(1-\chi)u,\qquad
 U=P_{s,t}*v+P_{s,t}*w.
\]
For $x,y\in D$,
\[
 |v(x)-v(y)|\le |u(x)-u(y)|
       +C_\chi|u(y)|\min\{1,|x-y|\}.
\]
Since $0<d<2$ and $\delta=\operatorname{dist}(\supp\chi,D^c)>0$,
\begin{align*}
 [v]_{\dot H^s}^2
 &\le C[u]_D^2+C_\chi\|u\|_{L^2(D)}^2
 \left(\int_0^\infty\frac{\min\{1,\rho^2\}}{\rho^{1+d}}\,d\rho
       +\int_\delta^\infty\rho^{-1-d}\,d\rho\right)<\infty.
\end{align*}
Thus $v\in H^s(\mathbb R^n)$. The extension theorem \cite{cs} gives
\[
 \int_{\mathbb R^{n+1}_+}|\nabla(P_{s,t}*v)|^2\,d\mu
 =\kappa_s[v]_{\dot H^s}^2,
\]
\[
 \|P_{s,t}*v\|_2\le\|v\|_2,\quad
 P_{s,t}*v\to v\ \text{in }L^2\quad(t\downarrow0).
\]
Let $\Phi$ be smooth as in the lemma. Extend it by zero outside the half-ball.
By the weak extension identity and the minimizing property of the Poisson extension,
\begin{align*}
 \int_{\mathbb R^{n+1}_+}\nabla(P_{s,t}*v)\cdot\nabla\Phi\,d\mu
 &=\kappa_s\mathcal E(v,\phi),\\
 \kappa_s[\phi]^2_{\dot H^s}
 &=\int_{\mathbb R^{n+1}_+}|\nabla(P_{s,t}*\phi)|^2\,d\mu
 \le\int_{\mathcal B_R^+}|\nabla\Phi|^2\,d\mu .
\end{align*}

\proofstep{Step 2. Exterior data.}
Put $W=P_{s,t}*w$. For $x\in B_R$ and $y\in\supp w$,
$|x-y|\ge c(1+|y|)$ for some $c>0$.
Differentiating \eqref{eq:poisson} gives
\[
 |W|+|\nabla_x W|+t|W_t|\le C t^d\|u\|_{L_s^1}
 \quad\text{in }\mathcal B_R^+ .
\]
Thus $W$ has zero trace on $B_R$ and finite weighted energy, since
$\int_0^R t^{a+2d-2}\,dt=R^d/d$.
The same separation permits passage to the limit under the integral. We get
\[
 -\lim_{t\downarrow0}t^a W_t(x,t)
 =-d p_{n,s}\int_{\mathbb R^n}\frac{w(y)}{|x-y|^{n+d}}\,dy .
\]
Integrate by parts on $\mathcal B_R^+\cap\{t>\epsilon\}$.
Use $\Delta_a W=0$, $d p_{n,s}=\kappa_s c_{n,s}$ and $w=0$ near $B_R$.
Then
\begin{align*}
 \int_{\mathcal B_R^+}\nabla W\cdot\nabla\Phi\,d\mu
 &=-\lim_{\epsilon\downarrow0}\int_{B_R}
      \epsilon^a W_t(x,\epsilon)\Phi(x,\epsilon)\,dx\\
 &=-\kappa_s c_{n,s}\int_{B_R}\int_{\mathbb R^n}
     \frac{w(y)\phi(x)}{|x-y|^{n+d}}\,dy\,dx
 =\kappa_s\mathcal E(w,\phi).
\end{align*}
Adding the identity for $v$ proves \eqref{pr:pair}.
If $Lu=h$, the right-hand side is $\kappa_s\int h\phi$.
For stable solutions, apply \eqref{eq:weak} and the trace inequality in Step~1.

\proofstep{Step 3. Bounded energy tests.}
Put $w_a(X)=|t|^a$. For a ball $B$ of radius $\rho$ centered at height $t_0$,
\begin{equation}\label{pr:weight}
 \fint_B w_a^{\pm1}\,dX\asymp (|t_0|+\rho)^{\pm a},
 \qquad
 \left(\fint_B w_a\,dX\right)\left(\fint_B w_a^{-1}\,dX\right)\le C.
\end{equation}
For $|t_0|\ge2\rho$, use $|t|\asymp|t_0|$ on $B$.
Otherwise scale to $\rho=1$. The two averages are positive continuous
functions of $t_0/\rho\in[-2,2]$ since $-1<a<1$.
In particular $w_a\in A_2$.

Extend $\Phi$ by zero past the curved boundary and reflect it evenly across
$t=0$. The reflection belongs to $H^1(\mathbb R^{n+1},w_a\,dX)$.
Indeed, Cauchy--Schwarz and $w_a^{-1}\in L^1_{\rm loc}$ give local
$W^{1,1}$ regularity up to the base. The reflected traces agree there,
and the weighted energy doubles.

Let $G_\epsilon$ denote convolution with a nonnegative smooth mollifier
supported in the ball of radius $\epsilon$. For $G\in L^2(w_a\,dX)$,
\[
 |G_\epsilon(X)|^2
 \le C\left(\fint_{B_\epsilon(X)}|G|^2w_a\right)
       \left(\fint_{B_\epsilon(X)}w_a^{-1}\right).
\]
Integrate against $w_a(X)\,dX$ and apply Fubini.
If $|X-Y|<\epsilon$, then $B_\epsilon(X)\subset B_{2\epsilon}(Y)$.
Hence, by \eqref{pr:weight},
\[
 \int |G_\epsilon|^2w_a
 \le C\int |G(Y)|^2w_a(Y)
 \left(\fint_{B_{2\epsilon}(Y)}w_a\right)
 \left(\fint_{B_{2\epsilon}(Y)}w_a^{-1}\right)dY
 \le C\int |G|^2w_a .
\]
Approximation by continuous compactly supported functions gives
$G_\epsilon\to G$ in $L^2(w_a\,dX)$.
Apply this to the reflection and its first derivatives.
Restricting to $t\ge0$, we obtain smooth tests $\Phi_\epsilon$ with
\[
 \Phi_\epsilon\to\Phi\ \text{in }H^1(d\mu),\qquad
 \|\Phi_\epsilon\|_\infty\le\|\Phi\|_\infty .
\]
Their supports stay away from the curved boundary for small $\epsilon$.

For any such test or difference of tests $G$, vertical integration gives
\[
 |G(x,t)-G(x,0)|^2
 \le\left(\int_0^t z^{-a}\,dz\right)\int_0^t z^a|G_t(x,z)|^2\,dz
 =\frac{t^d}{d}\int_0^t z^a|G_t(x,z)|^2\,dz .
\]
This also holds on almost every vertical line for energy functions.
Average over $1<t<2$ after extension by zero and integrate in $x$.
We obtain $\|G(\cdot,0)\|_2\le C\|G\|_{H^1(d\mu)}$.
Together with Step~1 applied to smooth differences, this gives
$\Phi_\epsilon(\cdot,0)\to\phi$ in $H^s(\mathbb R^n)$.
Pass to a subsequence with a.e.\ convergence of the traces.
Use dominated convergence for $h\Phi_\epsilon(\cdot,0)$ and Fatou's lemma
for $f'(u)\Phi_\epsilon(\cdot,0)^2$. This proves both assertions.
\end{proof}

\subsection{Interior estimates for weighted harmonic functions}

In the next subsection we subtract a potential with the same local flux
as $U$. The remainder $H$ has zero flux on the flat boundary.
Its even reflection solves the homogeneous equation in a full ball.
We need estimates in terms of the weighted $L^1$ norm of this remainder.

\begin{lemma}[Weighted interior estimates]\label{lem:weighted_harmonic}
Suppose that $H\in H^1_{\rm loc}(\mathcal B_R,d\widetilde\mu)$,
\[
 \operatorname{div}(|t|^a\nabla H)=0\quad\text{in }\mathcal B_R,\qquad
 L_*:=\int_{\mathcal B_R}|H|\,d\widetilde\mu<\infty .
\]
There exists $\eta_0=\eta_0(n,s)\in(0,1)$ such that, for $0<r<R$
and every horizontal multi-index $\beta$,
\[
 \|D_x^\beta H\|_{C^{\eta_0}(\overline{\mathcal B}_r)}
 \le C(n,s,r,R,\beta)L_* .
\]
If $H$ is even in $t$, then in $\mathcal B_r^+$,
\begin{equation}\label{eq:normalH}
 \begin{aligned}
 t^aH_t(x,t)&=-\int_0^t z^a\Delta_x H(x,z)\,dz,\\
 |H_t(x,t)|&\le Ct L_*,
 \qquad |H(x,t)-H(x,0)|\le Ct^2 L_* .
 \end{aligned}
\end{equation}
For nonnegative weak subsolutions, i.e.,
$\operatorname{div}(|t|^a\nabla H)\ge0$, we still have
$\|H\|_{L^\infty(\mathcal B_r)}\le C(n,s,r,R)L_*$.
\end{lemma}

\begin{proof}
\proofstep{Step 1. From $L^2$ to $L^1$.}
By \eqref{pr:weight}, the interior estimates of Fabes, Kenig and Serapioni
\cite{fks} apply. For every ball $B'$ of radius $\rho$ with
$2B'\Subset\mathcal B_R$, they give
\begin{equation}\label{eq:fks}
 \|H\|_{L^\infty(B')}+\rho^{\eta_0}[H]_{C^{\eta_0}(B')}
 \le C\left(\fint_{2B'}|H|^2\,d\widetilde\mu\right)^{1/2}.
\end{equation}
For nonnegative subsolutions we use only the supremum estimate.

Let $M(\sigma)=\|H\|_{L^\infty(\mathcal B_\sigma)}$ and $2k=n+1+\max\{a,0\}$.
For $0<\sigma<\tau<R$, take $\rho=(\tau-\sigma)/4$.
If the center of $B'$ lies in $\mathcal B_\sigma$, then
$2B'\Subset\mathcal B_\tau$ and, by \eqref{pr:weight},
$\widetilde\mu(2B')\ge c_R\rho^{2k}$.
Thus, for any $\delta>0$,
\begin{align*}
 M(\sigma)
 &\le C_R(\tau-\sigma)^{-k}\|H\|_{L^2(\mathcal B_\tau,d\widetilde\mu)}\\
 &\le C_R(\tau-\sigma)^{-k}M(\tau)^{1/2}L_*^{1/2}\\
 &\le\delta M(\tau)+C_{\delta,R}(\tau-\sigma)^{-2k}L_* .
\end{align*}
Fix $r<R_0<R$ and put $\rho_i=R_0-(R_0-r)2^{-i}$. Iteration gives
\[
 M(r)\le\delta^j M(R_0)+C_{\delta,R}
 \left(\frac{2}{R_0-r}\right)^{2k}L_*
 \sum_{i=0}^{j-1}(\delta 2^{2k})^i .
\]
Choose $\delta 2^{2k}<1$. Since $M(R_0)<\infty$, letting $j\to\infty$
gives $M(r)\le C_{r,R}L_*$. This proves the subsolution estimate.
For solutions, bound the right-hand side of \eqref{eq:fks} by $CM(R_0)$
on balls of radius $(R_0-r)/4$ centered in $\overline{\mathcal B}_r$.
This gives the required H\"older estimate for nearby points.
For pairs farther apart use the supremum estimate.

\proofstep{Step 2. Tangential derivatives.}
Testing the equation with $\zeta^2H$ gives
\[
 \int\zeta^2|\nabla H|^2\,d\widetilde\mu
 =-2\int\zeta H\nabla H\cdot\nabla\zeta\,d\widetilde\mu
 \le\frac12\int\zeta^2|\nabla H|^2\,d\widetilde\mu
    +2\int H^2|\nabla\zeta|^2\,d\widetilde\mu .
\]
The test is justified by the mollification above.
Taking a cutoff between radii $r<r'<R$ yields
\[
 \int_{\mathcal B_r}|\nabla H|^2\,d\widetilde\mu
 \le \frac{C}{(r'-r)^2}\int_{\mathcal B_{r'}}H^2\,d\widetilde\mu
 \le C_{r,r',R}L_*^2 .
\]
For $i\le n$, let $H_\ell(X)=(H(X+\ell e_i)-H(X))/\ell$.
Horizontal translation preserves the weight.
Thus $H_\ell$ solves the same equation in $\mathcal B_{R-|\ell|}$.
For $0<|\ell|<r'-r$, integration along segments gives
\[
 \int_{\mathcal B_r}|H_\ell|^2\,d\widetilde\mu
 \le\int_0^1\int_{\mathcal B_r}
 |\partial_{x_i}H(X+\theta\ell e_i)|^2\,d\widetilde\mu(X)\,d\theta
 \le\int_{\mathcal B_{r'}}|\partial_{x_i}H|^2\,d\widetilde\mu .
\]
Apply the energy estimate to $H_\ell$ on a smaller ball.
Weak compactness as $\ell\to0$ gives
$\partial_{x_i}H\in H^1_{\rm loc}(d\widetilde\mu)$.
Passing to the limit against smooth tests gives the same equation.
By Cauchy--Schwarz the local $L^1$ norm of $\partial_{x_i}H$ is
bounded by $C L_*$. Step~1 now bounds its H\"older norm on smaller balls.
Repeat this argument on nested balls for each derivative in $D_x^\beta$.

\proofstep{Step 3. Normal derivative.}
In distributions across $t=0$,
\[
 \partial_t(|t|^aH_t)=-|t|^a\Delta_xH .
\]
Both $|t|^aH_t$ and the right-hand side are locally integrable.
Thus, for a.e.\ $x$, the flux is locally absolutely continuous in $t$.
If $H$ is even, the flux is odd and vanishes at zero.
Integrating gives the first identity in \eqref{eq:normalH}.
It holds everywhere for $t>0$ by continuity.
Step~2 gives $|\Delta_x H|\le C L_*$ on $\mathcal B_r$. Therefore
\[
 |H_t(x,t)|\le C L_* t^{-a}\int_0^t z^a\,dz
 =\frac{C}{1+a}\,t L_* .
\]
Integrate once more and use continuity at the base.
\end{proof}

\subsection{A local representation formula}\label{pr:representation}

We assume $n>d=2s$ in this subsection.
Our aim is to subtract from $U$ a potential $Z$ with the same flux on
a smaller ball. The difference $H=U-Z$ then has zero flux there.
This will allow us to apply Lemma~\ref{lem:weighted_harmonic} to $H$.

\begin{lemma}[Local representation]\label{lem:decomposition}
Let $B_r\Subset B_R\Subset\Omega$. Choose $\chi\in C_c^\infty(B_R)$
with $0\le\chi\le1$ and $\chi=1$ near $\overline B_r$.
Extend $g=\chi h$ by zero outside $B_R$. Put
\[
 b_{n,s}=\frac{\Gamma((n-d)/2)}{2^d\pi^{n/2}\Gamma(s)}.
\]
Then
\begin{equation}\label{eq:riesz}
 U=H+Z,\qquad
 Z(x,t)=b_{n,s}\int_{B_R}
 \frac{g(y)}{(|x-y|^2+t^2)^{(n-d)/2}}\,dy .
\end{equation}
Both $H$ and $Z$ belong to $H^1(\mathcal B_r^+,d\mu)$.
The even reflection $\widetilde H(x,t)=H(x,|t|)$ satisfies
\[
 \operatorname{div}(|t|^a\nabla\widetilde H)=0
 \qquad\text{in }\mathcal B_r .
\]
In particular, using the continuous representative of $H$, we have
\[
 u(x)=H(x,0)+b_{n,s}\int_{B_R}|x-y|^{d-n}g(y)\,dy
 \qquad\text{for a.e. }x\in B_r.
\]
Moreover,
\begin{equation}\label{pr:pot1}
 \int_{B_r}|Z(x,0)|\,dx+
 \int_{\mathcal B_r^+}|Z|\,d\mu
 \le C_{n,s,R}\int_{B_R}|g|\,dy .
\end{equation}
\end{lemma}

\begin{proof}
\proofstep{Step 1. The kernel and its flux.}
Write $\mathcal K(X)=b_{n,s}|X|^{d-n}$.
Recall that $D_w=n+2-d$. For $t>0$, direct differentiation gives
\[
 \Delta_a\mathcal K
 =b_{n,s}(d-n)(d-n+D_w-2)|X|^{d-n-2}=0.
\]
Since $(n-d)b_{n,s}=\kappa_s p_{n,1-s}$, we have
\[
 -t^a\partial_t\mathcal K(x,t)
 =(n-d)b_{n,s}\frac{t^{2-d}}{(|x|^2+t^2)^{(n+2-d)/2}}
 =\kappa_s P_{1-s,t}(x).
\]
Consequently,
\[
 \Delta_a Z=0,\qquad
 -t^a Z_t=\kappa_s P_{1-s,t}*g\longrightarrow\kappa_s g
 \quad\text{in }L^1(\mathbb R^n)\quad(t\downarrow0).
\]
For $y\in B_R$, integration about $(y,0)$ gives
\begin{align*}
 \int_{B_r}|x-y|^{d-n}\,dx
 &\le C\int_0^{2R}\rho^{d-1}\,d\rho,\\
 \int_{\mathcal B_r^+}|X-(y,0)|^{d-n}\,d\mu
 &\le C\int_0^{2R}\rho^{d-n+D_w-1}\,d\rho
 =C\int_0^{2R}\rho\,d\rho.
\end{align*}
Thus Fubini's theorem gives \eqref{pr:pot1}, with $Z(x,0)$ defined by
the integral in \eqref{eq:riesz} at $t=0$.

\proofstep{Step 2. Finite energy up to the flat boundary.}
We verify that $Z$ has finite gradient energy and that its trace is
$Z(\cdot,0)$. Here we use the energy hypothesis on $u$.
For $\phi\in C_c^\infty(\mathbb R^n)$, the weak equation gives
\[
 \left|\int g\phi\right|
 =|\mathcal E_{B_R}(u,\chi\phi)|
 \le [u]_{B_R}[\chi\phi]_{\dot H^s}
 \le C_\chi[u]_{B_R}\|\phi\|_{H^s(\mathbb R^n)} .
\]
The last bound follows by expanding the difference of $\chi\phi$ and using
$|\chi(x)-\chi(y)|\le C_\chi\min\{1,|x-y|\}$.
Thus $g\in L^1\cap H^{-s}$. Splitting at $|\xi|=1$ yields
\begin{equation}\label{pr:fourier}
 \int_{\mathbb R^n}|\xi|^{-d}|\widehat g(\xi)|^2\,d\xi
 \le C\|g\|_1^2\int_0^1\rho^{n-1-d}\,d\rho
       +C\|g\|_{H^{-s}}^2<\infty .
\end{equation}

First suppose $g\in C_c^\infty(B_R)$. The Fourier transform of the Riesz
kernel gives
\[
 \widehat{Z(\cdot,0)}(\xi)=|\xi|^{-d}\widehat g(\xi).
\]
Indeed, insert
\[
 |x|^{d-n}=\frac{1}{\Gamma((n-d)/2)}
 \int_0^\infty v^{(n-d)/2-1}e^{-v|x|^2}\,dv.
\]
The unitary Fourier transform of $e^{-v|x|^2}$ is
$(2v)^{-n/2}e^{-|\xi|^2/(4v)}$. The substitution
$z=|\xi|^2/(4v)$ gives
$\widehat{\mathcal K(\cdot,0)}=(2\pi)^{-n/2}|\xi|^{-d}$.
These integrations hold against Schwartz functions since $0<d<n$.

Integrate by parts in $\mathcal B_L^+(0)\cap\{t>\epsilon\}$
and let $\epsilon\downarrow0$. On compact sets,
$Z(\cdot,\epsilon)\to Z(\cdot,0)$ uniformly by local integrability
of the kernel and boundedness of $g$.
The flux converges by Step~1. On the curved boundary, for large $L$,
\[
 |Z|+L|\nabla Z|\le C_g L^{d-n}.
\]
Hence the absolute value of the curved boundary term is at most
$C_g L^{D_w-1}L^{2(d-n)-1}=C_g L^{d-n}\to0$.
Letting $L\to\infty$ and pairing the Fourier identity with $\widehat g$
gives
\[
 \int_{\mathbb R^{n+1}_+}|\nabla Z|^2\,d\mu
 =\kappa_s\int_{\mathbb R^n} gZ(\cdot,0)
 =\kappa_s\int_{\mathbb R^n}|\xi|^{-d}|\widehat g|^2\,d\xi .
\]

For general $g$, let $g_j\in C_c^\infty(B_R)$ be mollifications.
Then $g_j\to g$ in $L^1\cap H^{-s}$. Denote the potentials by $Z_j$.
Apply the energy identity and \eqref{pr:fourier} to $g_j-g_l$.
We obtain
\[
 \|\nabla Z_j-\nabla Z_l\|_{L^2(\mathbb R^{n+1}_+,d\mu)}\to0 .
\]
The traces are Cauchy in $L^2(B_r)$. In fact, write $q=g_j-g_l$.
The part of $|\xi|^{-d}\widehat q$ on $|\xi|\le1$ has $L^1$ norm
bounded by $C\|q\|_1$. The part on $|\xi|>1$ has $L^2$ norm bounded by
$C\|q\|_{H^{-s}}$. Fourier inversion and Plancherel yield
\[
 \|Z_j(\cdot,0)-Z_l(\cdot,0)\|_{L^2(B_r)}
 \le C_r\big(\|q\|_1+\|q\|_{H^{-s}}\big)\to0 .
\]
For $\Psi=Z_j-Z_l$, Cauchy--Schwarz gives
\[
 |\Psi(x,t)-\Psi(x,0)|^2
 \le\frac{t^d}{d}\int_0^t z^a|\partial_t\Psi(x,z)|^2\,dz .
\]
Integrating in $t$ and using $a+d=1$, we obtain
\[
 \int_0^r t^a|\Psi(x,t)|^2\,dt
 \le\frac{2r^{a+1}}{a+1}|\Psi(x,0)|^2+
      \frac{r^2}{d}\int_0^r z^a|\partial_t\Psi(x,z)|^2\,dz .
\]
It follows that $Z_j$ is Cauchy in $H^1(\mathcal B_r^+,d\mu)$.
By \eqref{pr:pot1} applied to $g_j-g$, the limits in the half-ball and
on the base agree with \eqref{eq:riesz}. Trace continuity on smaller
balls identifies $Z(\cdot,0)$ with the trace of $Z$.

\proofstep{Step 3. The remainder.}
For $\zeta\in C_c^\infty(\mathcal B_r^+\cup B_r)$, integrate by parts
for $Z_j$ and use Step~1. Letting $j\to\infty$ gives
\[
 \int_{\mathcal B_r^+}\nabla Z\cdot\nabla\zeta\,d\mu
 =\kappa_s\int_{B_r}g\zeta_0
 =\kappa_s\int_{B_r}h\zeta_0 .
\]
By Lemma~\ref{lem:weak_extension}, $H=U-Z$ satisfies
\[
 \int_{\mathcal B_r^+}\nabla H\cdot\nabla\zeta\,d\mu=0.
\]
For $\varphi\in C_c^\infty(\mathcal B_r)$, take
$\zeta(x,t)=\varphi(x,t)+\varphi(x,-t)$. Then
\[
 \int_{\mathcal B_r}\nabla\widetilde H\cdot\nabla\varphi\,d\widetilde\mu=0 .
\]
Lemma~\ref{lem:weighted_harmonic} gives continuity across the base.
Taking traces in $U=H+Z$ proves the representation of $u$.
\end{proof}

\subsection{Local \texorpdfstring{$L^1$}{L1} estimates for the trace and the source}\label{pr:localL1}

We now control both $u$ and $h=f(u)$ by the weighted $L^1$ norm of $U$.
This is the first estimate needed in the proof of Theorem~\ref{thm:sob}.
We allow subtraction of a constant so that the same estimate controls
the oscillation in the proof of Theorem~\ref{thm:eps}.

\begin{lemma}[Local $L^1$ estimate]\label{lem:local_L1}
Let $B_r\Subset B_R\Subset\Omega$ and $c\in\mathbb R$. Then
\begin{equation}\label{eq:traceL1}
 \int_{B_r}\big(|u-c|+h\big)\,dx
 \le C_{n,s,r,R}\int_{\mathcal B_R^+}|U-c|\,d\mu .
\end{equation}
\end{lemma}

\begin{proof}
Choose $r<r_1<r_2<R$. We first bound the source in every dimension.
Take $0\le\zeta\in C_c^\infty(\mathcal B_R^+\cup B_R)$ with
$\zeta_0=1$ on $B_{r_2}$ and $\partial_t\zeta=0$ near the base.
For instance, multiply a spatial cutoff by a cutoff in $t$ equal to one
near zero and supported at sufficiently small heights.
Then $\Delta_a\zeta$ is bounded and $\partial_\nu^a\zeta=0$.
By $h\ge0$ and Lemma~\ref{lem:weak_extension},
\begin{align*}
 \kappa_s\int_{B_{r_2}}h
 &\le\kappa_s\int_{B_R}h\zeta_0
 =\int_{\mathcal B_R^+}\nabla(U-c)\cdot\nabla\zeta\,d\mu\\
 &=-\int_{\mathcal B_R^+}(U-c)\Delta_a\zeta\,d\mu
 \le C\int_{\mathcal B_R^+}|U-c|\,d\mu .
\end{align*}
There is no boundary term since $\partial_t\zeta$ vanishes near $t=0$.

For the trace estimate suppose $n>d$. Take $\chi$ supported in $B_{r_2}$
and equal to one near $\overline B_{r_1}$.
By Lemma~\ref{lem:decomposition} and the source estimate,
\[
 \int_{B_{r_1}}|Z(x,0)|\,dx+
 \int_{\mathcal B_{r_1}^+}|Z|\,d\mu
 \le C\int_{B_{r_2}}h
 \le C\int_{\mathcal B_R^+}|U-c|\,d\mu .
\]
Apply Lemma~\ref{lem:weighted_harmonic} to the even reflection of $H-c$.
Since $H-c=U-c-Z$,
\[
 \sup_{\overline{\mathcal B_r^+}}|H-c|
 \le C\int_{\mathcal B_{r_1}^+}(|U-c|+|Z|)\,d\mu
 \le C\int_{\mathcal B_R^+}|U-c|\,d\mu .
\]
Finally,
\[
 \int_{B_r}|u-c|\,dx
 \le |B_r|\sup_{\overline{\mathcal B_r^+}}|H-c|
       +\int_{B_r}|Z(x,0)|\,dx .
\]
This proves \eqref{eq:traceL1} for $n>d$.
The case $n\le d$ follows from the lift in Lemma~\ref{lem:lift} below.
\end{proof}

\begin{corollary}[Estimate in terms of the mean oscillation]\label{cor:traceosc}
For every $B_R(x)\Subset\Omega$,
\[
 \fint_{B_{R/2}(x)}|u-A_R(U;x)|\,dy
 +R^d\fint_{B_{R/2}(x)}h\,dy
 \le C_{n,s}O_R(U;x).
\]
\end{corollary}
\begin{proof}
Set $v(z)=u(x+Rz)$ and $W(z,t)=U(x+Rz,Rt)$.
Then $W$ is the extension of $v$ and
$\partial_\nu^aW=\kappa_s R^d h(x+R\,\cdot)$. Use \eqref{eq:traceL1}
with radii $1/2$ and $1$, and $c=A_R(U;x)$.
Changing variables gives
\[
 R^{-n}\int_{B_{R/2}(x)}(|u-c|+R^d h)\,dy
 \le CR^{-D_w}\int_{\mathcal B_R^+(x)}|U-c|\,d\mu .
\]
Use $|B_{R/2}|=R^n|B_{1/2}|$ and $\mu(\mathcal B_R^+)=R^{D_w}\mu(\mathcal B_1^+)$.
\end{proof}

\subsection{The precise representative of the trace}\label{pr:representative}

The trace of $U$ determines $u$ only almost everywhere.
To study a possible singular point $x$, we take averages over half-balls
centered at $(x,0)$. The sign of $h$ gives monotonicity in the radius.
The local representation formula identifies the limit.

\begin{lemma}[The precise representative]\label{lem:rep}
For each $x\in\Omega$, $A_r(U;x)$ is nonincreasing in $r$ for
$0<r<\operatorname{dist}(x,\Omega^c)$. The limit
\[
 u^\sharp(x):=\lim_{r\downarrow0}A_r(U;x)
\]
exists for every $x\in\Omega$. The function $u^\sharp$ is locally
bounded from below and satisfies
\[
 u^\sharp=u\quad\text{a.e. in }\Omega,\qquad
 u^\sharp(x)\le S\quad(x\in\Omega).
\]
The function $u^\sharp$ is lower semicontinuous in $\Omega$. Moreover,
\[
 \liminf_{\substack{(z,t)\to(x,0)\\t>0}}U(z,t)\ge u^\sharp(x)
 \qquad(x\in\Omega).
\]
If $n>d$, use the decomposition \eqref{eq:riesz} in $\mathcal B_r^+$.
Then, at \emph{every} point of the flat base,
\begin{equation}\label{pr:pointvalue}
 u^\sharp(x)=H(x,0)+b_{n,s}
 \int_{\mathbb R^n}\frac{\chi(y)h(y)}{|x-y|^{n-d}}\,dy
 \qquad(x\in B_r).
\end{equation}
The integral may be infinite.
\end{lemma}

\begin{proof}
\proofstep{Step 1. Monotonicity in every dimension.}
Fix $B_R(x)\Subset\Omega$. Put $X_x=(x,0)$ and
\[
 S_1^+=\{\omega\in\mathbb R^{n+1}:|\omega|=1,\ \omega_t>0\},
 \quad d\sigma_a=\omega_t^a\,d\mathcal H^n,\quad
 \omega_a=\int_{S_1^+}d\sigma_a.
\]
Let $m(\rho)$ be the weighted spherical mean of $U$ about $X_x$.
Since $D_w=n+1+a$, polar coordinates give
\[
 m(\rho)=\frac{1}{\omega_a}\int_{S_1^+}U(X_x+\rho\omega)\,d\sigma_a,
 \qquad
 A_r(U;x)=\frac{D_w}{r^{D_w}}\int_0^r m(\rho)\rho^{D_w-1}\,d\rho .
\]
On each compact subinterval of $(0,R)$, both $U$ and its radial
derivative are integrable in $d\rho\,d\sigma_a$. Thus $m$ has a locally
absolutely continuous representative and
\[
 \omega_a m'(\rho)=\int_{S_1^+}
 \nabla U(X_x+\rho\omega)\cdot\omega\,d\sigma_a
 \quad\text{for a.e. }\rho.
\]
Take any $\xi\in C_c^\infty((0,R))$. Put
$\psi(q)=-\int_q^R\xi(\rho)\,d\rho$ for $q<R$ and $\psi(q)=0$ for $q\ge R$.
Since $\psi$ is constant near zero, we may test \eqref{eq:ext}
with $\psi(|X-X_x|)$. By Fubini,
\begin{align*}
 \omega_a\int_0^R \rho^{D_w-1}m'(\rho)\xi(\rho)\,d\rho
 &=\kappa_s\int_{B_R(x)}h(y)\psi(|y-x|)\,dy\\
 &=-\kappa_s\int_0^R\xi(\rho)
                  \left(\int_{B_\rho(x)}h(y)\,dy\right)d\rho .
\end{align*}
Since $\xi$ is arbitrary and $h\ge0$,
\begin{equation}\label{pr:means}
 m'(\rho)=-\frac{\kappa_s}{\omega_a}\rho^{1-D_w}
             \int_{B_\rho(x)}h(y)\,dy\le0
 \quad\text{for a.e. }\rho\in(0,R).
\end{equation}
Now
\[
 m(r)\le A_r(U;x)=D_w\int_0^1m(rq)q^{D_w-1}\,dq\le m(0+).
\]
The middle term is nonincreasing in $r$ by \eqref{pr:means}. Both means tend to
$m(0+)\in\mathbb R\cup\{+\infty\}$ as $r\downarrow0$.

\proofstep{Step 2. Identification of the limit for $n>d$.}
Fix $x\in B_r$ and take $0<\rho<\operatorname{dist}(x,B_r^c)$.
Use $U=H+Z$ from Lemma~\ref{lem:decomposition}.
The even reflection of $H$ is weighted harmonic.
The calculation in Step~1 with zero flux gives a constant spherical mean.
By continuity this constant is $H(x,0)$.

We compute the spherical mean $m_y(\rho)$ of
$K_y(X)=b_{n,s}|X-(y,0)|^{d-n}$ about $X_x$.
Both $K_y$ and $\nabla K_y$ are locally integrable in $d\mu$, up to the base.
Indeed, near $(y,0)$ the radial integral for the gradient is bounded by
\[
 C\int_0^1 q^{d-n-1+D_w-1}\,dq<\infty .
\]
For any smooth compactly supported test $\zeta$ up to the base,
integration by parts on $\{t>\epsilon\}$ gives
\[
 \int_{t>\epsilon}\nabla K_y\cdot\nabla\zeta\,d\mu
 =\kappa_s\int_{\mathbb R^n}
 P_{1-s,\epsilon}(z-y)\zeta(z,\epsilon)\,dz
 \longrightarrow \kappa_s\zeta(y,0).
\]
The gradient bound and polar coordinates give a locally absolutely
continuous representative of $m_y$ on $(0,\infty)$.
Using the radial test of Step~1 with flux $\kappa_s\delta_y$ gives
\[
 m_y'(\rho)=-\frac{\kappa_s}{\omega_a}\rho^{1-D_w}
                    \mathbf 1_{\{\rho>|x-y|\}}
 \qquad\text{for a.e. }\rho>0.
\]
For $\rho<|x-y|$ the mean is constant and equals $K_y(X_x)$.
For $\rho>|x-y|$ integrate from infinity. Since $m_y(+\infty)=0$
and $D_w-2=n-d$, we get
\[
 m_y(\rho)=\frac{\kappa_s}{\omega_a}\int_\rho^\infty q^{1-D_w}\,dq
 =\frac{\kappa_s}{(n-d)\omega_a}\rho^{d-n}.
\]
The beta integral gives
\[
 \omega_a=|\mathbb S^{n-1}|\int_0^1 q^a(1-q^2)^{(n-2)/2}\,dq
 =\frac{\pi^{n/2}\Gamma(1-s)}{\Gamma((n+2-d)/2)},
 \qquad \frac{\kappa_s}{(n-d)\omega_a}=b_{n,s}.
\]
Consequently
\[
 m_y(\rho)=b_{n,s}\max\{\rho,|x-y|\}^{d-n}
 \qquad\text{for a.e. }\rho>0.
\]
By Tonelli, for a.e. sufficiently small $\rho$,
\[
 m(\rho)=H(x,0)+b_{n,s}\int_{\mathbb R^n}
           \max\{\rho,|x-y|\}^{d-n}\chi(y)h(y)\,dy .
\]
Let $\rho\downarrow0$ along such radii.
Since $\chi h\ge0$, monotone convergence proves \eqref{pr:pointvalue}.

\proofstep{Step 3. Properties of the representative.}
By the trace formula for $Z$, the right side of \eqref{pr:pointvalue}
agrees with $u$ a.e. It is locally bounded below by $H(\cdot,0)$.
For $(z_j,t_j)\to(x,0)$ with $t_j\ge0$, Fatou's lemma gives
\[
 \liminf_j b_{n,s}\int
 \frac{\chi(y)h(y)}{(|z_j-y|^2+t_j^2)^{(n-d)/2}}\,dy
 \ge b_{n,s}\int\frac{\chi(y)h(y)}{|x-y|^{n-d}}\,dy .
\]
Use continuity of $H$. Taking $t_j=0$ gives lower semicontinuity of
$u^\sharp$. Taking $t_j>0$ gives the asserted lower limit for $U$.
If $S<+\infty$, then $\{u^\sharp>S\}$ is open and has measure zero,
since $u^\sharp=u<S$ a.e. Hence it is empty.

This proves the remaining assertions for $n>d$.
We complete the proof for $n\le d$ below by lifting $u$ to dimension two.
\end{proof}

\subsection{The one-dimensional case}\label{pr:lift}

The restriction $n>d$ entered through the Riesz kernel.
Since $d<2$, only $n=1$ remains when $n\le d$.
We give the lift for all $s\in(0,1)$, since we use it again
in Sections~\ref{ap:sec} and~\ref{sec:sob}.

\begin{lemma}[Lift to dimension two]\label{lem:lift}
Let $n=1$. Set $v(x,z)=u(x)$ on $\mathbb R^2$.
Then $v$ is an energy weak solution in $\Omega\times\mathbb R$ with
the same nonlinearity. Its Poisson extension is $U(x,t)$, independent of $z$.
If $u$ is stable, then $v$ is stable.
\end{lemma}

\begin{proof}
Use superscripts $(1)$ and $(2)$ for the two dimensions.
Integration in the extra variable gives
\begin{align*}
 \int_{\mathbb R}P^{(2)}_{s,t}(x,z)\,dz&=P^{(1)}_{s,t}(x),\\
 \int_{\mathbb R}(\ell^2+z^2)^{-(2+d)/2}\,dz
 &=C_d|\ell|^{-1-d}\quad(\ell\ne0),\\
 \int_{\mathbb R}(1+|(x,z)|)^{-2-d}\,dz
 &\asymp(1+|x|)^{-1-d}.
\end{align*}
For the first identity scale by $(|x|^2+t^2)^{1/2}$ and use unit mass.
For the second, scale by $|\ell|$. The beta integral gives
\[
 C_d=\frac{\sqrt\pi\,\Gamma((1+d)/2)}{\Gamma((2+d)/2)},
 \qquad c_{2,s}C_d=c_{1,s}.
\]
For the third, use $1+|(x,z)|\asymp1+|x|+|z|$.
It follows that $v\in L_s^1(\mathbb R^2)$ and
$(P^{(2)}_{s,t}*v)(x,z)=U(x,t)$.

Let $D$ be a disk contained in $I\times(-M,M)$ with $I\Subset\Omega$
an interval. Clearly $v\in L^2(D)$. By symmetry and the kernel identity,
\begin{align*}
 [v]_D^2
 &\le c_{2,s}\int_I dx\int_{-M}^M dz
 \int_{\mathbb R^2}
 \frac{|u(x)-u(y)|^2}{((x-y)^2+(z-w)^2)^{(2+d)/2}}\,dy\,dw\\
 &\le 2M c_{1,s}\int_I\int_{\mathbb R}
 \frac{|u(x)-u(y)|^2}{|x-y|^{1+d}}\,dy\,dx
 \le 4M[u]_I^2.
\end{align*}

For $\phi\in C_c^\infty(I\times\mathbb R)$ set
$\phi_1(x)=\int_{\mathbb R}\phi(x,z)\,dz$.
First restrict the energy pairing to $|x-y|>\epsilon$.
The two test terms are then separately integrable by the tail bound.
Integrate the term with $\phi(x,z)$ first in $w$, and the term with
$\phi(y,w)$ first in $z$. The kernel identity gives
\[
 \frac{c_{1,s}}2\iint_{|x-y|>\epsilon}
 \frac{(u(x)-u(y))(\phi_1(x)-\phi_1(y))}{|x-y|^{1+d}}\,dx\,dy .
\]
Let $\epsilon\downarrow0$. The full pairings are absolutely integrable
by Cauchy--Schwarz and the local interaction bounds. We obtain
\[
 \mathcal E^{(2)}(v,\phi)=\mathcal E^{(1)}(u,\phi_1)
 =\int_I f(u)\phi_1=\int_{I\times\mathbb R} f(v)\phi .
\]
A partition of unity in $x$ gives the equation for general compact tests
in $\Omega\times\mathbb R$. Finally, if $u$ is stable, apply stability
to $\phi(\cdot,z)$ for each $z$. Plancherel gives
\begin{align*}
 \int_{\Omega\times\mathbb R}f'(v)\phi^2
 &\le\int_{\mathbb R}[\phi(\cdot,z)]_{\dot H^s(\mathbb R)}^2\,dz\\
 &=\int_{\mathbb R^2}|\xi|^{2s}|\widehat\phi(\xi,\eta)|^2\,d\xi\,d\eta
 \le [\phi]^2_{\dot H^s(\mathbb R^2)} .\qedhere
\end{align*}
\end{proof}

\proofstep{Completion of Lemma~\ref{lem:local_L1}.}
Fix $B_r(x)\Subset B_R(x)\Subset\Omega$ and take $r'=(r+R)/2$.
Apply \eqref{eq:traceL1} to $v$ in dimension two, with center $(x,0)$
and radii $r',R$. For $|y-x|<r$, the inner disk has a section in the
$z$ variable of length at least $2\sqrt{(r')^2-r^2}$.
Each section of the outer half-ball has length at most $2R$.
Since the integrands are independent of $z$, we obtain
\[
 2\sqrt{(r')^2-r^2}\int_{B_r(x)}(|u-c|+h)\,dy
 \le 2RC\int_{\mathcal B_R^+(x)}|U-c|\,d\mu .
\]
This gives the one-dimensional estimate and hence also
Corollary~\ref{cor:traceosc}.

\proofstep{Completion of Lemma~\ref{lem:rep}.}
We must compare the two half-ball averages.
Let $A_r^{(2)}$ be the mean of the lifted extension about $(x,z_0,0)$.
Slice the half-ball at $z=z_0+rq$, $-1<q<1$.
The slice has radius $r\sqrt{1-q^2}$ and weighted mass proportional to
$(r\sqrt{1-q^2})^{3-d}$. Hence
\[
 A_r^{(2)}=
 \frac{\displaystyle\int_{-1}^1(1-q^2)^{(3-d)/2}
              A_{r\sqrt{1-q^2}}(U;x)\,dq}
      {\displaystyle\int_{-1}^1(1-q^2)^{(3-d)/2}\,dq}.
\]
By Step~1 of Lemma~\ref{lem:rep}, already proved in every dimension,
\[
 A_r(U;x)\le A_r^{(2)}\le\lim_{\rho\downarrow0}A_\rho(U;x).
\]
Letting $r\downarrow0$ gives $v^\sharp(x,z_0)=u^\sharp(x)$ for every $z_0$.
The pointwise assertions now follow from the two-dimensional result.
Since both $v^\sharp$ and $v$ are independent of $z_0$, Fubini gives
$u^\sharp=u$ a.e. in $\Omega$.

\begin{remark}[Relation with the singular set]\label{pr:esssup}
Put $L(x)=\lim_{r\downarrow0}\operatorname*{ess\,sup}_{B_r(x)}u$.
If $c<u^\sharp(x)$, lower semicontinuity gives $u^\sharp>c$ near $x$.
Since $u=u^\sharp$ a.e., $L(x)\ge c$. Thus
\[
 u^\sharp(x)\le L(x)\le S.
\]
In particular, equality holds at every point with $u^\sharp(x)=S$.

For stable solutions, Theorem~\ref{thm:eps}(i), proved in
Section~\ref{ep:sec}, gives continuity of $u^\sharp$ near each point
with $u^\sharp(x)<S$. At such a point, for every $\epsilon>0$ we have
$u\le u^\sharp(x)+\epsilon$ a.e. on some ball about $x$.
Letting $\epsilon\downarrow0$ gives $L(x)\le u^\sharp(x)$.
Hence, for stable solutions,
\[
 u^\sharp(x)=L(x)\quad(x\in\Omega),\qquad
 \Sigma(u)=\{x\in\Omega:L(x)=S\}.
\]
This explains the definition in the abstract. No assumption on $f(S-)$
is needed for this identification.
\end{remark}


\section{Local approximation by bounded solutions}\label{ap:sec}

We use the concave change of variables in the approximation argument
of Sanz-Perela \cite{sanz}. We work on an interior ball.
This allows us to use stability on a larger open set in the last step.

\begin{theorem}[Local stable approximation]\label{thm:approx}
Let $(u,f)\in\mathcal S_s(\Omega)$, $D=B_R(x_0)\Subset\Omega$
and $\lambda_j=1-1/j$, $j\ge1$.
There exist $u_j\in H_D^s\cap L_s^1(\mathbb R^n)\cap L^\infty_{\rm loc}(D)$
such that
\begin{gather}
 Lu_j=\lambda_j f(u_j)\quad\text{in }D,\qquad
 \int_D\lambda_j f'(u_j)\phi^2\le [\phi]^2_{\dot H^s}
          \quad(\phi\in C_c^\infty(D)), \label{ap:eq}\\
 u_1\le u_j\le u_{j+1}\le u,\qquad u_j\uparrow u
                   \quad\text{a.e.\ in }\mathbb R^n,\label{ap:order}\\
 u_j\longrightarrow u\quad\text{in }H_D^s\text{ and }L_s^1(\mathbb R^n),\qquad
 \lambda_j f(u_j)\longrightarrow f(u)\quad\text{in }L^1(D).
 \label{ap:conv}
\end{gather}
Moreover, $U_j=P_{s,t}*u_j\to U$ in $L^1(\mathcal B_A^+(z),d\mu)$
for each $0<A<\infty$ and $z\in\mathbb R^n$.
For $S<\infty$ one can take
\[
 u_j=u-1/j\quad\text{on }D^c,\qquad u_j\le S-1/j\quad\text{a.e.\ in }D .
\]
\end{theorem}

\subsection{Two auxiliary facts}

Write $X(D)=H^s_{D,0}$. For $\xi\in X(D)$,
\begin{align*}
 [\xi]^2_{\dot H^s}=[\xi]^2_D
 &\ge c_{n,s}\int_D|\xi(x)|^2
       \int_{2R<|y-x_0|<3R}\frac{dy}{|x-y|^{n+d}}\,dx
 \ge c R^{-d}\|\xi\|_{L^2(D)}^2 .
\end{align*}
Thus $X(D)$ is a closed subspace of $H^s(\mathbb R^n)$ with equivalent norm $[\cdot]_D$.
It has the following density property. For $0<\theta<1$ put
\[
 \xi_\theta(x)=\xi(x_0+(x-x_0)/\theta),\qquad
 \xi_{\theta,\delta}=\rho_\delta*\xi_\theta,\quad
 0<\delta<(1-\theta)R,
\]
where $\rho_\delta$ is a nonnegative standard mollifier.
Then $\xi_{\theta,\delta}\in C_c^\infty(D)$.
Letting first $\delta\downarrow0$ and then $\theta\uparrow1$ gives
strong convergence in $H^s$ by continuity of translations and dilations.
The approximations preserve nonnegativity and the $L^\infty$ bound.
In particular, by taking an a.e.\ convergent subsequence,
\begin{itemize}
\item a weak equality on $D$ with source in $L^1(D)$ extends to bounded tests in $X(D)$,
by dominated convergence,
\item stability on $D$ extends to $X(D)$ by Fatou's lemma.
\end{itemize}
For a locally integrable source the same proof applies to tests supported
in a compact subset of $D$. Indeed, all approximations with $\theta$ near one
and $\delta$ small then have support in a common compact subset of $D$.

\begin{lemma}[Monotone iteration]\label{ap:iteration}
Let $0\le\lambda\le1$, $W\in H_D^s\cap L_s^1(\mathbb R^n)$, and assume
\[
 W<S\quad\text{a.e.\ in }D,\qquad f(W)\in L^2(D),\qquad
 LW\ge\lambda f(W)\quad\text{in }D.
\]
There is a choice $z=Z(\lambda,W|_{D^c})$ satisfying
\[
 z-W\in X(D),\qquad Lz=\lambda f(z)\quad\text{in }D,\qquad
 z\le W,\qquad [z]_D\le[W]_D .
\]
This choice is nondecreasing in both arguments.
\end{lemma}

\begin{proof}
For $F\in L^2(D)$ solve
\[
 \mathcal E_D(p,\xi)=\int_D F\xi-\mathcal E_D(W,\xi)
 \quad(\xi\in X(D)),\qquad p\in X(D).
\]
The right hand side is bounded by
$(CR^s\|F\|_2+[W]_D)[\xi]_D$ in absolute value.
Lax--Milgram gives the unique solution $W+p$ of the Dirichlet problem with source $F$.
If $La\le Lb$ in $D$ and $a\le b$ on $D^c$, use $(a-b)_+\in X(D)$.
Indeed, the inequality extends to nonnegative tests in $X(D)$ by density. Hence
\[
 [(a-b)_+]_D^2\le\mathcal E_D(a-b,(a-b)_+)\le0 .
\]
Define successively
\[
 Lz_0=0,\qquad Lz_{i+1}=\lambda f(z_i)\quad\text{in }D,\qquad
 z_i=W\quad\text{on }D^c .
\]
Since $0\le\lambda f(W)\le LW$, comparison gives $z_0\le W$.
Then $0\le f(z_0)\le f(W)$, so $z_1$ exists and $z_0\le z_1\le W$.
Inductively,
\[
 \begin{aligned}
 z_{i-1}\le z_i\le W
 &\Longrightarrow 0\le\lambda f(z_i)\le\lambda f(W)\in L^2(D),\\
 &\phantom{\Longrightarrow}\ Lz_i\le Lz_{i+1}\le LW\\
 &\Longrightarrow z_i\le z_{i+1}\le W .
 \end{aligned}
\]
For each $i\ge0$ test the equation for $z_i$ by $W-z_i\in X(D)$.
Since $Lz_i\ge0$ and $W-z_i\ge0$,
\[
 [z_i]_D^2=\mathcal E_D(z_i,W)-\int_D(Lz_i)(W-z_i)
 \le [z_i]_D[W]_D .
\]
Let $z=\lim_i z_i$. On $D$, $z_0\le z_i\le W$ and $0\le f(z_i)\le f(W)$.
Thus $z_i\to z$ and $f(z_i)\to f(z)$ in $L^2(D)$.
Moreover $[z_i-W]_D\le 2[W]_D$. Each weak limit of a subsequence
in $X(D)$ agrees with $z-W$ by the $L^2(D)$ convergence. Thus
$z_i-W\rightharpoonup z-W$ in $X(D)$.
Pass to the limit in the equation and use weak lower semicontinuity.
Finally, ordered parameters and exterior data give ordered harmonic lifts.
Comparison at each subsequent step proves the asserted monotonicity.
In particular two supersolutions with the same data give the same iterate limit.
\end{proof}

\begin{lemma}[Concave truncation]\label{ap:trunc}
Let $S=\infty$ and $f(b)>0$. Set
\[
 Q(t)=\int_b^t\frac{dz}{f(z)}\quad(t\ge b),\qquad
 T_\epsilon(t)=
 \begin{cases}
 t,&t\le b,\\
 Q^{-1}((1-\epsilon)Q(t)),&t>b,
 \end{cases}
 \quad 0<\epsilon<1 .
\]
Then $T_\epsilon$ is nondecreasing, concave and $1$-Lipschitz. We have
\begin{equation}\label{ap:slow}
 \min\{t,b\}\le T_\epsilon(t)\le t,\qquad
 f(T_\epsilon(t))\le C_{\epsilon,b,f}(1+t_+).
\end{equation}
If $w\in H_D^s\cap L_s^1$, $f(w)\in L^1_{\rm loc}(D)$ and $Lw=\beta f(w)$
in $D$ for some $\beta\ge0$, then
\begin{equation}\label{ap:conc}
 LT_\epsilon(w)\ge\beta(1-\epsilon)f(T_\epsilon(w))\quad\text{in }D .
\end{equation}
\end{lemma}

\begin{proof}
Since $0\le (1-\epsilon)Q(t)\le Q(t)<Q(+\infty)$ for $t\ge b$, we have
$b\le T_\epsilon(t)\le t$ there. For $t>b$, differentiation gives
\begin{align*}
 0<T_\epsilon'(t)&=(1-\epsilon)\frac{f(T_\epsilon(t))}{f(t)}\le1-\epsilon,\\
 T_\epsilon''(t)&=\frac{T_\epsilon'(t)}{f(t)}
       \big((1-\epsilon)f'(T_\epsilon(t))-f'(t)\big)\le0 .
\end{align*}
The left and right slopes at $b$ are $1$ and $1-\epsilon$, respectively.
Thus $T_\epsilon$ has the stated properties. Its right derivative satisfies
\[
 T'_{\epsilon,+}(t) f(t)\ge (1-\epsilon) f(T_\epsilon(t))
 \qquad(t\in\mathbb R).
\]
For $t\ge b+1$,
\[
 0<\epsilon Q(b+1)\le \epsilon Q(t)
 =\int_{T_\epsilon(t)}^t\frac{dz}{f(z)}
 \le \frac{t-b}{f(T_\epsilon(t))}.
\]
For $t<b+1$ use $f(T_\epsilon(t))\le f(b+1)$. This proves \eqref{ap:slow}.

Let $T$ be a smooth concave function with $0\le T'\le1$ and $T'$ Lipschitz.
For $A,B\in\mathbb R$ and $\phi_x,\phi_y\ge0$,
\begin{align*}
 (A-B)T'(A)&\le T(A)-T(B)\le (A-B)T'(B),\\
 (T(A)-T(B))(\phi_x-\phi_y)
 &\ge (A-B)\big(T'(A)\phi_x-T'(B)\phi_y\big).
\end{align*}
If $0\le\phi\in C_c^\infty(D)$, then $T'(w)\phi$ is an admissible bounded test.
Indeed,
\[
 [T'(w)\phi]_D\le[\phi]_D+
 \|\phi\|_\infty\operatorname{Lip}(T')[w]_D.
\]
Apply the second inequality with $A=w(x)$, $B=w(y)$, $\phi_x=\phi(x)$ and
$\phi_y=\phi(y)$. After integration,
\[
 \mathcal E_D(T(w),\phi)\ge\mathcal E_D(w,T'(w)\phi)
 =\beta\int_D f(w)T'(w)\phi .
\]
Choose $0\le\rho\in C_c^\infty(0,1)$ with $\int\rho=1$ and put
\[
 T(t)=\int_0^1T_\epsilon(t+\delta q)\rho(q)\,dq .
\]
Then $T$ satisfies the preceding assumptions and, as $\delta\downarrow0$,
\[
 T(t)\to T_\epsilon(t),\qquad T'(t)\to T'_{\epsilon,+}(t).
\]
The increments are bounded by $|w(x)-w(y)|$.
Dominated convergence in the pairing and on the right gives \eqref{ap:conc}.
\end{proof}

\subsection{Proof of the approximation theorem}
\begin{proof}[Proof of Theorem~\ref{thm:approx}]
\proofstep{Step 1. The case $S<\infty$.}
Set $W_j=u-1/j$ on $\mathbb R^n$. In $D$,
\[
 W_j<S-1/j,\qquad f(W_j)\le f(S-1/j),\qquad
 LW_j=f(u)\ge\lambda_j f(W_j).
\]
Take $u_j=Z(\lambda_j,W_j|_{D^c})$ in Lemma~\ref{ap:iteration}.
We obtain
\[
 u_1\le u_j\le u_{j+1}\le u,\qquad
 u_j\le S-1/j\ \text{in }D,\qquad [u_j]_D\le[W_j]_D=[u]_D.
\]
The even reflection of the extension of $u_1$ is weighted harmonic over $D$,
since $Lu_1=0$. Thus $u_1$ is locally bounded by \eqref{eq:fks}.
The lower and upper bounds now give $u_j\in L^\infty_{\rm loc}(D)$.

\proofstep{Step 2. The case $S=\infty$.}
If $f\equiv0$, take $u_j=u$ and argue as for $u_1$ in Step 1.
Otherwise fix $b$ with $f(b)>0$. For $0<\epsilon<1$ put $w_0=u$.
Apply Lemmas~\ref{ap:trunc} and~\ref{ap:iteration} successively. More precisely, set
\[
 W_i=T_\epsilon(w_{i-1}),\qquad w_i=Z((1-\epsilon)^i,W_i|_{D^c}),\qquad i\ge1.
\]
If $Lw_{i-1}=(1-\epsilon)^{i-1}f(w_{i-1})$, then
\begin{align*}
 LW_i&\ge(1-\epsilon)^i f(W_i),\\
 0\le f(W_i)&\le C_{\epsilon,b,f}\big(1+(w_{i-1})_+\big)\in L^2(D).
\end{align*}
The Lipschitz bound gives $W_i\in H_D^s\cap L_s^1$ and $[W_i]_D\le[w_{i-1}]_D$.
Thus each step is well defined and
\begin{align*}
 w_i&\le W_i\le w_{i-1},\qquad
 w_i=T_\epsilon^{\circ i}(u)\quad\text{on }D^c,\\
 [w_i]_D&\le [W_i]_D\le [w_{i-1}]_D,\\
 0\le h_i:=Lw_i&=(1-\epsilon)^i f(w_i)
 \le C_{\epsilon,b,f}\big(1+(w_{i-1})_+\big)\quad\text{in }D.
\end{align*}

We show that a fixed number $m=m(n,s)$ of steps suffices.
Work in dimension $N=\max\{2,n\}$, using the lift in Lemma~\ref{lem:lift} for $n=1$.
Then $N>d$. The local decomposition \eqref{eq:riesz} gives on smaller balls
\[
 w_i(x)=H_i(x,0)+b_{N,s}\int |x-y|^{d-N}\chi(y)h_i(y)\,dy,\qquad
 H_i(\cdot,0)\in L^\infty_{\rm loc}.
\]
Indeed, the decomposition uses only the weak equation and the local energy.
If $w_{i-1}\in L^p_{\rm loc}$ with $p>1$, then $\chi h_i\in L^p$.
For $1/p>d/N$, the Hardy--Littlewood--Sobolev inequality yields
\[
 w_i\in L^q_{\rm loc},\qquad \frac1q=\frac1p-\frac dN.
\]
For $1/p<d/N$, write $p'=p/(p-1)$. On a ball of radius $R$,
\[
 \int |x-y|^{d-N}\chi(y)h_i(y)\,dy
 \le C\|\chi h_i\|_p
       \left(\int_0^{2R}\rho^{N-1-(N-d)p'}\,d\rho\right)^{1/p'}<\infty,
\]
where $\operatorname{supp}\chi$ lies in the same ball.
Take $1<p_0<2$ with $N/(dp_0)\notin\mathbb N$. Put
\[
 m=1+\lfloor N/(dp_0)\rfloor,\qquad
 \frac1{p_i}=\frac1{p_0}-i\frac dN\quad(0\le i\le m-1).
\]
Since $w_0\in L^{p_0}_{\rm loc}$, induction gives $w_i\in L^{p_i}_{\rm loc}$
for $i<m$. Now $0<1/p_{m-1}<d/N$, hence $w_m\in L^\infty_{\rm loc}$.
In dimension one restrict to smaller intervals, using independence of the added variable.

For $j\ge2$ choose $1-\epsilon=\lambda_j^{1/m}$ and set $u_j=w_m$.
On $t>b$,
\[
 Q(T_\epsilon^{\circ m}(t))=(1-\epsilon)^m Q(t)=\lambda_j Q(t).
\]
All the maps fix $t\le b$. Therefore
\[
 T_\epsilon^{\circ m}=T_{1/j},\qquad
 u_j=Z(\lambda_j,T_{1/j}(u)|_{D^c}),\qquad
 \min\{u,b\}\le T_{1/j}(u)\uparrow u .
\]
Take $u_1$ to be the harmonic lift for $L$ with exterior data $\min\{u,b\}$.
Energy minimization gives $[u_1]_D\le[\min\{u,b\}]_D\le[u]_D$.
As in Step 1, $u_1$ is locally bounded.
Since $\min\{u,b\}\le T_{1/2}(u)$ on $D^c$ and $Lu_2\ge0=Lu_1$ in $D$,
comparison gives $u_1\le u_2$.
Monotonicity in Lemma~\ref{ap:iteration} now yields
$u_1\le u_j\le u_{j+1}\le u$, with $[u_j]_D\le[u]_D$ for all $j$.

\proofstep{Step 3. Identification of the limit.}
In both cases $\lambda_j f'(u_j)\le f'(u)$ a.e.\ in $D$.
Thus $u_j$ is stable. Write $u_1\le u_j\uparrow v\le u$. We have $v=u$ on $D^c$.
By domination by $|u_1|+|u|$ and $f(u)$, respectively,
\[
 u_j\to v\quad\text{in }L^2(D)\text{ and }L_s^1,\qquad
 \lambda_j f(u_j)\to f(v)\quad\text{in }L^1(D).
\]
Here $f(u)\in L^1(D)$ since $\overline D\subset\Omega$.
Put $d\nu_D=\frac12 c_{n,s}|x-y|^{-n-d}\,dx\,dy$ on $Q_D$.
The increments $u_j(x)-u_j(y)$ are bounded in $L^2(d\nu_D)$ and converge a.e.
Hence they converge weakly to $v(x)-v(y)$ there.
Indeed, first test on sets of finite measure, using uniform integrability in $L^1$,
and then use density of simple functions in $L^2$.
It follows that $v\in H_D^s$ and $Lv=f(v)$ in $D$.

Set $z=u-v\in X(D)$, $z\ge0$, and $z_M=\min\{z,M\}$.
Testing the difference equation by $z_M$ gives
\[
 \mathcal E_D(z,z_M)=\int_D(f(u)-f(v))z_M.
\]
The increments of $z_M$ are bounded by the absolute increments of $z$.
Let $M\to\infty$. Use energy convergence on the left and monotone convergence on the right.
By convexity and stability,
\[
 [z]_D^2=\int_D(f(u)-f(v))z
 \le\int_D f'(u)z^2\le [z]_D^2 .
\]
Define $\mathfrak q(\xi)=[\xi]^2_{\dot H^s}-\int_\Omega f'(u)\xi^2$.
Take $0\not\equiv\psi\in C_c^\infty(\Omega\setminus\overline D)$,
$\psi\ge0$. Approximate $z$ in $X(D)$ by smooth compactly supported tests in $D$. Add $\tau\psi$ before applying stability on $\Omega$ and use Fatou's lemma in \eqref{eq:weak}.
Since $\mathfrak q(z)=0$ and $z\psi=0$,
\[
 0\le\mathfrak q(z+\tau\psi)
 =2\tau\mathcal E(z,\psi)+\tau^2\mathfrak q(\psi)
 \qquad(\tau\in\mathbb R).
\]
Both signs of $\tau$ give $\mathcal E(z,\psi)=0$. But if $z\not\equiv0$,
\[
 \mathcal E(z,\psi)
 =-c_{n,s}\int_D\int_{\operatorname{supp}\psi}
           \frac{z(x)\psi(y)}{|x-y|^{n+d}}\,dy\,dx<0 .
\]
Hence $v=u$. Here we used stability across $\partial D$.
Convexity suffices even when $f$ has affine intervals.

\proofstep{Step 4. Strong convergence.}
Weak convergence of the increments gives
\[
 [u]_D\le\liminf_j[u_j]_D\le\limsup_j[u_j]_D\le[u]_D .
\]
Thus $[u_j-u]_D\to0$ by the Hilbert space norm identity. This proves \eqref{ap:conv}.
For the extensions, Fubini gives
\[
 \int_{\mathcal B_A^+(z)}|U_j-U|\,d\mu
 \le\int_{\mathbb R^n}|u_j(y)-u(y)|
     \left(\int_{\mathcal B_A^+(z)}P_{s,t}(x-y)\,d\mu\right)dy .
\]
For $|y|\le 2(A+|z|+1)$, bound the inner integral by $\int_0^A t^a\,dt$.
For larger $|y|$ use $P_{s,t}(x-y)\le C t^d |y|^{-n-d}$.
The right hand side is at most $C_{A,z}\|u_j-u\|_{L_s^1}\to0$.
\end{proof}


\section{A universal interior Sobolev estimate}\label{sec:sob}

We prove Theorem~\ref{thm:sob} in this section.
See also Xiao~\cite{xiao} for universal energy estimates.
Let $|D|=(-\Delta)^{1/2}$. For a vector $Z=(Z_1,\ldots,Z_m)$ write
\[
 [Z]^2=\sum_{j=1}^m[Z_j]^2_{\dot H^s(\mathbb R^n)}.
\]
The stability inequality will bound $[Z]^2-[|Z|]^2$.
We first give the estimate needed to recover $[Z]^2$.
The other issue is localization. Given $v=\chi u$, we split
\[
 U=P_{s,t}*v+H,\qquad \operatorname{Tr}H=0\quad\text{where }\chi=1 .
\]
Lemma~\ref{lem:local_L1} bounds the local mass of $u$ by that of $U$.
Young's inequality then bounds the local mass of $H$.
Odd reflection gives estimates for its flux. This controls
$Lv-f(u)$ without a separate bound on the exterior data.

\begin{lemma}\label{so:vectorlemma}
Let $n\ge2$, $0<\gamma<1$ and $\varphi\in H^{s+\gamma}(\mathbb R^n)$.
Let $\mathsf L:\mathbb R^{n+1}\to\mathbb R^m$ be linear and injective. Put
\[
 A=(\nabla_x,-|D|)|D|^{\gamma-1}\varphi,\qquad
 F=\mathsf L A+E,\qquad E\in H^s(\mathbb R^n;\mathbb R^m).
\]
Then
\begin{equation}\label{so:vector}
 [A]^2+[F]^2
 \le C(n,s,\mathsf L)\big([F]^2-[|F|]^2+[E]^2\big).
\end{equation}
\end{lemma}

\begin{proof}
Let $p_t=P_{1/2,t}$ and $Y=p_t*|D|^{\gamma-1}\varphi$. Thus
\[
 \widehat{Y}(\xi,t)=e^{-t|\xi|}|\xi|^{\gamma-1}\widehat\varphi(\xi),
 \qquad \Delta Y=0,\qquad \nabla_{x,t}Y=p_t*A.
\]
This formula defines a smooth function for $t>0$ since
$\int_{|\xi|<1}|\xi|^{2\gamma-2}\,d\xi<\infty$.
Let $T=D^3_{x,t}Y$. It is symmetric and
$\sum_i T_{iik}=\partial_k\Delta Y=0$.
For a unit vector $e\in\mathbb R^m$ put $\Pi_e=I-e\otimes e$.
We claim that
\begin{equation}\label{so:tensor}
 |T|^2\le C\sum_{j,k}|\Pi_e\mathsf L(T_{\cdot jk})|^2 .
\end{equation}
If the right-hand side vanishes, $T_{\cdot jk}\in\mathsf L^{-1}(\mathbb Re)$.
This space has dimension at most one. In the one-dimensional case let $q$
span it, $|q|=1$. By symmetry, contraction with any vector orthogonal to
$q$ vanishes in each index. Hence
\[
 T=cq\otimes q\otimes q,\qquad
 0=\sum_iT_{iik}=c q_k,\qquad T=0 .
\]
Compactness on $|T|=|e|=1$ gives \eqref{so:tensor} uniformly in $e$.

Set $J_t(z)=b_n t^2(t+|z|)^{-n-2}$, with $\int J_t=1$.
Differentiation of $p_t(z)=c_n t(t^2+|z|^2)^{-(n+1)/2}$ gives
$t^2|D^2_{z,t}p_t|\le C J_t$.
Fix $(x,t)$ and write
\[
 b=(J_t*|F|)(x),\qquad v=(J_t*F)(x).
\]
Take $e=v/|v|$ if $v\ne0$. Otherwise take any unit vector.
Write $F=|F|\omega$, $|\omega|=1$. Since
$|\Pi_e\omega|^2=1-(e\cdot\omega)^2\le2(1-e\cdot\omega)$, we obtain
\begin{align*}
 (J_t*|\Pi_e F|)^2(x)
 &\le b\,\big(J_t*(|F|\,|\Pi_e\omega|^2)\big)(x)\\
 &\le2b(b-e\cdot v)=2b(b-|v|)\le2(b^2-|v|^2).
\end{align*}
In \eqref{so:tensor}, $\mathsf L T=D^2_{x,t}(p_t*(F-E))$.
We keep $e$ fixed when estimating the derivatives at $(x,t)$. Thus
\begin{align*}
 t^4|D^2_{x,t}(p_t*A)|^2
 &\le C(J_t*|\Pi_e F|)^2+Ct^4|D^2_{x,t}(p_t*E)|^2\\
 &\le C\big((J_t*|F|)^2-|J_t*F|^2\big)+Ct^4|D^2_{x,t}(p_t*E)|^2 .
\end{align*}

Integrate in $dx\,dt/t^{1+2s}$. By Plancherel, for $Z=A,E$,
\begin{align*}
 \int_0^\infty t^{3-2s}\|D^2_{x,t}(p_t*Z)\|_2^2\,dt
 &=4\int |\widehat Z(\xi)|^2|\xi|^4
        \int_0^\infty t^{3-2s}e^{-2t|\xi|}\,dt\,d\xi\\
 &=2^{2s-2}\Gamma(4-2s)[Z]^2 .
\end{align*}
Set
$G(x,y)=|F(x)-F(y)|^2-\big||F(x)|-|F(y)|\big|^2\ge0$.
Expansion of the squares and $J_t(z)=J_t(-z)$ give
\[
 \|J_t*|F|\|_2^2-\|J_t*F\|_2^2
 =\tfrac12\iint(J_t*J_t)(x-y)G(x,y)\,dx\,dy .
\]
Either $|y|\ge |z|/2$ or $|z-y|\ge |z|/2$. Consequently
\[
 (J_t*J_t)(z)\le 2^{n+3}J_t(z),\qquad
 \int_0^\infty\frac{J_t(z)}{t^{1+2s}}\,dt
 =b_n|z|^{-n-2s}\int_0^\infty\frac{\tau^{1-2s}}{(1+\tau)^{n+2}}\,d\tau .
\]
Tonelli's theorem now yields
\[
 [A]^2\le C\iint \frac{G(x,y)}{|x-y|^{n+2s}}\,dx\,dy+C[E]^2
 \le C\big([F]^2-[|F|]^2+[E]^2\big).
\]
Use $[F]^2\le2\|\mathsf L\|^2[A]^2+2[E]^2$ to conclude.
\end{proof}

We shall also use the following reflection argument in the compactness theorem.

\begin{lemma}\label{so:odd}
Suppose $H\in H^1(\mathcal B_R^+,d\mu)$,
$\Delta_a H=0$ in $\mathcal B_R^+$ and $\operatorname{Tr}H=0$ on $B_R$.
Then its odd reflection is $|t|^a$-harmonic in $\mathcal B_R$.
For $r<R$ and every multi-index $\beta$,
\[
 \big\|\partial_x^\beta\partial_\nu^a H\big\|_{L^\infty(B_r)}
 \le C(n,s,r,R,\beta)\int_{\mathcal B_R^+}|H|\,d\mu .
\]
\end{lemma}
\begin{proof}
The zero trace gives a weighted $H^1$ odd reflection. Indeed the piecewise
weak derivatives have zero jump term at the base. One may check this in
$W^{1,1}$ by $\int_{\mathcal B_R^+}t^{-a}\,dx\,dt<\infty$.
For $\psi\in C_c^\infty(\mathcal B_R)$ let
$\varphi(x,t)=\psi(x,t)-\psi(x,-t)$. Then $|\varphi|\le Ct$.
Choose $\zeta_\epsilon(t)=0$ for $t<\epsilon$ and $1$ for $t>2\epsilon$,
with $|\zeta_\epsilon'|\le C/\epsilon$. Thus
\[
 \|\varphi-\zeta_\epsilon\varphi\|_{H^1(d\mu)}^2
 \le C\int_0^{2\epsilon}(1+t^2/\epsilon^2)t^a\,dt
 \le C\epsilon^{1+a}.
\]
Test with $\zeta_\epsilon\varphi$ and let $\epsilon\downarrow0$.
Reflection gives the assertion.

Put $M_H=\int_{\mathcal B_R^+}|H|\,d\mu$. By the tangential estimates
in Lemma~\ref{lem:weighted_harmonic},
$\|\partial_x^\beta H\|_{L^\infty(\mathcal B_{r'}^+)}\le C_\beta M_H$
for $r<r'<R$. Choose $t_0>0$ with $B_r\times(0,2t_0)\subset\mathcal B_{r'}^+$.
Interior estimates at height $t_0$ give
$|\partial_t\partial_x^\beta H(x,t_0)|\le C_\beta M_H$ for $x\in B_r$.
The equation yields
\[
 t^a\partial_t\partial_x^\beta H(x,t)
 =t_0^a\partial_t\partial_x^\beta H(x,t_0)
  +\int_t^{t_0}z^a\Delta_x\partial_x^\beta H(x,z)\,dz .
\]
The omitted integral over $(0,t)$ is bounded by $C_\beta M_Ht^{a+1}$.
Hence $t^a\partial_t\partial_x^\beta H$ converges uniformly on $B_r$ as $t\downarrow0$.
Integration by parts above height $t$ identifies the limiting flux.
\end{proof}

\begin{proof}[Proof of Theorem~\ref{thm:sob}]
First let $n\ge2$. Assume $u\in L^\infty_{\mathrm{loc}}(B_1)$ and
$\operatorname*{ess\,sup}_K u<S$ on compact subsets $K$.
We first justify the regularity needed for the tests. Take
$B_\rho\Subset B_{\rho'}\Subset B_1$ and $\chi_0\in C_c^\infty(B_1)$
equal to one on $B_{\rho'}$. Then $\chi_0u$ is bounded on $\mathbb R^n$.
For $x\in B_\rho$, in distributions,
\[
 L(\chi_0u)=h+e_0,\qquad
 e_0(x)=c_{n,s}\int_{\mathbb R^n}
             \frac{(1-\chi_0(y))u(y)}{|x-y|^{n+d}}\,dy .
\]
Since $|x-y|\ge\rho'-\rho$ on the support of the integrand,
\[
 \|D^j e_0\|_{L^\infty(B_\rho)}
 \le C_{j,\rho,\rho',\chi_0}\|u\|_{L_s^1}\qquad(j\ge0).
\]
Now $h$ is locally bounded. The interior estimates for $L$ in \cite{frro},
applied to $\chi_0u$ on smaller balls, give
$u\in C^\sigma_{\mathrm{loc}}(B_1)$ for $0<\sigma<\min(d,1)$.
The local range of $u$ stays in compact subintervals of $(-\infty,S)$.
Hence $f$ is Lipschitz there. By the same localization and the Schauder estimate,
for $0<\sigma<1$,
\[
 u\in C^\sigma_{\mathrm{loc}}
 \ \Longrightarrow\ h\in C^\sigma_{\mathrm{loc}}
 \ \Longrightarrow\ u\in C^{\sigma'}_{\mathrm{loc}}
 \quad(0<\sigma'<\sigma+d,\ \sigma'\notin\mathbb N).
\]
Increase $\sigma$ by a number in $(d/4,d/2)$ at each step, avoiding integers.
After finitely many steps the exponent exceeds one. Then $h$ is locally
Lipschitz, hence locally $C^{1-\epsilon}$ for $0<\epsilon<1$.
One more application gives $u\in C^{1+d-\epsilon}_{\mathrm{loc}}$
whenever $1+d-\epsilon\notin\mathbb N$. We use only finiteness of these norms.

Let $M=\int_{\mathcal B_R^+}|U|\,d\mu$ and $D_w=n+2-d$.
The final Poisson kernel bound in the proof of Theorem~\ref{thm:approx} gives
$M\le C_R\|u\|_{L_s^1}<\infty$. When $R=1$, apply
\eqref{eq:traceL1} with any intermediate outer radius strictly below $1$.
If $M=0$, this estimate gives $u=h=0$ on $B_R$.
Otherwise set $m=R^{-D_w}M$. The change of variables
\[
 \widetilde u(z)=u(Rz)/m,\qquad
 \widetilde f(b)=R^d f(mb)/m,\qquad
 \widetilde U(Z)=U(RZ)/m
\]
preserves the equation and stability. Indeed $\widetilde f'(b)=R^df'(mb)$
and $[\phi(\cdot/R)]_{\dot H^s}^2=R^{n-d}[\phi]^2_{\dot H^s}$.
It suffices to take $R=M=1$.

\proofstep{Step 1. Localization.}
Fix
\[
 \begin{gathered}
 r<r_*<R_*<R_1<R_2<R_3<R_4<1,\\
 0\le\chi\le1,\qquad \chi\in C_c^\infty(B_{R_4}),\qquad
 \chi=1\ \text{on }B_{R_3},\qquad v=\chi u .
 \end{gathered}
\]
Choose the gaps proportional to $1-r$. Below $C$ may depend on
$n,s,\gamma,r$. By \eqref{eq:traceL1},
$\|v\|_1+\int_{B_{R_4}}h\le C$.
For $H=U-P_{s,t}*v$,
\[
 \operatorname{Tr}H=0\ \text{on }B_{R_3},\qquad
 \int_{\mathcal B_{R_3}^+}|H|\,d\mu
 \le 1+\|v\|_1\int_0^{R_3} t^a\,dt\le C .
\]
Since $\partial_\nu^a H=\kappa_s(h-Lv)$ there,
Lemma~\ref{so:odd} gives
\begin{equation}\label{so:cut}
 Lv=h+e\quad\text{in }B_{R_2},\qquad
 \|e\|_{C^k(B_{R_2})}\le C_k\quad(k\ge0).
\end{equation}

\proofstep{Step 2. A family of positive kernels.}
For $i=1,\ldots,n$ and both signs put
\[
 B_{i,\pm}v(x)=\int_{\mathbb R^n}(v(x)-v(x+z))K_{i,\pm}(z)\,dz,\qquad
 K_{i,\pm}(z)=\frac{c_\gamma^*}{|z|^{n+\gamma}}
      \left(1\mp\epsilon_0\frac{z_i}{|z|}\right).
\]
Choose $c_\gamma^*>0$ so the even part has multiplier $|\xi|^\gamma$.
The odd part is computed in polar coordinates. For $q\ne0$,
\[
 \int_0^\infty\frac{\sin(rq)}{r^{1+\gamma}}\,dr
 =\operatorname{sgn}(q)|q|^\gamma
 \frac{\Gamma(1-\gamma)\sin(\pi\gamma/2)}{\gamma}.
\]
Indeed integration by parts reduces the integral at $q=1$ to
$\gamma^{-1}\int_0^\infty r^{-\gamma}\cos r\,dr$.
Insert $e^{-\delta r}$ and take the real part of
$\Gamma(1-\gamma)(\delta-i)^{\gamma-1}$ as $\delta\downarrow0$.
Rotating the polar axis to $\xi/|\xi|$ gives
\[
 \int_{\mathbb S^{n-1}}\theta_i\operatorname{sgn}(\theta\cdot\xi)
 |\theta\cdot\xi|^\gamma\,d\theta
 =\xi_i|\xi|^{\gamma-1}\int_{\mathbb S^{n-1}}|\theta_1|^{1+\gamma}\,d\theta.
\]
Thus, with $b_0=c(n,\gamma)\epsilon_0>0$,
\begin{equation}\label{so:sym}
 m_{i,\pm}(\xi)=|\xi|^\gamma\pm i b_0\xi_i|\xi|^{\gamma-1},
 \qquad LB_{i,\pm}v=B_{i,\pm}Lv .
\end{equation}
The commutation identity is distributional. Both Fourier transforms equal
$|\xi|^d m_{i,\pm}(\xi)\widehat v(\xi)$. Indeed, $v$ is compactly supported
and bounded, so this product is locally integrable and has at most polynomial growth.
Put $\delta=d-\gamma$. Since $0<\delta<s<1$ and $n\ge2$, $\delta+1<n$.
Write $I_\sigma(z)=b_{n,\sigma}|z|^{\sigma-n}$ for the Riesz kernel
with convolution multiplier $|\xi|^{-\sigma}$. Then
\begin{equation}\label{so:riesz}
 B_{i,\pm}v=G_{i,\pm}*Lv,\qquad G_{i,\pm}=I_\delta\pm b_0\partial_i I_{\delta+1}.
\end{equation}
Here $Lv$ is bounded and is $O(|x|^{-n-d})$ at infinity.
To check the identity at frequency zero as well, take a Schwartz test $\psi$.
Suppress the indices and put $\check G(z)=G(-z)$. Then
\[
 \widehat{\check G*\psi}(\xi)=m(-\xi)|\xi|^{-d}\widehat\psi(\xi)\in L^1,
\]
since $|m(-\xi)||\xi|^{-d}\le C|\xi|^{-\delta}$ and $\delta<n$.
Fourier inversion and $Lv\in L^1$ give, by Fubini,
\begin{align*}
 \int (G*Lv)\psi
 &=\int Lv\,(\check G*\psi)
 =\int\widehat{Lv}(\xi)m(\xi)|\xi|^{-d}\widehat\psi(-\xi)\,d\xi\\
 &=\int\widehat v(\xi)m(\xi)\widehat\psi(-\xi)\,d\xi
 =\int (Bv)\psi .
\end{align*}
Since $|\partial_i I_{\delta+1}(z)|\le C I_\delta(z)$, choose
$0<\epsilon_0<1$ so small that $0\le G_{i,\pm}\le2I_\delta$.
Also $K_{i,\pm}>0$. Use $j$ for any of the $2n$ indices.

Let $0\le\chi_2\le1$ belong to $C_c^\infty(B_{R_2})$, with
$\chi_2=1$ on $B_{R_1}$. Split
\[
 Lv=\chi_2 h+\chi_2 e+(1-\chi_2)Lv .
\]
For $x\in B_{R_*}$ both functions
\[
 \Psi_x(y)=(1-\chi_2(y))G_j(x-y)
 \quad\text{and}\quad
 \Psi_x(y)=(1-\chi_2(y))K_j(y-x)
\]
have $C^2$ norm bounded by $C$. The symmetric second difference formula gives
\begin{align*}
 \|L\Psi_x\|_\infty
 &\le C\left(\|D^2\Psi_x\|_\infty\int_0^1 t^{1-d}\,dt+
               \|\Psi_x\|_\infty\int_1^\infty t^{-1-d}\,dt\right)\le C,\\
 \left|\int\Psi_x Lv\right|
 &=\left|\int v L\Psi_x\right|\le C\|v\|_1\le C.
\end{align*}
To justify the identity, test first with $\chi(y/N)\Psi_x(y)$.
The $C^2$ bounds are uniform in $N\ge1$. The second differences converge by
domination. Now let $N\to\infty$ and use $Lv\in L^1$.
It follows that, on $B_{R_*}$,
\[
 \left|B_jv-G_j*(\chi_2h)\right|
 \le C+\|\chi_2e\|_\infty\int_{B_2}G_j\le C.
\]
Also, by $h\ge0$ and Fubini,
\[
 G_j*(\chi_2h)\ge0,\qquad
 \int_{B_{R_*}}G_j*(\chi_2h)
 \le\int_{B_2}G_j\int_{B_{R_2}}h\le C.
\]
Thus
\begin{equation}\label{so:bj-1}
 B_jv\ge-C\quad\text{in }B_{R_*},\qquad
 \int_{B_{R_*}}|B_jv|\le C .
\end{equation}

\proofstep{Step 3. The linearized equation.}
By \eqref{eq:traceL1}, there exists $y_*\in B_{R_*}$
with $|b|+f(b)\le C$, $b=u(y_*)$. For $x\in B_{R_*}$ and $y\in B_{R_2}$, convexity gives
\[
 \begin{aligned}
 h(x)-h(y)&\le f'(u(x))(u(x)-u(y)),\\
 h(x)&\le f(b)+f'(u(x))(u(x)-b).
 \end{aligned}
\]
In the following integrals terms multiplied by $\chi_2$ are taken only on
its support. There $v=u$. Thus
\begin{align*}
 & B_j(\chi_2h)(x)-f'(u(x))B_jv(x)\\
 &=\int\chi_2(y)\big(h(x)-h(y)-f'(u(x))(u(x)-u(y))\big)K_j(y-x)\,dy\\
 &\quad+\int(1-\chi_2(y))\big(h(x)-f'(u(x))(u(x)-v(y))\big)K_j(y-x)\,dy\\
 &\le\int(1-\chi_2(y))\big(f(b)+f'(u(x))(v(y)-b)\big)K_j(y-x)\,dy\\
 &\le C(1+f'(u(x))).
\end{align*}
Here the first integral is nonpositive by $K_j\ge0$.
In the last integral $|y-x|\ge R_1-R_*$ and $\|v\|_1\le C$.
Moreover, for any bounded $C^1$ function $\psi$ with bounded gradient,
\[
 \|B_j\psi\|_\infty+\|B_j^*\psi\|_\infty
 \le C\left(\|\nabla\psi\|_\infty\int_0^1 t^{-\gamma}\,dt
             +\|\psi\|_\infty\int_1^\infty t^{-1-\gamma}\,dt\right).
\]
The adjoint corresponds to $K_j(-z)$. Apply this estimate to $\chi_2e$.
For the last part of $Lv$ use the estimate on $\Psi_x$ in Step 2. Hence
\[
 |B_j(\chi_2 e)|+|B_j((1-\chi_2)Lv)|\le C
 \quad\text{on }B_{R_*}.
\]
By \eqref{so:sym}, $LB_jv\le f'(u)B_jv+C(1+f'(u))$ in distributions there.
Choose $C_0$ larger than this $C$ and the constant in \eqref{so:bj-1}.
Put $w_j=B_jv+C_0$ and $W=(w_j)_j$. We have proved
\begin{equation}\label{so:w}
 w_j\ge0,\qquad Lw_j\le f'(u)w_j+C\quad\text{in }B_{R_*},\qquad
 \int_{B_{R_*}}|W|\le C .
\end{equation}

\proofstep{Step 4. Stability.}
Let $r_*\le b_1<b_2\le R_*$, $\ell=b_2-b_1$ and $D_q=B_{b_1+q\ell}$.
Choose smooth cutoffs $0\le\eta,\zeta\le1$ with
\[
 \eta=1\ \text{in }D_0,\quad \operatorname{supp}\eta\subset D_{1/3},\qquad
 \zeta=1\ \text{in }D_{2/3},\quad \operatorname{supp}\zeta\subset D_1.
\]
Take their derivatives of order $k$ bounded by $C_k\ell^{-k}$.
Below $P>0$ denotes an exponent independent of the radii.
We may increase it finitely many times.

The initial qualitative regularity gives $v\in H^{s+\gamma}$.
Indeed a compactly supported $C^\tau$ function belongs to $H^\lambda$
for $0\le\lambda<\tau$ by the difference quotient formula.
Here $s+\gamma<1+d$. Thus $B_jv\in H^s$ and
$\eta^2 w_j,|\eta W|\in H^s$.
Both tests are nonnegative and supported inside $B_{R_*}$.
Mollification is admissible since $f'(u)$ is locally bounded.
Test \eqref{so:w} with $\eta^2w_j$ and stability with $|\eta W|$.
Then
\begin{equation}\label{so:stab}
 \sum_j\mathcal E(w_j,\eta^2w_j)
 \le\int f'(u)|\eta W|^2+C\int\eta^2\sum_jw_j
 \le[|\eta W|]^2+C .
\end{equation}
Expanding the products gives
\[
 [\eta w_j]^2-\mathcal E(w_j,\eta^2w_j)
 =\frac{c_{n,s}}2\iint
 \frac{w_j(x)w_j(y)(\eta(x)-\eta(y))^2}{|x-y|^{n+d}}\,dx\,dy.
\]
Insert $1=\zeta(x)\zeta(y)+(1-\zeta(x)\zeta(y))$.
Using $2|ab|\le a^2+b^2$, the first part is bounded in modulus by
\[
 C\|w_j\|_{L^2(D_1)}^2
 \left(\ell^{-2}\int_0^\ell t^{1-d}\,dt+\int_\ell^\infty t^{-1-d}\,dt\right)
 \le C\ell^{-d}\|w_j\|_{L^2(D_1)}^2 .
\]
In the second part, use $\eta\zeta=\eta$. The mixed product
$\eta(x)\eta(y)(1-\zeta(x)\zeta(y))$ vanishes. By symmetry this part equals
\[
 c_{n,s}\int \eta(x)^2w_j(x)\langle w_j,\Psi_x\rangle\,dx,\qquad
 \Psi_x(y)=(1-\zeta(y))|x-y|^{-n-d}.
\]
For $x\in\operatorname{supp}\eta$, $\Psi_x$ vanishes on $B_{\ell/3}(x)$.
The adjoint estimate in Step 3 gives
\begin{align*}
 |\langle w_j,\Psi_x\rangle|
 &\le\|v\|_1\|B_j^*\Psi_x\|_\infty+C_0\|\Psi_x\|_1\\
 &\le C\left(\ell^{-n-d-1}+\ell^{-d}\right).
\end{align*}
Here one may again truncate $\Psi_x$ at infinity.
Combining \eqref{so:w} and \eqref{so:stab}, we find
\begin{equation}\label{so:gap}
 [\eta W]^2-[|\eta W|]^2
 \le C\ell^{-P}\left(1+\|W\|_{L^2(D_1)}^2\right).
\end{equation}

\proofstep{Step 5. Cutoff errors.}
Set $B_0=|D|^\gamma$. For $B=B_0$ or $B_j$ and $\sigma\in\{0,s\}$, put
\[
 [\psi,B]z=\psi Bz-B(\psi z),\qquad t_\sigma=(\sigma+\gamma-1)_+.
\]
We claim
\begin{equation}\label{so:comm}
 \|[\psi,B]z\|_{H^\sigma}\le C\ell^{-P}\|z\|_{H^{t_\sigma}}
\end{equation}
for every smooth cutoff $\psi$ supported in $D_1$ with the same derivative
bounds as $\eta$. Let $m$ be the multiplier of $B$ and
$\langle\xi\rangle=(1+|\xi|^2)^{1/2}$. By homogeneity and smoothness off zero,
\[
 |m(\xi+k)-m(\xi)|\le
 \begin{cases}
 C|k||\xi|^{\gamma-1},&|\xi|\ge\max\{1,2|k|\},\\
 C\langle k\rangle^\gamma,&|\xi|<\max\{1,2|k|\}.
 \end{cases}
\]
In the second case $|\xi+k|\le1+3|k|$. In both cases
\[
 \langle\xi+k\rangle^\sigma |m(\xi+k)-m(\xi)|
 \le C\langle k\rangle^{1+\sigma+\gamma}\langle\xi\rangle^{t_\sigma}.
\]
The Fourier transform of $[\psi,B]z$ at $\omega$ equals
\[
 (2\pi)^{-n/2}\int\widehat\psi(k)
 (m(\omega-k)-m(\omega))\widehat z(\omega-k)\,dk .
\]
Take an integer $N>n+3$. Integration by parts gives
$|\widehat\psi(k)|\le C_N\ell^{-N}\langle k\rangle^{-N}$.
Young's inequality now yields \eqref{so:comm}.

We localize this bound. Let $\psi_1=1$ within distance $c\ell$ of
$\operatorname{supp}\psi$, for some fixed $c>0$. Take $\psi_1$ supported
in $D_1$ whenever the gap allows. Then
\[
 [\psi,B]((1-\psi_1)v)=\psi B((1-\psi_1)v)
 =-\psi(x)\int(1-\psi_1(y))v(y)K(y-x)\,dy ,
\]
with the even kernel for $B_0$. On the support of the integrand,
$|K|+|\nabla K|\le C\ell^{-n-\gamma-1}$. Thus
\begin{equation}\label{so:comm-local}
 \|[\psi,B]v\|_{H^\sigma}
 \le C\ell^{-P}\big(\|\psi_1 v\|_{H^{t_\sigma}}+\|v\|_1\big).
\end{equation}
Define $N(b)=\int_{B_b}(|W|^2+|v|^2)$. Choose two more cutoffs
$\zeta_0,\zeta_1$ with the same derivative bounds and
\[
 \zeta_0=1\ \text{in }D_{1/2},\quad \operatorname{supp}\zeta_0\subset D_{2/3},
 \qquad \zeta_1=1\ \text{in }D_{5/6},\quad
 \operatorname{supp}\zeta_1\subset D_1 .
\]
By \eqref{so:sym}, $B_0v=(2n)^{-1}\sum_jw_j-C_0$.
For $\psi=\eta,\zeta_0$ we obtain, by \eqref{so:comm-local} with $\psi_1=\zeta_1$ and $t_0=0$,
\begin{align*}
 \|\psi v\|_{H^\gamma}^2
 &\le C\|\psi v\|_2^2+C\|B_0(\psi v)\|_2^2\\
 &\le C\big(1+N(b_2)+\|[\psi,B_0]v\|_2^2\big)
 \le C\ell^{-P}(1+N(b_2)).
\end{align*}
Use \eqref{so:comm-local} again with $\psi=\eta$, $\psi_1=\zeta_0$, $\sigma=s$.
Since $t_s<\gamma$, it follows that
\[
 E_j=[\eta,B_j]v+C_0\eta,\qquad
 \sum_j\|E_j\|_{H^s}^2
 \le C\ell^{-P}\big(1+\|\zeta_0v\|_{H^\gamma}^2\big)
 \le C\ell^{-P}(1+N(b_2)).
\]
We have $\eta w_j=B_j(\eta v)+E_j$. Hence $F=\eta W=\mathsf L A+E$,
where $A$ is as in Lemma~\ref{so:vectorlemma} for $\varphi=\eta v$, and
\[
 \mathsf L_{i,\pm}(z,z_{n+1})=\pm b_0z_i-z_{n+1}.
\]
Adding and subtracting the two signs recovers $z_{n+1}$ and every $z_i$.
Thus $\mathsf L$ is injective. Moreover,
$[A]^2=2\int|\xi|^{2(s+\gamma)}|\widehat{\eta v}|^2\,d\xi$.
By Lemma~\ref{so:vectorlemma}, \eqref{so:gap} and the last estimates,
\begin{equation}\label{so:boot}
 [\eta W]^2+\|\eta v\|_{H^{s+\gamma}}^2
 \le C\ell^{-P}(1+N(b_2)).
\end{equation}

\proofstep{Step 6. Absorption.}
For $\sigma>0$, write $[z]_{\dot H^\sigma}^2=\int|\xi|^{2\sigma}|\widehat z|^2$.
For $0<\epsilon<1$,
\begin{align*}
 \|z\|_2^2
 &\le\int_{|\xi|\le\epsilon^{-1/(2\sigma)}}|\widehat z|^2\,d\xi
       +\epsilon\int|\xi|^{2\sigma}|\widehat z|^2\,d\xi\\
 &\le C\epsilon^{-n/(2\sigma)}\|z\|_1^2+\epsilon[z]^2_{\dot H^\sigma}.
\end{align*}
Apply this to $(\eta W,s)$ and $(\eta v,s+\gamma)$.
By Step 1 and \eqref{so:w}, their $L^1$ norms are bounded.
Since $\eta=1$ in $B_{b_1}$, \eqref{so:boot} gives
\[
 N(b_1)\le C\epsilon^{-n/(2s)}+C\epsilon\ell^{-P}(1+N(b_2)).
\]
Choose $\epsilon=c\theta\ell^P$ with $c>0$ small. For any $0<\theta<1$,
\[
 N(b_1)\le\theta N(b_2)+C_\theta(b_2-b_1)^{-Q},\qquad Q=Pn/(2s).
\]
For $r_*\le b<R_*$ put $b_i=R_*-(R_*-b)2^{-i}$. Fix $\theta 2^Q<1$.
Iteration gives
\[
 N(b)\le\theta^kN(R_*)+
 C_\theta\left(\frac{2}{R_*-b}\right)^Q
 \sum_{i=0}^{k-1}(\theta2^Q)^i .
\]
The qualitative regularity gives $N(R_*)<\infty$ for each solution.
Let $k\to\infty$. Use the resulting bound at $b=(r_*+R_*)/2$.
Applying \eqref{so:boot} with $b_1=r_*$, $b_2=b$, we obtain
\[
 \|\eta v\|_{H^{s+\gamma}}\le C,\qquad
 \|L(\eta v)\|_{H^{\gamma-s}}\le C\|\eta v\|_{H^{s+\gamma}}\le C .
\]
Put $r_1=(r+r_*)/2$. On $B_{r_1}$, $u=\eta v$ and
$h=L(\eta v)+L((1-\eta)v)-e$ by \eqref{so:cut}.
Since $r_1<r_*$,
\[
 L((1-\eta)v)(x)=-c_{n,s}\int
 \frac{(1-\eta(y))v(y)}{|x-y|^{n+d}}\,dy,\qquad
 \|L((1-\eta)v)\|_{C^1(B_{r_1})}\le C\|v\|_1 .
\]
Take $\chi_1\in C_c^\infty(B_{r_1})$ equal to one on $B_r$. Then
\[
 h=\mathfrak h:=L(\eta v)+\chi_1\big(L((1-\eta)v)-e\big)
 \qquad\text{on }B_r ,
\]
where we extend the cutoff term by zero. By \eqref{so:cut} and $0<\gamma-s<1$,
\[
 \begin{aligned}
 \|h\|_{H^{\gamma-s}(B_r)}
 &\le\|\mathfrak h\|_{H^{\gamma-s}(\mathbb R^n)}\\
 &\le C+C\|\chi_1\big(L((1-\eta)v)-e\big)\|_{H^1(\mathbb R^n)}
 \le C.
 \end{aligned}
\]
Undoing the normalization gives \eqref{so:main}.

\proofstep{Step 7. Energy solutions.}
Set $R'=(r+R)/2$. Choose $D$ with $B_{R'}\Subset D\Subset B_1$.
By Theorem~\ref{thm:approx}, the approximants solve $Lu_j=\lambda_j f(u_j)$
in $D$ and are locally bounded there. If $S<\infty$, then $u_j\le S-1/j$.
Also,
\[
 u_j\to u\ \text{in }L^2(D),\qquad
 \lambda_j f(u_j)\to h\ \text{in }L^1_{\rm loc}(D),\qquad
 U_j\to U\ \text{in }L^1(\mathcal B_{R'}^+,d\mu).
\]
Apply the preceding estimate on $B_r\subset B_{R'}$.
Weak compactness and these limits identify both weak limits. Hence
\begin{align*}
 \|u\|_{H^{s+\gamma}(B_r)}+\|h\|_{H^{\gamma-s}(B_r)}
 &\le\liminf_{j\to\infty}
 \left(\|u_j\|_{H^{s+\gamma}(B_r)}+\|\lambda_j f(u_j)\|_{H^{\gamma-s}(B_r)}\right)\\
 &\le C\int_{\mathcal B_{R'}^+}|U|\,d\mu .
\end{align*}

\proofstep{Step 8. Dimension one.}
As in Lemma~\ref{lem:lift}, set
$\widetilde u(x,z)=u(x)$ on $\mathbb R^2$.
Then $\widetilde u$ solves the same equation on $B_1^{(1)}\times\mathbb R$,
is stable there and has extension $\widetilde U(x,z,t)=U(x,t)$.
Apply the two-dimensional estimate at radii $R'=(r+R)/2$ and $R$.
Fubini gives
\[
 \int_{\mathcal B_R^{+,2}}|\widetilde U|\,d\mu
 \le 2R\int_{\mathcal B_R^{+,1}}|U|\,d\mu .
\]
Take smooth cutoffs with $\chi_1=1$ on $B_r^{(1)}$, $\chi_2\ne0$ and
$\operatorname{supp}(\chi_1\otimes\chi_2)\Subset B_{R'}^{(2)}$.
For $(g,\sigma)=(u,s+\gamma),(h,\gamma-s)$ let $\widetilde g(x,z)=g(x)$.
By the Fourier norm and boundedness of multiplication by a smooth cutoff,
\begin{align*}
 \|\chi_1 g\|_{H^\sigma(\mathbb R)}^2\|\chi_2\|_2^2
 &\le\iint(1+\xi^2+\zeta^2)^\sigma
 |\widehat{\chi_1g}(\xi)|^2|\widehat{\chi_2}(\zeta)|^2\,d\xi\,d\zeta\\
 &\le C\|\widetilde g\|_{H^\sigma(B_{R'}^{(2)})}^2 .
\end{align*}
The last bound follows by taking the infimum over all full-space extensions.
This finishes the proof.
\end{proof}


\section{Local compactness and closedness}\label{sec:closed}

\begin{theorem}[Strong local compactness]\label{thm:closed}
Let $(u_k,f_k)\in\mathcal S_s(B_1)$ with endpoints $S_k=S_{f_k}\le+\infty$.
Let $h_k=f_k(u_k)$ and $U_k=P_{s,t}*u_k$. Assume
\begin{equation}\label{cl:bound}
 M:=\sup_k\int_{\mathcal B_1^+}|U_k|\,d\mu<\infty .
\end{equation}
Fix $s<\gamma<\min\{d,1\}$.
There exist a subsequence, $U$, $v=\operatorname{Tr}U$ and $h$ such that,
for $0<r<1$ and $s<\gamma'<\gamma$,
\begin{equation}\label{cl:convergences}
\begin{aligned}
 u_k&\rightharpoonup v &&\text{in }H^{s+\gamma}(B_r),&
 u_k&\to v &&\text{in }H^{s+\gamma'}(B_r),\\
 h_k&\rightharpoonup h &&\text{in }H^{\gamma-s}(B_r),&
 h_k&\to h &&\text{in }H^{\gamma'-s}(B_r),\\
 U_k&\to U &&\text{in }H^1(\mathcal B_r^+,d\mu).
\end{aligned}
\end{equation}
Let $T=\operatorname*{ess\,sup}_{B_1}v$.
There exists a nonnegative, nondecreasing convex function
$g\in C^{0,1}_{\mathrm{loc}}((-\infty,T))$ with
\[
 f_k\to g\quad\text{locally uniformly on }(-\infty,T),\qquad
 h=g(v)\quad\text{a.e.},\qquad g'_-(v)\in L^1_{\mathrm{loc}}(B_1).
\]
Local uniform convergence includes eventual containment of each compact subinterval in $(-\infty,S_k)$. Here $g'_-$ denotes the left derivative. When $T<\infty$ use the left
limits at $T$, allowing $+\infty$. The displayed conclusions imply finiteness a.e.\ after composition with $v$. For $\Phi\in C_c^\infty(\mathcal B_1^+\cup B_1)$ and
$\phi\in C_c^\infty(B_1)$,
\begin{equation}\label{cl:ext}
\begin{aligned}
 \int_{\mathcal B_1^+}\nabla U\cdot\nabla\Phi\,d\mu
 &=\kappa_s\int_{B_1}g(v)\Phi_0 ,\\
 \kappa_s\int_{B_1}g'_-(v)\Phi_0^2
 &\le\int_{\mathcal B_1^+}|\nabla\Phi|^2\,d\mu,\qquad
 \int_{B_1}g'_-(v)\phi^2\le[\phi]_{\dot H^s}^2 .
\end{aligned}
\end{equation}
\end{theorem}

\begin{proof}
\proofstep{Step 1. Compactness of the traces and sources.}
By Theorem~\ref{thm:sob}, for $R<1$,
\[
 \sup_k\big(\|u_k\|_{H^{s+\gamma}(B_R)}
 +\|h_k\|_{H^{\gamma-s}(B_R)}\big)
 \le C_{n,s,\gamma,R} M .
\]
Use Rellich compactness on $B_R$. Take a diagonal subsequence as
$R\uparrow1$, $\gamma'\uparrow\gamma$. This gives the first two lines of
\eqref{cl:convergences}. In particular
\[
 u_k\to v\quad\text{in }H^s_{\rm loc}(B_1),\qquad
 h_k\to h\quad\text{in }L^2_{\rm loc}(B_1).
\]
After another extraction, both convergences hold a.e. in $B_1$.

\proofstep{Step 2. Compactness of the extensions.}
Fix $0<r<r_1<r_2<R<1$. Choose $\chi\in C_c^\infty(B_R)$
equal to one on $B_{r_2}$. Write
\[
 z_k=\chi u_k,\qquad z=\chi v,\qquad
 Z_k=P_{s,t}*z_k,\qquad Z=P_{s,t}*z .
\]
Use zero outside $B_R$ in the definition of $z_k,z$.
For any extension $w\in H^s(\mathbb R^n)$ of $(u_k-v)|_{B_R}$,
\[
 \|z_k-z\|_{H^s(\mathbb R^n)}=\|\chi w\|_{H^s(\mathbb R^n)}
 \le C_\chi\|w\|_{H^s(\mathbb R^n)} .
\]
Indeed use $|\chi(x)-\chi(y)|\le C\min(1,|x-y|)$ in the difference integral.
Taking the infimum gives
$\|z_k-z\|_{H^s(\mathbb R^n)}\le C_\chi\|u_k-v\|_{H^s(B_R)}\to0$.
By the extension energy identity and $\|P_{s,t}\|_1=1$,
\begin{align*}
 \int_{\mathbb R^{n+1}_+}|\nabla Z_k-\nabla Z|^2\,d\mu
 &=\kappa_s[z_k-z]_{\dot H^s}^2\to0,\\
 \int_0^R t^a\|Z_k(\cdot,t)-Z(\cdot,t)\|_2^2\,dt
 &\le\frac{R^{a+1}}{a+1}\|z_k-z\|_2^2\to0.
\end{align*}

Let $H_k=U_k-Z_k$. Its trace vanishes on $B_{r_2}$.
By Lemma~\ref{so:odd}, the odd reflection $\widehat H_k$ satisfies
\[
 \operatorname{div}(|t|^a\nabla\widehat H_k)=0\quad\text{in }\mathcal B_{r_2}.
\]
By \eqref{cl:bound} and the bound on $Z_k$,
\[
 \int_{\mathcal B_{r_2}}|\widehat H_k|\,d\widetilde\mu
 \le 2M+2\mu(\mathcal B_{r_2}^+)^{1/2}
       \|Z_k\|_{L^2(\mathcal B_{r_2}^+,d\mu)}\le C .
\]
The preceding bound and Lemma~\ref{lem:weighted_harmonic} give, for some $\eta_0=\eta_0(n,s)>0$,
\[
 \sup_k\|\widehat H_k\|_{C^{\eta_0}(\overline{\mathcal B_{r_1}})}\le C.
\]
Take a uniformly convergent subsequence. Write $D_{kj}=\widehat H_k-\widehat H_j$.
Test its equation with $\eta^2D_{kj}$, where $\eta=1$ on $\mathcal B_r$
and $\eta\in C_c^\infty(\mathcal B_{r_1})$. We obtain
\[
 \int_{\mathcal B_r}|\nabla D_{kj}|^2\,d\widetilde\mu
 \le4\int_{\mathcal B_{r_1}} D_{kj}^2|\nabla\eta|^2\,d\widetilde\mu
 \le C_{r,r_1}\|D_{kj}\|_\infty^2\to0 .
\]
Since $U_k=Z_k+H_k$, another diagonal extraction gives the last line
of \eqref{cl:convergences}. To identify the trace, for smooth $W$ and
$0<t<\tau$ use
\[
 |W(x,t)-W(x,0)|^2
 \le\frac{t^{1-a}}{1-a}\int_0^t z^a|W_t(x,z)|^2\,dz .
\]
Average in $t\in(\tau/2,\tau)$ and integrate over a smaller disk $B'$.
Taking $B'\times(0,\tau)\subset\mathcal B_r^+$ gives
$\|\operatorname{Tr} W\|_{L^2(B')}\le C_\tau\|W\|_{H^1(\mathcal B_r^+,d\mu)}$.
By density this holds for $U_k-U$. We conclude that $\operatorname{Tr}U=v$.

\proofstep{Step 3. Compactness of the nonlinearities.}
Fix $b<T$. By the definition of $T$, there exist $R<1$ and $\delta>0$
with $|E|>0$, where $E=B_R\cap\{v>b+\delta\}$.
Let $E_k=B_R\cap\{u_k>b\}$. Fatou's lemma gives
$\liminf_k|E_k|\ge |E|$. Thus for large $k$, $b<S_k$ and
\[
 0\le f_k(b)\frac{|E|}{2}
 \le f_k(b)|E_k|\le\int_{E_k}h_k\le C_R .
\]
Given $[c,e]\Subset(-\infty,T)$, choose $e<b<T$. For $c\le t\le e$,
\[
 0\le f_k(t)\le C_b,\qquad
 0\le f'_k(t)\le\frac{f_k(b)-f_k(t)}{b-t}\le\frac{C_b}{b-e}.
\]
Arzel\`a--Ascoli and a diagonal extraction give $f_k\to g$ locally uniformly
on $(-\infty,T)$. Convexity, monotonicity and nonnegativity pass to $g$.

\proofstep{Step 4. Identification of the flux, including $\{v=T\}$.}
Along the extracted subsequence set
\[
 \Lambda(x)=\liminf_{k\to\infty}f'_k(u_k(x)).
\]
By Fatou's lemma and stability, for every
$\phi\in C_c^\infty(B_1)$,
\[
 \int \Lambda\phi^2\le\liminf_k\int f'_k(u_k)\phi^2\le[\phi]_{\dot H^s}^2 .
\]
Choosing $\phi=1$ on each smaller ball yields $\Lambda\in L^1_{\rm loc}$.
Work at a point where $\Lambda<\infty$, $u_k\to v\le T$ and $h_k\to h<\infty$.
For $\delta=1/m$, $m\ge1$, we have $u_k-\delta\to v-\delta<T$.
Thus Step 3 gives $f_k(u_k-\delta)\to g(v-\delta)$. By convexity,
\[
 0\le h_k-f_k(u_k-\delta)\le\delta f'_k(u_k)
 \quad\Longrightarrow\quad
 0\le h-g(v-\delta)\le\delta \Lambda .
\]
Sending $\delta\downarrow0$ gives $h=g(v)$ with the stated endpoint convention.
Hence
\[
 0\le g'_-(v)=\lim_{\delta\downarrow0}
 \frac{g(v)-g(v-\delta)}{\delta}\le \Lambda .
\]
The same Fatou estimate for extension tests gives the two stability
inequalities in \eqref{cl:ext}. Finally, by \eqref{cl:convergences},
\[
 \int\nabla U\cdot\nabla\Phi\,d\mu
 =\lim_k\int\nabla U_k\cdot\nabla\Phi\,d\mu
 =\kappa_s\lim_k\int h_k\Phi_0
 =\kappa_s\int g(v)\Phi_0 .
\]
\end{proof}

\begin{corollary}\label{cl:bad}
Under the assumptions of Theorem~\ref{thm:closed}, suppose
$\lambda_k\to\lambda\ge0$ and, for some $r<1$,
\[
 |E_k|\to0,\qquad E_k=B_r\cap\{f'_k(u_k)>\lambda_k\}.
\]
There is a full-measure set $G\subset B_r$ with
\[
 |h(x)-h(y)|\le\lambda|v(x)-v(y)|\qquad (x,y\in G).
\]
\end{corollary}
\begin{proof}
Take a subsequence with $\sum_k |E_k|<\infty$.
Remove $\limsup_kE_k$ and the null sets where pointwise convergence fails.
For each pair $x,y$ in the remaining set, convexity gives, for large $k$,
\[
 |h_k(x)-h_k(y)|
 \le\max\{f'_k(u_k(x)),f'_k(u_k(y))\}|u_k(x)-u_k(y)|
 \le\lambda_k |u_k(x)-u_k(y)|.
\]
Let $k\to\infty$.
\end{proof}

\begin{remark}\label{cl:tail}
Theorem~\ref{thm:closed} gives a local extension equation.
For solutions on expanding balls, one can also identify the global Poisson extension
if the local limits exist on every ball and
\[
 u_k\to v\quad\text{in }L^1_{\rm loc}(\mathbb R^n),\qquad
 \lim_{R\to\infty}\limsup_k
 \int_{|y|>R}\frac{|u_k(y)|}{(1+|y|)^{n+d}}\,dy=0.
\]
Indeed, Fatou gives $v\in L_s^1$ and the corresponding tail bound.
For $|x|\le M$, $t>0$ and $R>2M+1$,
\[
 |P_{s,t}*(u_k-v)(x)|
 \le C_t\int_{B_R}|u_k-v|
 + C_{M,t}\int_{|y|>R}\frac{|u_k|+|v|}{(1+|y|)^{n+d}}\,dy .
\]
Let $k\to\infty$ and then $R\to\infty$. This identifies $U=P_{s,t}*v$.
\end{remark}


\section{Proof of the \texorpdfstring{$\varepsilon$}{epsilon}-regularity theorem}
\label{ep:sec}

\subsection{Decay of the mean oscillation}

In this section, $C$ depends only on $n,s$ unless otherwise indicated.
We write $A_\rho(W)$ and $O_\rho(W)$ when the center is zero.

\begin{lemma}\label{ep:onestep}
Let $\beta=\min\{1,d\}$. There exists $C_0=C_0(n,s)$ with the following property.
For each $\theta\in(0,1/8)$ there are $\lambda,\delta>0$, depending only on $n,s,\theta$,
such that, for $(u,f)\in\mathcal S_s(\Omega)$ and $B_r(x)\Subset\Omega$,
\begin{equation}\label{ep:decay}
 r^{-n}\big|\{y\in B_{r/2}(x):r^d f'(u(y))>\lambda\}\big|<\delta
 \quad\Longrightarrow\quad O_{\theta r}(x)\le C_0\theta^\beta O_r(x).
\end{equation}
\end{lemma}

\begin{proof}
Under $u_{x,r}(z)=u(x+rz)$ we have
\[
 Lu_{x,r}=r^d f(u_{x,r}),\qquad
 \int_{B_1}r^d f'(u_{x,r})\phi^2\le[\phi]_{\dot H^s}^2,
 \quad \phi\in C_c^\infty(B_1).
\]
The extension is $U(x+rz,rt)$. Hence we may take $x=0$ and $r=1$.

Let $C_0=C_0(n,s)>0$ be fixed below.
Suppose \eqref{ep:decay} fails for some $\theta$ and all $\lambda,\delta>0$.
Take $\lambda=\delta=2^{-k}$. Then there exist $(u_k,f_k)\in\mathcal S_s(B_1)$ with
\[
 \big|\{y\in B_{1/2}: f'_k(u_k(y))>2^{-k}\}\big|<2^{-k},\qquad
 O_\theta(U_k)>C_0\theta^\beta O_1(U_k).
\]
If $O_1(U_k)=0$, then $O_\theta(U_k)=0$. Thus $o_k:=O_1(U_k)>0$.
Set $m_k=A_1(U_k)$ and
\[
 w_k=\frac{u_k-m_k}{o_k},\qquad W_k=\frac{U_k-m_k}{o_k},\qquad
 g_k(z)=\frac{f_k(m_k+o_kz)}{o_k}\quad
 \left(z<\frac{S_k-m_k}{o_k}\right).
\]
Then $W_k=P_{s,t}*w_k$, $(w_k,g_k)\in\mathcal S_s(B_1)$ and
\begin{equation}\label{ep:norm}
 g_k'(w_k)=f_k'(u_k),\quad A_1(W_k)=0,\quad
 \fint_{\mathcal B_1^+}|W_k|\,d\mu=1,\quad O_\theta(W_k)>C_0\theta^\beta .
\end{equation}
By Theorem~\ref{thm:closed}, up to a subsequence,
\begin{align*}
 W_k&\to W &&\text{in }H^1(\mathcal B_{3/4}^+,d\mu),\\
 w_k&\to w,\qquad g_k(w_k)\to h_* &&\text{in }L^2(B_{3/4})\text{ and a.e. in }B_{3/4},\\
 \partial_\nu^a W&=\kappa_s h_* &&\text{on }B_{3/4}.
\end{align*}
The measures of the exceptional sets are summable. For a.e.\ $y\in B_{1/2}$,
$g'_k(w_k(y))\le 2^{-k}$ for all large $k$. Restrict to the full measure set where $w_k\to w$ and $g_k(w_k)\to h_*$ as well.
For any two points $y,z$ in this set, convexity gives
\[
 \begin{aligned}
 |g_k(w_k(y))-g_k(w_k(z))|
 &\le \max\{g_k'(w_k(y)),g_k'(w_k(z))\}\,|w_k(y)-w_k(z)|\\
 &\le 2^{-k}|w_k(y)-w_k(z)|.
 \end{aligned}
\]
It follows that $h_*=c$ a.e.\ in $B_{1/2}$. By \eqref{eq:traceL1} and \eqref{ep:norm},
\[
 0\le c|B_{1/2}|=\lim_k\int_{B_{1/2}}g_k(w_k)
 \le C\limsup_k\int_{\mathcal B_{3/4}^+}|W_k|\,d\mu\le C.
\]
Since $t^a\partial_t(t^d)=d$, the function
$H=W+\kappa_s c\,t^d/d$ has zero conormal derivative on $B_{1/2}$.
Apply the tangential estimates and \eqref{eq:normalH} to its even reflection. We get
\begin{align*}
 \sup_{\mathcal B_{1/4}^+}(|\nabla_xH|+|D_x^2H|)
 &\le C\int_{\mathcal B_{3/8}^+}|H|\,d\mu\le C,\\
 |H(x,t)-H(x,0)|&\le Ct^2,\qquad (x,t)\in\mathcal B_{1/4}^+.
\end{align*}
Hence $W$ has a continuous representative there, up to the base, and
\[
 \sup_{\mathcal B_\theta^+}|W-W(0,0)|
 \le C(\theta+\theta^2+\theta^d)\le C_1\theta^\beta .
\]
For fixed $\theta$ we have
\[
 |O_\theta(W_k)-O_\theta(W)|
 \le 2\fint_{\mathcal B_\theta^+}|W_k-W|\,d\mu\longrightarrow0 .
\]
Thus $C_0\theta^\beta\le O_\theta(W)\le2C_1\theta^\beta$.
The constant $C_1$ depends only on $n,s$. Taking $C_0=2C_1+1$ gives a contradiction.
\end{proof}

Fix $\theta\in(0,1/8)$ so that $C_0\theta^\beta\le1/2$.
Write $\lambda_0,\delta_0$ for the corresponding constants in Lemma~\ref{ep:onestep}.
For brevity, put
\[
 E_r(x)=\{y\in B_{r/2}(x): r^d f'(u(y))>\lambda_0\}.
\]
By $\mu(\mathcal B_r^+)=r^{D_w}\mu(\mathcal B_1^+)$, $D_w=n+2-d$,
\begin{equation}\label{ep:means}
 |A_{\theta r}-A_r|
 \le\fint_{\mathcal B_{\theta r}^+(x)}|U-A_r|\,d\mu
 \le\theta^{-D_w}O_r.
\end{equation}
Thus, whenever $|E_r(x)|<\delta_0r^n$ and $M\ge 2\theta^{-D_w}$,
\begin{equation}\label{ep:Qdecay}
 O_{\theta r}\le \tfrac12 O_r,\qquad
 Q_{\theta r}\le Q_r+(\theta^{-D_w}-M/2)O_r\le Q_r .
\end{equation}

\begin{proof}[Proof of Theorem~\ref{thm:eps}\,\textup{(i)}]
By Corollary~\ref{cor:traceosc},
\[
 r^{-n}\int_{B_{r/2}(x)}|u-A_r|
 \le C_2 O_r.
\]
Fix $M>\max\{2\theta^{-D_w},C_2/\delta_0\}$.
Suppose $Q_r<S$ and $r^d f'(Q_r)<\lambda_0$. By monotonicity of $f'$,
\[
 E_r(x)\subset B_{r/2}(x)\cap\{u>A_r+M O_r\}
 \quad\text{up to a null set}.
\]
If $O_r=0$, the preceding trace estimate gives $|E_r(x)|=0$.
If $O_r>0$, then $r^{-n}|E_r(x)|\le C_2/M<\delta_0$.
By \eqref{ep:Qdecay},
\[
 Q_{\theta r}\le Q_r<S,\qquad
 (\theta r)^d f'(Q_{\theta r})\le r^d f'(Q_r)<\lambda_0 .
\]
We may iterate. By Lemma~\ref{lem:rep},
\begin{equation}\label{ep:point}
 u^\sharp(x)=\lim_{j\to\infty}A_{\theta^jr}(x)
 \le\limsup_{j\to\infty}Q_{\theta^jr}(x)\le Q_r(x)<S.
\end{equation}

Next let $b=u^\sharp(x)<S$. Given $\eta>0$, Lemma~\ref{lem:rep} gives, for all small $r$,
\[
 U\ge b-\eta\ \text{in }\mathcal B_r^+(x),\qquad
 b-\eta\le A_r(x)\le b.
\]
The integral of $U-A_r$ vanishes. Hence
\[
 O_r(x)=2\fint_{\mathcal B_r^+(x)}(A_r-U)_+\,d\mu\le2\eta,
 \qquad\lim_{r\downarrow0}Q_r(x)=b .
\]
Fix $b_1\in(b,S)$. Choose $r$ with $B_{2r}(x)\Subset\Omega$,
$Q_r(x)<b_1$ and $r^d f'(b_1)<\lambda_0$.
For $y\to x$,
\begin{align*}
 |A_r(y)-A_r(x)|+|O_r(y)-O_r(x)|
 &\le 3\fint_{\mathcal B_r^+(0)}
 |U(y+z,t)-U(x+z,t)|\,d\mu(z,t)\longrightarrow0
\end{align*}
by continuity of translations in $L^1$ in the horizontal variables.
Consequently, near $x$,
\[
 Q_r(y)<b_1,\qquad r^d f'(Q_r(y))\le r^d f'(b_1)<\lambda_0 .
\]
By lower semicontinuity and \eqref{ep:point}, shrinking the neighborhood gives
$b-1<u^\sharp(y)\le Q_r(y)<b_1$. This proves openness. A finite covering gives
the bounds on compact subsets. In particular, for $S=\infty$,
\[
 \Sigma(u)=\{x:u\text{ is essentially unbounded in every neighborhood of }x\}.
\]
Indeed, $u^\sharp(x)=+\infty$ implies $u^\sharp>m$ near $x$ for each finite $m$.

Finally, $h$ is bounded on compact subsets of $\operatorname{Reg}(u)$.
Suppose first $n>d$. Use \eqref{eq:riesz} in a ball compactly contained in this set.
Let $x,x'$ lie in a smaller concentric ball and put $\ell=|x-x'|<1/2$.
Write $K(z)=|z|^{d-n}$. In the kernel integral split at $|x-y|=2\ell$. Then
\begin{align*}
 \int_{B_{2\ell}(x)}\big(K(x-y)+K(x'-y)\big)\,dy
 &\le 2\int_{B_{3\ell}}K(z)\,dz\le C\ell^d,\\
 |K(x-y)-K(x'-y)|&\le C\ell |x-y|^{d-n-1}\quad(|x-y|\ge2\ell).
\end{align*}
The remainder in \eqref{eq:riesz} has bounded tangential derivatives.
Choose $R$ larger than twice the diameter of the original ball. Then
\[
 |u^\sharp(x)-u^\sharp(x')|
 \le C_{\rm loc}\left(\ell+\ell^d+\ell\int_{2\ell}^R r^{d-2}\,dr\right)
 \le C_{\alpha,{\rm loc}}\ell^\alpha .
\]
Here $0<\alpha<\min\{1,d\}$. For $d=1$ use
$\ell\log(R/(2\ell))\le C_{\alpha,R}\ell^\alpha$.
If $n=1\le d$, apply the estimate to the two-dimensional lift from Lemma~\ref{lem:lift}.
Its representative agrees with $u^\sharp$ on the original line.
\end{proof}

\begin{proof}[Proof of Theorem~\ref{thm:eps}\,\textup{(ii)}]
Take $\varepsilon_\infty=\lambda_0\delta_0$.
Under the strict limsup hypothesis, choose $r_0>0$ such that $B_{r_0}(x)\Subset\Omega$ and
\begin{equation}\label{ep:cheby}
 r^{-n}|E_r(x)|\le\lambda_0^{-1}D(r,x)<\delta_0
 \qquad(0<r\le r_0).
\end{equation}
For $r_j=\theta^jr_0$, \eqref{ep:Qdecay} gives $Q_{r_j}\le Q_{r_0}<\infty$.
Since $S=\infty$, we have
\[
 r_j^d f'(Q_{r_j})\le r_j^d f'(Q_{r_0})\longrightarrow0.
\]
For large $j$, part \textup{(i)} gives $u^\sharp(x)\le Q_{r_j}(x)<\infty$.
Thus $x\in\operatorname{Reg}(u)$. Choose $\rho>0$ with
$\overline B_\rho(x)\subset\operatorname{Reg}(u)$. The compact bounds in
part \textup{(i)} give $u\in L^\infty(B_\rho(x))$.
\end{proof}

\subsection{Contact with a finite endpoint}

Let $(u,f)\in\mathcal S_s(\Omega)$, $S<\infty$ and $u^\sharp(0)=S$. Fix $B_{2R_0}\Subset\Omega$.
For $X=(x,t)\in\mathcal B_{R_0}^+$ and $|y|\ge2R_0$ we have $|x-y|\ge|y|/2$.
Choose $A\ge1$ such that
\[
 \int_{|y|\ge2R_0} P_{s,t}(x-y)(u(y)-S)_+\,dy
 \le C t^d\int_{|y|\ge2R_0}\frac{(u(y)-S)_+}{|y|^{n+d}}\,dy
 \le \frac{A}{2}t^d .
\]
Set
\[
 Z(X)=S-U(X)+At^d,\qquad
 G(r)=\operatorname*{ess\,sup}_{\mathcal B_r^+}Z .
\]
Since $u<S$ a.e.\ in $B_{2R_0}$,
\[
 Z\ge \tfrac12 At^d,\quad \Delta_a Z=0,\quad
 \partial_\nu^a Z=-\kappa_s h-dA\le0 .
\]
For $0\le\varphi\in C_c^\infty(\mathcal B_{R_0})$,
the even reflection $Z^e(x,t)=Z(x,|t|)$ satisfies
\[
 \int_{\mathcal B_{R_0}}\nabla Z^e\cdot\nabla\varphi\,d\widetilde\mu
 =-2\int_{B_{R_0}}(\kappa_s h+dA)\varphi(\cdot,0)\le0.
\]
Thus $Z^e$ is a nonnegative weighted subsolution. In particular,
$\frac12 Ar^d\le G(r)<\infty$ for $r<R_0$, by local boundedness.
We shall also use the scaled subsolution bound
\begin{equation}\label{ep:sub}
 G(r)\le C\fint_{\mathcal B_{2r}^+} Z\,d\mu\qquad(2r<R_0).
\end{equation}
It follows by applying the subsolution estimate in Lemma~\ref{lem:weighted_harmonic} to $Z^e(r\,\cdot)$ on $\mathcal B_2$.

\begin{lemma}\label{ep:contact}
Let $0<\sigma<d$. There exist $\vartheta\in(0,1/16)$ and
$\varepsilon_\sigma>0$, depending only on $n,s,\sigma$, such that for $0<R<R_0$,
\begin{equation}\label{ep:contactstep}
 \sup_{0<r\le R}D(r,0)<\varepsilon_\sigma
 \quad\Longrightarrow\quad
 G(\vartheta R)\le\vartheta^{d-\sigma}G(R).
\end{equation}
\end{lemma}
\begin{proof}
Fix $\vartheta$ for the moment.
Suppose \eqref{ep:contactstep} fails for every $\varepsilon_\sigma>0$.
Choose counterexamples, indexed by $k$, with
\[
 u_k^\sharp(0)=S_k,\qquad \sup_{0<r\le R_k}D_k(r,0)<1/k,\qquad
 G_k(\vartheta R_k)>\vartheta^{d-\sigma}G_k(R_k).
\]
Write $l_k=G_k(R_k)$ and define
\begin{align*}
 w_k(z)&=\frac{u_k(R_kz)-S_k}{l_k},&
 W_k(X)&=\frac{U_k(R_kX)-S_k}{l_k},\\
 c_k&=\frac{A_kR_k^d}{l_k},&
 Y_k(X)&=W_k(X)-c_kt^d=-\frac{Z_k(R_kX)}{l_k}.
\end{align*}
Then $-1\le Y_k\le0$, $0\le c_k\le2$ and $|W_k|\le3$ in $\mathcal B_1^+$.
Taking traces gives $-1\le w_k<0$ a.e.\ in $B_1$.
The pair $(w_k,g_k)$ belongs to $\mathcal S_s(B_1)$, with
\begin{equation}\label{ep:gk}
 g_k(z)=\frac{R_k^d}{l_k}f_k(S_k+l_kz)\quad (z<0),\qquad
 \sup_{0<r\le1}r^{d-n}\int_{B_r}g'_k(w_k)
 =\sup_{0<r\le R_k}D_k(r,0)<1/k .
\end{equation}
By convexity,
\[
 0\le g_k(w_k)-g_k(-1)\le g'_k(w_k)(1+w_k)\le g'_k(w_k).
\]
By \eqref{eq:traceL1},
$0\le g_k(-1)|B_{1/2}|\le\int_{B_{1/2}} g_k(w_k)\le C$.
Thus, along a subsequence,
\[
 \begin{gathered}
 g_k(-1)\to c\in[0,C],\qquad c_k\to c_*\in[0,2],\\
 \|g_k(w_k)-c\|_{L^1(B_1)}
 \le k^{-1}+|B_1||g_k(-1)-c|\to0 .
 \end{gathered}
\]
Since $a=1-d$ and $d>0$,
\[
 \int_0^1t^a|\partial_t(t^d)|^2\,dt
 =d^2\int_0^1t^{d-1}\,dt=d.
\]
Thus $c_k t^d\to c_*t^d$ in $H^1(\mathcal B_1^+,d\mu)$.
Apply Theorem~\ref{thm:closed} to $W_k$. Passing to a further subsequence,
\[
 W_k\to W\quad\text{in }H^1_{\rm loc}(\mathcal B_1^+\cup B_1,d\mu),\qquad
 Y_k\to Y:=W-c_*t^d\quad\text{in the same space}.
\]
We have $-1\le Y\le0$ a.e. For $\varphi\in C_c^\infty(\mathcal B_1^+\cup B_1)$,
\[
 \int\nabla W\cdot\nabla\varphi\,d\mu
 =\lim_k\kappa_s\int g_k(w_k)\varphi(\cdot,0)
 =\kappa_s c\int\varphi(\cdot,0).
\]
Hence the even reflection of
\[
 H=Y+\left(\frac{\kappa_s c}{d}+c_*\right)t^d
\]
is weighted harmonic in $\mathcal B_1$.

We next show that $H(0,0)=0$. Put $\rho_j=\theta^j/4$.
Fix $k$ so large that $1/k<\lambda_0\delta_0$.
By \eqref{ep:gk}, \eqref{ep:cheby} and Lemma~\ref{ep:onestep},
\[
 O_{\rho_j}(W_k)\le 2^{-j}O_{1/4}(W_k)\le6\,2^{-j}
 \qquad(j\ge0).
\]
For this $k$,
\[
 \lim_{i\to\infty}A_{\rho_i}(W_k)=
 \lim_{i\to\infty}\frac{A_{R_k\rho_i}(U_k)-S_k}{l_k}=0.
\]
Consequently \eqref{ep:means} yields the uniform estimate
\[
 |A_{\rho_j}(W_k)|
 \le\sum_{i=j}^\infty |A_{\rho_{i+1}}(W_k)-A_{\rho_i}(W_k)|
 \le6\theta^{-D_w}\sum_{i=j}^\infty2^{-i}\le C2^{-j}.
\]
First let $k\to\infty$ with $j$ fixed. This gives $|A_{\rho_j}(W)|\le C2^{-j}$.
Next let $j\to\infty$. Since $H$ is continuous and $W=H-(\kappa_s c/d)t^d$, we get
$H(0,0)=W(0,0)=0$.

The representative $Y=H-(\kappa_s c/d+c_*)t^d$ is continuous up to the base.
Thus $Y\le0$ everywhere there. In particular
\[
 H(x,0)=Y(x,0)\le0=H(0,0)\quad(x\in B_1),
 \qquad \nabla_x H(0,0)=0 .
\]
Also $\|H\|_{L^\infty(\mathcal B_1^+)}\le C$.
The tangential estimates and \eqref{eq:normalH} yield
\begin{align*}
 |H(x,0)-H(0,0)|&\le \tfrac12 |x|^2\sup_{B_{1/4}}|D_x^2H(\cdot,0)|\le C|x|^2,\\
 |H(x,t)-H(x,0)|&\le Ct^2,\qquad X\in\mathcal B_{1/4}^+.
\end{align*}
It follows from $d<2$ that
$0\le -Y(X)\le C(|x|^2+t^2+t^d)\le C|X|^d$.
Rescale \eqref{ep:sub} and use local $L^1(d\mu)$ convergence. We get
\[
 \vartheta^{d-\sigma}\le
 \limsup_k\frac{G_k(\vartheta R_k)}{G_k(R_k)}
 \le C\lim_k\fint_{\mathcal B_{2\vartheta}^+}(-Y_k)\,d\mu
 = C\fint_{\mathcal B_{2\vartheta}^+}(-Y)\,d\mu
 \le C_3\vartheta^d .
\]
Here $C_3=C_3(n,s)$ is independent of $\vartheta$.
Choosing $C_3\vartheta^\sigma<1$ gives a contradiction.
\end{proof}

\begin{proof}[Proof of Theorem~\ref{thm:eps}\,\textup{(iii)}]
Translate the point to zero. Choose $0<R<R_0$ such that
$\sup_{0<r\le R}D(r,0)<\varepsilon_\sigma$.
For $\vartheta^{j+1}R<r\le\vartheta^j R$, Lemma~\ref{ep:contact} gives
\[
 G(r)\le G(\vartheta^jR)\le\vartheta^{j(d-\sigma)}G(R)
 \le \vartheta^{-(d-\sigma)}G(R)(r/R)^{d-\sigma}.
\]
For $0<|y|<R/2$ and $0<\ell<|y|$,
$\mathcal B_\ell^+(y)\subset\mathcal B_{2|y|}^+$ and $S-U\le Z$. Hence
\[
 0\le S-u^\sharp(y)=\lim_{\ell\downarrow0}(S-A_\ell(U;y))
 \le G(2|y|)\le C_{\sigma,R,u}|y|^{d-\sigma}.
\]
\end{proof}

\subsection{Exclusion of contact when the reaction diverges}

\begin{proof}[Proof of Theorem~\ref{thm:eps}\,\textup{(iv)}]
Assume first that $n>d$. We argue by contradiction. After a translation, suppose
\[
 u^\sharp(0)=S,\qquad f(S-)=+\infty,\qquad
 D(r,0)\le\varepsilon\quad(0<r\le R),\qquad B_{2R}\Subset\Omega .
\]
We will choose $0<\varepsilon<\varepsilon_{d/4}$ depending only on $n,s$.
We may decrease $R$ at any step.
Write $\omega_n=|B_1|$ and
\[
 w=S-u,\qquad F_0(z)=f(S-z),\qquad F_0'(z)=-f'(S-z)\quad(z>0).
\]
Then $w>0$ a.e.\ in $B_{2R}$ and $h=F_0(w)$ there. Both $F_0(z)$ and $f'(S-z)$ are nonincreasing in $z$.

\proofstep{Step 1. The case $\limsup_{z\downarrow0}zF_0(z)>0$.}
We claim $\limsup_{z\downarrow0}z^2f'(S-z)>0$.
Otherwise, given $\eta>0$, there exists $z_\eta>0$ such that for $0<z<z_\eta$,
\[
 F_0(z)=F_0(z_\eta)+\int_z^{z_\eta}f'(S-y)\,dy
 \le F_0(z_\eta)+\eta\int_z^{z_\eta}y^{-2}\,dy
 \le F_0(z_\eta)+\eta/z.
\]
This gives $\limsup_{z\downarrow0}zF_0(z)\le\eta$ for every $\eta>0$.

Take $z_j\downarrow0$ such that $f'(S-z_j)\ge c z_j^{-2}$ for some $c>0$.
Part \textup{(iii)} gives $w\le C_u r^{3d/4}$ a.e.\ on $B_r$ for small $r$.
Set $r_j=(z_j/C_u)^{4/(3d)}$. Then $w\le z_j$ a.e.\ on $B_{r_j}$. Hence
\[
 \varepsilon\ge r_j^{d-n}\int_{B_{r_j}}f'(u)
 \ge \omega_n r_j^d f'(S-z_j)
 \ge c\omega_n C_u^{-4/3} z_j^{-2/3}\longrightarrow\infty .
\]

\proofstep{Step 2. Two estimates for ball averages.}
It remains to consider $zF_0(z)\to0$. Fix $z_0>0$ so small that
$F_0(z)\le 1/z$ for $0<z\le z_0$. For $m\ge0$, put
\[
 b(m)=|\{y\in(0,z_0):f'(S-y)>m\}|,\qquad
 \Psi(m)=\inf_{0<z\le z_0}\{F_0(z)+mz\}.
\]
For any such $z$,
\[
 F_0(z)+mz=F_0(z_0)+\int_0^z m\,dy+\int_z^{z_0}f'(S-y)\,dy.
\]
Since $F_0(0+)=\infty$, the identity with $m=0$ gives $f'(S-)=\infty$.
By continuity and monotonicity,
\[
 0<b(m)\le z_0,\qquad
 \{y\in(0,z_0):f'(S-y)>m\}=(0,b(m)).
\]
The two integrals sum to at least $\int_0^{z_0}\min\{f'(S-y),m\}\,dy$.
Equality holds at $z=b(m)$, even when $f'$ has a constant interval.
By Tonelli,
\begin{equation}\label{ep:psi}
 \begin{aligned}
 \Psi(m)&=F_0(z_0)+\int_0^{z_0}\min\{f'(S-y),m\}\,dy\\
 &=F_0(z_0)+\int_0^m\int_0^{z_0}
   \mathbf 1_{\{f'(S-y)>q\}}\,dy\,dq
 =F_0(z_0)+\int_0^m b(q)\,dq .
 \end{aligned}
\end{equation}
In particular $\Psi$ is continuous, nondecreasing and concave. Moreover,
\begin{align*}
 \lim_{m\to\infty}\Psi(m)&=F_0(z_0)+\int_0^{z_0}f'(S-y)\,dy=\infty,\\
 \Psi(m)&\le F_0(m^{-1/2})+m^{1/2}\le 2m^{1/2}
 \qquad(m\ge z_0^{-2}).
\end{align*}
The function $F_0$ is convex. For $w>0$ and $0<z\le z_0$,
\[
 F_0(w)\le F_0(z)+f'(S-w)(z-w)\le F_0(z)+f'(S-w)z.
\]
Take the infimum in $z$. Since $S-w=u$, we get $h\le\Psi(f'(u))$ a.e.\ in $B_R$.

For $0<r\le R$, define
\[
 m_r=\frac{2\varepsilon}{\omega_n r^d},\qquad K(r)=\int_{B_r}h .
\]
By the density assumption,
$\fint_{B_r}f'(u)\le m_r/2$.
Hence $|\{f'(u)\le m_r\}\cap B_r|\ge |B_r|/2$.
On this set, $w\ge b(m_r)$ by monotonicity. Jensen's inequality now gives the second bound in
\begin{equation}\label{ep:ballmass}
 \fint_{B_r}w\ge \frac12 b(m_r),\qquad
 \frac{K(r)}{|B_r|}\le\fint_{B_r}\Psi(f'(u))
 \le\Psi\left(\fint_{B_r}f'(u)\right)\le\Psi(m_r).
\end{equation}

\proofstep{Step 3. A lower bound from the Poisson kernel.}
Put
\[
 T(t)=\frac{S-U(0,t)}{t^d},\qquad k_t(r)=(r^2+t^2)^{-(n+d)/2}.
\]
Below $C_R$ may depend on $u,f,S,R,\varepsilon$. It is independent of $t$.
By \eqref{eq:poisson}, for $0<t<R$,
\begin{align*}
 T(t)&=p_{n,s}\int_{\mathbb R^n}k_t(|y|)w(y)\,dy
 \ge p_{n,s}\int_{B_R}k_t(|y|)w(y)\,dy-C_R,\\
 \int_{|y|\ge R} k_t(|y|)|w(y)|\,dy
 &\le\int_{|y|\ge R}\frac{|S|+|u(y)|}{|y|^{n+d}}\,dy<\infty.
\end{align*}
On $[t,R]$,
\[
 -k_t'(r)=(n+d)r(r^2+t^2)^{-(n+d+2)/2}\ge c r^{-n-d-1}.
\]
Write $k_t(|y|)=k_t(R)+\int_{|y|}^R(-k_t'(r))\,dr$ on $B_R$.
Since $w\ge0$ there, Tonelli and \eqref{ep:ballmass} give
\[
 T(t)+C_R\ge c\int_t^R r^{-n-d-1}\int_{B_r}w\,dy\,dr
 \ge c'\int_t^R r^{-d-1}b(m_r)\,dr .
\]
As $m_r'=-2d\varepsilon r^{-d-1}/\omega_n$, it follows from \eqref{ep:psi} that
\begin{equation}\label{ep:lower}
 T(t)\ge\frac{c_1}{\varepsilon}\int_{m_R}^{m_t} b(q)\,dq-C_R
 =\frac{c_1}{\varepsilon}\big(\Psi(m_t)-\Psi(m_R)\big)-C_R,
 \qquad c_1=c_1(n,s)>0.
\end{equation}

\proofstep{Step 4. An upper bound from the Riesz potential.}
Choose $0\le\chi\le1$ in $C_c^\infty(B_{2R})$ with $\chi=1$ on $B_R$.
Use \eqref{eq:riesz} in the half-ball and \eqref{pr:pointvalue} at the origin.
The latter identity holds at every point, including contact points.
Put $p_0=n-d>0$. At the contact point and at height $0<t<R/2$,
\begin{align*}
 S=u^\sharp(0)&=H(0,0)+b_{n,s}\int |y|^{-p_0}\chi(y)h(y)\,dy,\\
 U(0,t)&=H(0,t)+b_{n,s}\int (|y|^2+t^2)^{-p_0/2}\chi(y)h(y)\,dy.
\end{align*}
Both integrals are finite by the first equality and $h\ge0$.
By \eqref{eq:normalH}, $|H(0,0)-H(0,t)|\le C_R t^2$.
For $y\ne0$ we have
\[
 0\le |y|^{-p_0}-(|y|^2+t^2)^{-p_0/2}
 =\frac{p_0}{2}\int_0^{t^2}(|y|^2+\ell)^{-p_0/2-1}\,d\ell
 \le\min\{|y|^{-p_0},(p_0/2)t^2|y|^{-p_0-2}\}.
\]
For $|y|\ge R$, the integral of the difference against $\chi h$ is
bounded by $C_R t^2$. Since $d<2$, subtraction gives
\begin{equation}\label{ep:twoann}
 T(t)\le C_R+
 C t^{-d}\int_{B_t}|y|^{-p_0}h(y)\,dy
 +C t^{2-d}\int_{B_R\setminus B_t}|y|^{-p_0-2}h(y)\,dy.
\end{equation}
For $0<|y|<l$ and $\tau>0$ use
$|y|^{-\tau}=l^{-\tau}+\tau\int_{|y|}^{l}r^{-\tau-1}\,dr$.
Tonelli yields
\begin{align*}
 \int_{B_t}|y|^{-p_0}h
 &= t^{-p_0}K(t)+p_0\int_0^t r^{-p_0-1}K(r)\,dr,\\
 \int_{B_R\setminus B_t}|y|^{-p_0-2}h
 &\le R^{-p_0-2}K(R)+(p_0+2)\int_t^R r^{-p_0-3}K(r)\,dr.
\end{align*}
Substitute $K(r)\le\omega_n r^n\Psi(m_r)$ in \eqref{ep:twoann}. This gives
\begin{align*}
 T(t)\le C_R+C\Psi(m_t)
       +Ct^{-d}\int_0^t r^{d-1}\Psi(m_r)\,dr
       +Ct^{2-d}\int_t^R r^{d-3}\Psi(m_r)\,dr.
\end{align*}
Since $m_r\le m_t$ for $r\ge t$ and $d<2$,
\[
 t^{2-d}\int_t^R r^{d-3}\Psi(m_r)\,dr
 \le \frac{\Psi(m_t)}{2-d}.
\]
On $(0,t)$ use $q=m_r$, so $(r/t)^d=m_t/q$. It follows that
\[
 t^{-d}\int_0^t r^{d-1}\Psi(m_r)\,dr
 =\frac{m_t}{d}\int_{m_t}^\infty \frac{\Psi(q)}{q^2}\,dq.
\]
Consequently, with $C_4,C_5$ depending only on $n,s$,
\begin{equation}\label{ep:upper}
 T(t)\le C_R+C_4\Psi(m_t)+C_5m_t\int_{m_t}^\infty\frac{\Psi(q)}{q^2}\,dq .
\end{equation}

\proofstep{Step 5. Choice of the heights.}
By Step 2, $\Psi(q)/q^{3/4}\to0$ as $q\to\infty$.
For each $j\ge1$, take $q_j\in[j,\infty)$ at which this continuous quotient
attains its maximum on $[j,\infty)$. Then
\[
 \Psi(q)\le\Psi(q_j)(q/q_j)^{3/4}\quad(q\ge q_j),\qquad
 q_j\int_{q_j}^\infty\frac{\Psi(q)}{q^2}\,dq
 \le\Psi(q_j)\int_1^\infty z^{-5/4}\,dz=4\Psi(q_j).
\]
Set $t_j=(2\varepsilon/(\omega_n q_j))^{1/d}$. Then $t_j\to0$ and $m_{t_j}=q_j$.
Combining \eqref{ep:lower} and \eqref{ep:upper} at $t=t_j$ gives
\[
 \frac{c_1}{\varepsilon}\big(\Psi(q_j)-\Psi(m_R)\big)
 \le C_R+(C_4+4C_5)\Psi(q_j).
\]
Keep $\varepsilon,R$ fixed. Divide by $\Psi(q_j)\to\infty$ and let $j\to\infty$.
Thus $c_1/\varepsilon\le C_4+4C_5$. Taking
\[
 \varepsilon=\varepsilon_*=
 \tfrac12\min\left\{\varepsilon_{d/4},\,\frac{c_1}{C_4+4C_5+1}\right\}
\]
excludes contact in both cases. The strict limsup assumption of part \textup{(iv)}
gives $R$ with $D(r,0)\le\varepsilon_*$ for $0<r\le R$.
Hence $u^\sharp(0)<S$. By part \textup{(i)} there is $\rho>0$ such that
$\sup_{\overline B_\rho}u^\sharp<S$. Since $u=u^\sharp$ a.e., this gives the desired gap.

\proofstep{Step 6. The case $n=1\le d$.}
Use the lift $\widetilde u(y,z)=u(y)$ from Lemma~\ref{lem:lift}.
Its representative is $\widetilde u^\sharp(y,z)=u^\sharp(y)$ and
\[
 D_2(r,(x,0))
 = r^{d-2}\int_{x-r}^{x+r} 2\sqrt{r^2-(y-x)^2}\,f'(u(y))\,dy
 \le 2D_1(r,x).
\]
Here the subscript denotes the dimension. Take
$\varepsilon_*(1,s)=\varepsilon_*(2,s)/2$. Part \textup{(iv)} in dimension two
gives $\widetilde u^\sharp(x,0)<S$. Apply part \textup{(i)} in dimension one.
\end{proof}


\section{Higher integrability}\label{sec:high}

\subsection{Two tests in the extension problem}

We use the scalar test functions of the local theory \cite{ff}.
The exterior values of $u$ can exceed $S$. We compensate for them by a
multiple of $t^{2s}$ before composing with the test functions.

\begin{lemma}\label{hi:test}
Let $(u,f)\in\mathcal S_s(\Omega)$ and $b<S$.
Let $H$ be locally Lipschitz on $(-\infty,S)$ and constant on $(-\infty,b]$.
Put
\[
 \Phi=H^2,\qquad
 g(z)=\int_b^{\max\{z,b\}}|H'(\xi)|^2\,d\xi,\qquad
 G(z)=\int_b^{\max\{z,b\}}g(\xi)\,d\xi.
\]
Suppose that for some $C\ge1$ and some nonnegative, nondecreasing convex
function $\widetilde\Phi$,
\begin{equation}\label{hi:comparable}
 0\le G\le C(1+\Phi),\qquad
 \widetilde\Phi\le\Phi\le C\widetilde\Phi \quad\text{on }(-\infty,S).
\end{equation}
Let $W\ge0$ be lower semicontinuous on $(-\infty,S)$ and bounded on
$(-\infty,b']$ for every $b'<S$. Suppose that on $(-\infty,S)$,
\begin{align}
 \kappa_s\lambda(f'\Phi-fg)-dAg
 &\ge cW-C(1+A)^{m_1}(1+f'),\label{hi:criterion1}\\
 \Phi&\le\epsilon W+C(1+\epsilon^{-m_2}).\label{hi:criterion2}
\end{align}
Here $c,C,m_1,m_2>0$ are independent of
$A\ge0$, $1/2\le\lambda<1$ and $0<\epsilon<1$.
Then $W(u)\in L^1_{\mathrm{loc}}(\Omega)$.
\end{lemma}

\begin{proof}
Fix concentric balls
\[
 B_{r_0}\Subset B_{R_0}\Subset D\Subset\Omega,\qquad 0<r_0<R_0\le1.
\]
Write $x_0$ for the center and $X_0=(x_0,0)$. Use
Theorem~\ref{thm:approx} on $D$. For $j\ge2$ put
\[
 U_j=P_{s,t}*u_j,\qquad \lambda_j=1-1/j,\qquad
 Lu_j=\lambda_j f(u_j).
\]
Thus $\sup_j\|u_j\|_{L_s^1}<\infty$ and
$\operatorname*{ess\,sup}_{B_{R_0}}u_j<S$ for each $j$.

\proofstep{Step 1. The cutoff and the exterior data.}
Let $r_0\le r<R\le R_0$, $l=R-r$ and $R'=(R+r)/2$.
Take $\xi\in C^\infty(\mathbb R)$ with $0\le\xi\le1$,
$\xi=1$ on $(-\infty,0]$ and $\xi=0$ on $[3/4,\infty)$. Put
\[
 \zeta(X)=\xi\left(\frac{|X-X_0|^2-r^2}{R'^2-r^2}\right),\qquad
 \zeta_0(x)=\zeta(x,0).
\]
Then $\zeta=1$ on $\mathcal B_r^+$ and $\zeta=0$ outside $\mathcal B_{R'}$.
Since $R'^2-r^2=(R'+r)l/2$, on the support of $\xi'$ or $\xi''$ we have
\[
 \frac{|X-X_0|}{R'^2-r^2}\le\frac2l,\qquad
 \frac1{R'^2-r^2}\le\frac4{l^2}.
\]
In particular,
\begin{align}
 |\nabla\zeta|^2+|\Delta_a\zeta|+|\Delta_a(\zeta^2)|
 &\le Cl^{-2},\nonumber\\
 t^a\partial_t\zeta
 &=\frac{2t^{a+1}}{R'^2-r^2}\xi'
      \left(\frac{|X-X_0|^2-r^2}{R'^2-r^2}\right)
 \longrightarrow0. \label{hi:cut}
\end{align}

For $x\in B_{R'}$ and $y\notin B_R$,
\[
 |x-y|\ge l/2,\qquad
 1+|y|\le |x-y|+1+|x_0|+R_0\le C l^{-1}|x-y|.
\]
Thus
\begin{align*}
 \int_{B_R^c}P_{s,t}(x-y)(u_j(y)-b)\,dy
 &\le C t^d\int_{B_R^c}\frac{|u_j(y)|+|b|}{|x-y|^{n+d}}\,dy\\
 &\le C l^{-n-d}t^d\big(\|u_j\|_{L_s^1}+|b|\big)
 \le A t^d ,
\end{align*}
where $0\le A\le C l^{-n-d}$ is independent of $j$. Set
\[
 Y=U_j-At^d,\qquad m(x,t)=\int_{B_R}P_{s,t}(x-y)\,dy .
\]
For $x\in B_{R'}$ we have
\begin{equation}\label{hi:Y}
 Y(x,t)\le \int_{B_R}P_{s,t}(x-y)u_j(y)\,dy+(1-m(x,t))b
 \le \max\{b,\operatorname*{ess\,sup}_{B_R}u_j\}<S .
\end{equation}
Since $H,g,G,\Phi$ are constant on $(-\infty,b]$, no lower bound on $Y$ is needed.

\proofstep{Step 2. Estimate of the interior integral.}
The measure
\[
 \pi_{x,t}(E)=\int_{B_R}{\bf1}_E(u_j(y))P_{s,t}(x-y)\,dy
                  +(1-m(x,t)){\bf1}_E(b)
\]
is a probability measure. By \eqref{hi:comparable}, \eqref{hi:Y} and Jensen's inequality,
\begin{align*}
 \Phi(Y)
 &\le C\widetilde\Phi(Y)
 \le C\widetilde\Phi\left(\int z\,d\pi_{x,t}(z)\right)
 \le C\int\widetilde\Phi(z)\,d\pi_{x,t}(z)\\
 &\le C\left(\Phi(b)+\int_{B_R}P_{s,t}(x-y)\Phi(u_j(y))\,dy\right).
\end{align*}
Use Tonelli's theorem and $\int_{\mathbb R^n}P_{s,t}=1$. We obtain
\begin{align}
 \int_{\operatorname{supp}\zeta\cap\{t>0\}}\Phi(Y)\,d\mu
 &\le C\int_0^{R_0}t^a
 \left(1+\int_{B_R}\Phi(u_j(y))\int_{B_{R'}}P_{s,t}(x-y)\,dx\,dy\right)dt
 \nonumber\\
 &\le C\left(1+\int_{B_R}\Phi(u_j)\right),\label{hi:jensen}
\end{align}
since $a>-1$.

\proofstep{Step 3. Cancellation of the gradient terms.}
We have $\operatorname{Tr}Y=u_j$, $\Delta_aY=0$ and
\[
 t^a\partial_t(t^d)=d,\qquad
 b_j:=\partial_\nu^aY=\kappa_s\lambda_j f(u_j)+dA .
\]
Write $c_j=\kappa_s\lambda_j f'(u_j)$. For fixed $j$, $b_j,c_j$ are bounded
on $B_{R'}$. The functions $g,H$ are bounded and Lipschitz on the range
in \eqref{hi:Y}. Extend them by constants above its upper bound.
Then $g(Y)\zeta^2$ and $H(Y)\zeta$ belong to the weighted energy space.
Indeed $\int_0^{R'}t^a|\partial_t t^d|^2dt=d^2\int_0^{R'}t^{d-1}dt<\infty$.
Weighted smooth approximation and trace continuity justify both tests.
The chain rule gives $\nabla g(Y)=g'(Y)\nabla Y$ a.e. The gradient of
$Y$ vanishes a.e. on inverse images of null sets of heights.

In the following integrals the base is $B_{R'}$ and the upper region is
$\mathcal B_{R'}^+$. Testing the equation gives
\begin{align*}
 \int b_jg(u_j)\zeta_0^2
 &=\int g'(Y)|\nabla Y|^2\zeta^2\,d\mu
     +\int\nabla G(Y)\cdot\nabla(\zeta^2)\,d\mu\\
 &=\int |H'(Y)|^2|\nabla Y|^2\zeta^2\,d\mu
     -\int G(Y)\Delta_a(\zeta^2)\,d\mu .
\end{align*}
Stability gives
\begin{align*}
 \int c_j\Phi(u_j)\zeta_0^2
 &\le\int |H'(Y)|^2|\nabla Y|^2\zeta^2\,d\mu
     +\int \Phi(Y)|\nabla\zeta|^2\,d\mu\\
 &\quad+\tfrac12\int\nabla\Phi(Y)\cdot\nabla(\zeta^2)\,d\mu\\
 &=\int |H'(Y)|^2|\nabla Y|^2\zeta^2\,d\mu
     -\int \Phi(Y)\zeta\Delta_a\zeta\,d\mu .
\end{align*}
Here $\Delta_a(\zeta^2)=2\zeta\Delta_a\zeta+2|\nabla\zeta|^2$.
In both integrations by parts the term at $t=\varepsilon$ is
$O_{j,r,R}(\varepsilon^{a+1})$ by \eqref{hi:cut}. Subtracting, we get
\begin{align}
 &\int \big[\kappa_s\lambda_j(f'\Phi-fg)-dAg\big](u_j)\zeta_0^2
 \nonumber\\
 &\qquad\le\int\left\{G(Y)\Delta_a(\zeta^2)-\Phi(Y)\zeta\Delta_a\zeta\right\}d\mu
 \nonumber\\
 &\qquad\le C l^{-2}\left(1+\int_{B_R}\Phi(u_j)\right).
 \label{hi:energy}
\end{align}
The last line follows from \eqref{hi:comparable}, \eqref{hi:cut} and \eqref{hi:jensen}.
Testing stability with $\zeta$ itself yields
\[
 \int f'(u_j)\zeta_0^2
 \le\frac{2}{\kappa_s}\int|\nabla\zeta|^2\,d\mu\le C l^{-2}.
\]

\proofstep{Step 4. Iteration.}
Put $I_j(r)=\int_{B_r}W(u_j)$. Since $W\ge0$ and $\zeta_0=1$ on $B_r$,
\eqref{hi:criterion1} and \eqref{hi:energy} give
\begin{align*}
 c I_j(r)
 &\le c\int W(u_j)\zeta_0^2\\
 &\le C l^{-2}\left(1+\int_{B_R}\Phi(u_j)\right)
       +C(1+A)^{m_1}\int(1+f'(u_j))\zeta_0^2\\
 &\le C l^{-2}\left(1+\int_{B_R}\Phi(u_j)+(1+A)^{m_1}\right).
\end{align*}
By \eqref{hi:criterion2},
\[
 I_j(r)\le C_0 l^{-2}\epsilon I_j(R)
   +C l^{-2}\big[1+\epsilon^{-m_2}+(1+A)^{m_1}\big].
\]
The constants are independent of $j,r,R,\epsilon$.
For $0<\theta<1$ choose $\epsilon=\theta l^2/(1+C_0)$.
Since $A\le C l^{-n-d}$ and $l\le1$,
\[
 I_j(r)\le\theta I_j(R)+C_\theta (R-r)^{-m_3},
 \qquad m_3=2+\max\{2m_2,(n+d)m_1\}.
\]
Take $\theta 2^{m_3}<1$ and $\rho_i=R_0-2^{-i}(R_0-r_0)$.
For $k\ge1$,
\begin{align*}
 I_j(r_0)
 &\le\theta^k I_j(\rho_k)
   +C_\theta\sum_{i=0}^{k-1}\theta^i(\rho_{i+1}-\rho_i)^{-m_3}\\
 &\le\theta^k I_j(R_0)
   +\frac{2^{m_3}C_\theta}{(R_0-r_0)^{m_3}}
     \sum_{i=0}^{k-1}(\theta2^{m_3})^i .
\end{align*}
For each fixed $j$, $I_j(R_0)<\infty$ by the bound on $u_j$.
Let $k\to\infty$ first. The resulting estimate is uniform in $j$.
By lower semicontinuity and Fatou's lemma,
\begin{equation}\label{hi:Fatou}
 \int_{B_{r_0}}W(u)\le\liminf_{j\to\infty} I_j(r_0)<\infty.
\end{equation}
The balls are arbitrary.
\end{proof}

\subsection{A growth estimate at a singular point}

For $f'(t)>2f'(b)$ the choice in \eqref{hi:half} gives
\[
 \int_{v(t)}^t f''(z)\,dz=f'(t)-f'(v(t))=\tfrac12 f'(t).
\]
To use this identity we need a lower bound on $f(v(t))/f(t)$.

\begin{lemma}\label{hi:forced}
Assume the hypotheses of Theorem~\ref{thm:high} with $f(S-)=f'(S-)=+\infty$,
$q_f>1$ and $\Sigma\ne\varnothing$. There exist $a_0,L,\delta,c,C>0$ such that
for all $t$ sufficiently close to $S$,
\begin{equation}\label{hi:growth}
 [f'(t)]^{a_0}\le f(t)\le C [f'(t)]^L,\qquad
 f'(t)\frac{f(v(t))}{f(t)}\ge c [f'(t)]^\delta .
\end{equation}
\end{lemma}

\begin{proof}
Write
\[
 \rho=\frac{f'}{f},\qquad \tau=\frac{ff''}{(f')^2}\quad\text{on }(b,S).
\]
Then $\rho=(\log f)'$, $\rho\tau=(\log f')'$, and $J'=\rho\sqrt{\tau}$.
It follows that
\begin{equation}\label{hi:cs}
 J(t)^2
 \le\left(\int_b^t\rho\right)\left(\int_b^t\rho\tau\right)
 =\log\frac{f(t)}{f(b)}\log\frac{f'(t)}{f'(b)}.
\end{equation}
If $\log f(t_i)/\log f'(t_i)\to0$ along some $t_i\uparrow S$, then
$J(t_i)/\log f'(t_i)\to0$. This gives $q_f=1$.
Hence $\liminf_{t\uparrow S}\log f(t)/\log f'(t)>0$.
Choose $a_0>0$ below this limit inferior. Then $f(t)\ge [f'(t)]^{a_0}$ near $S$.
Continuity and monotonicity of $f'$ give $b<v(t)<t$ for $f'(t)>2f'(b)$.
Since $f'(v(t))\to+\infty$ and $f'$ is bounded on every $(-\infty,b']$ with $b'<S$,
we have $v(t)\to S$. Hence
\[
 f'(v(t))=\tfrac12 f'(t),\qquad
 f(v(t))\ge 2^{-a_0} [f'(t)]^{a_0}\quad(t\text{ near }S).
\]
If $S<\infty$, convexity gives
\begin{align*}
 f(t)&\le f(b)+(S-b)f'(t)\le C f'(t),\\
 f'(t)\frac{f(v(t))}{f(t)}
 &\ge c f(v(t))\ge c' [f'(t)]^{a_0}.
\end{align*}
This proves \eqref{hi:growth} in the finite case.

Let $S=\infty$. If $n\le d$, then at every interior point $x$,
\[
 0\le r^{d-n}\int_{B_r(x)} f'(u)\le\int_{B_r(x)}f'(u)\to0
 \qquad (r\downarrow0,\ r<1).
\]
Theorem~\ref{thm:eps} would give $\Sigma=\varnothing$. Thus $n>d$.
Fix $x_0\in\Sigma$ and center all balls at $x_0$ or $X_0=(x_0,0)$.
With $M,\lambda_0$ from Theorem~\ref{thm:eps}, put
\[
 r=r(t)=\left(\frac{\lambda_0}{2f'(t)}\right)^{1/d}.
\]
If $Q_r(x_0)\le t$, then $r^d f'(Q_r(x_0))\le\lambda_0/2$.
The pointwise criterion would give $u^\sharp(x_0)\le Q_r(x_0)<\infty$.
Consequently $t<Q_r(x_0)$ for every large $t$.

Take $\psi\in C_c^\infty(B_2(0))$ equal to one on $B_1(0)$.
For $K\ge1$ and $B_{2Kr}\Subset\Omega$, stability gives
\[
 \int_{B_{Kr}}f'(u)
 \le [\psi((\cdot-x_0)/(Kr))]_{\dot H^s}^2
 =(Kr)^{n-d}[\psi]_{\dot H^s}^2 .
\]
First fix $K$ large. Then take $t$ large so that $B_{2Kr}\Subset\Omega$. We get
\[
 \fint_{B_{Kr}}f'(u)
 \le C(Kr)^{-d}=\frac{2C}{\lambda_0 K^d}f'(t)
 <\tfrac12 f'(t)=f'(v(t)).
\]
Thus $|\{u<v(t)\}\cap B_{Kr}|>0$.

Use \eqref{eq:riesz} on a fixed neighborhood of $X_0$,
\[
 U(X)=H(X)+P(X),\qquad
 P(X)=b_{n,s}\int\chi(y) f(u(y))|X-(y,0)|^{d-n}\,dy .
\]
There $P\ge0$ and $|H|\le C_u$, including on the base.
For every $z\in B_{Kr}$,
\begin{equation}\label{hi:meanpoint}
 \fint_{\mathcal B_r^+}|X-(y,0)|^{d-n}\,d\mu(X)
 \le C(r+|x_0-y|)^{d-n}\le C_K|z-y|^{d-n}.
\end{equation}
Indeed for $|x_0-y|\ge2r$ use $|X-(y,0)|\ge |x_0-y|/2$.
For $|x_0-y|<2r$ use $\mathcal B_r^+(x_0)\subset\mathcal B_{3r}^+(y)$
and polar coordinates about $(y,0)$. The mean is at most
\[
 C r^{-(n+1+a)}\int_0^{3r} l^{d-n+n+a}\,dl
 = C' r^{d-n}.
\]
The last inequality in \eqref{hi:meanpoint} follows from
$|z-y|\le K(r+|x_0-y|)$. Integrating in $y$ against the nonnegative source yields
\begin{align*}
 t<Q_r(x_0)
 &\le(1+2M)\fint_{\mathcal B_r^+}|U|\,d\mu\\
 &\le C_u+C_KP(z,0)\le C_1+C_2u(z)
 \qquad\text{for a.e. }z\in B_{Kr}.
\end{align*}
Choose $z$ in the positive-measure set $\{u<v(t)\}\cap B_{Kr}$ where this holds.
Then $t<C_1+C_2v(t)$. Since $v(t)\to\infty$, there is a constant
$K_1>1$ such that $t\le K_1v(t)$ for all large $t$.

Let $z_0>0$ be sufficiently large. Substituting $t=K_1z$ gives
\[
 f'(z)\le f'(v(K_1z))=\tfrac12 f'(K_1z)\quad(z\ge z_0).
\]
This argument allows intervals on which $f'$ is constant. Write
$\alpha=\log 2/\log K_1$. For $K_1^iz_0\le z<K_1^{i+1}z_0$,
\[
 f'(z)\ge f'(K_1^iz_0)\ge2^i f'(z_0)
 \ge \frac{f'(z_0)}{2z_0^\alpha}z^\alpha .
\]
Thus $f(z)\ge\int_{z/2}^z f'(y)\,dy\ge c z^{1+\alpha}$
and $z\le C[f'(z)]^{1/\alpha}$ for large $z$. By convexity,
\begin{equation}\label{hi:pol}
 c z^{1+\alpha}\le f(z)\le f(b)+(z-b)f'(z)
 \le C z f'(z)\le C' [f'(z)]^{1+1/\alpha}.
\end{equation}
Writing $v=v(t)$ and using $t\le K_1v$ once more, we obtain
\[
 \frac{f'(t) f(v)}{f(t)}
 \ge c\frac{f(v)}{t}
 \ge c'\frac{f(v)}{v}
 \ge c'' f(v)^{\alpha/(1+\alpha)}
 \ge c''' [f'(t)]^{a_0\alpha/(1+\alpha)}.
\]
This proves \eqref{hi:growth}.
\end{proof}

\subsection{Choice of the test functions}

\begin{proof}[Proof of Theorem~\ref{thm:high}]
For $0<\delta<\min\{\delta_*,n/2\}$ choose $\gamma=s+\delta$.
Then $s<\gamma<\min\{2s,1\}$. By Theorem~\ref{thm:sob} on rescaled balls
and Sobolev embedding,
\[
 f(u)\in H^\delta_{\mathrm{loc}}(\Omega)
 \subset L^{2n/(n-2\delta)}_{\mathrm{loc}}(\Omega).
\]
Let $\delta\uparrow\min\{\delta_*,n/2\}$. This proves the claim for $\ell<\ell_*$.

Now impose the additional hypotheses, in particular $f(S-)=+\infty$.
If $\sup f'<\infty$, then
\[
 f(t)\le f(t_0)+(t-t_0)\sup f'\qquad(t_0\le t<S).
\]
Thus $S=+\infty$. Since $D(r,x)\le |B_1|r^d\sup f'\to0$,
Theorem~\ref{thm:eps}(ii) gives $u,f(u),f'(u)\in L^\infty_{\rm loc}(\Omega)$.

Suppose $f'(S-)=+\infty$. For $q_f=1$ the claim follows from stability.
If $\Sigma=\varnothing$, then for each compact $K\subset\Omega$,
\[
 -\infty<\inf_K u^\sharp\le\sup_K u^\sharp<S
\]
by Theorem~\ref{thm:eps}(i). Hence $f(u),f'(u)\in L^\infty_{\rm loc}(\Omega)$.

It remains to treat $f'(S-)=+\infty$, $q_f>1$ and $\Sigma\ne\varnothing$.
Use $\rho,\tau$ and the constants in Lemma~\ref{hi:forced}.
By \eqref{hi:growth} and \eqref{hi:cs}, for $t$ near $S$,
\begin{equation}\label{hi:ratios}
 0<c\le\frac{\log f(t)}{\log f'(t)}\le C,\qquad
 0\le J(t)\le C\min\{\log f'(t),\log f(t)\}.
\end{equation}
In particular $q_f<\infty$ in this case.

\proofstep{Step 1. Truncation.}
Fix $0<\nu,\eta<1<N$. On $b<t<S$ let
\[
 B=\min\{\sqrt{\tau},N\}\,{\bf1}_{\{\sqrt{\tau}\ge\eta\}},\qquad
 J_B(t)=\int_b^t\rho(z)B(z)\,dz,\qquad
 H(t)=\frac{f(t)}{f(b)}\exp(\nu J_B(t)).
\]
Take $H=1$ for $t\le b$. Define $\Phi,g,G$ as in Lemma~\ref{hi:test}.
On $(b,S)$ set
\[
 L_0=\frac{\Phi}{f},\qquad Z=\rho\Phi=f' L_0 .
\]
Direct differentiation gives, a.e.,
\begin{align*}
 H'&=(1+\nu B)\rho H,\qquad \rho'=(\tau-1)\rho^2,\qquad
 \Phi'=2(1+\nu B)Z,\\
 (\log L_0)'&=(1+2\nu B)\rho,\qquad
 Z'=(1+\tau+2\nu B)\rho^2\Phi .
\end{align*}
Since $B^2\le\tau$,
\begin{equation}\label{hi:weights}
 Z'-g'=(\tau-\nu^2B^2)\rho^2\Phi
 \ge(1-\nu^2)L_0 f'' .
\end{equation}
Both $L_0$ and $Z$ are locally absolutely continuous and nondecreasing.
Since $Z(b+)>g(b)=0$, integration gives, for $b<t<S$,
\begin{align*}
 Z(t)-g(t)
 &\ge Z(b+)+(1-\nu^2)\int_b^t L_0(z)f''(z)\,dz\ge0,\\
 2G(t)&\le2\int_b^t Z(z)\,dz\le\int_b^t\Phi'(z)\,dz=\Phi(t)-1,\\
 f'(t)\Phi(t)-f(t)g(t)&=f(t)(Z(t)-g(t))\ge0 .
\end{align*}
For $t\le b$ the definitions give
\[
 2G(t)=\Phi(t)-1=0,\qquad f'(t)\Phi(t)-f(t)g(t)=f'(t)\ge0.
\]
Put
\begin{equation}\label{hi:conv}
 \widetilde\Phi(t)=1+2\int_b^{\max\{t,b\}}Z(z)\,dz .
\end{equation}
Then $\widetilde\Phi$ is nondecreasing and convex. Since
$2Z\le\Phi'\le2(1+\nu N)Z$ on $(b,S)$,
\[
 \widetilde\Phi\le\Phi\le(1+\nu N)\widetilde\Phi .
\]
This proves \eqref{hi:comparable}. The upper cutoff also gives
$J_B(t)\le N\log(f(t)/f(b))$. By \eqref{hi:growth},
\begin{equation}\label{hi:P}
 \Phi(t)\le C(1+f'(t))^P\quad(t<S),\qquad P=2L(1+\nu N).
\end{equation}

\proofstep{Step 2. The gain from $[v(t),t]$.}
Choose $b_1>b$ such that \eqref{hi:growth} applies to $t$ and $v(t)$ for
$t>b_1$. Write $v=v(t)$ and set
\[
 W(t)=
 \begin{cases}
 f'(t)f(t)L_0(v(t)),&b_1<t<S,\\
 0,&t\le b_1.
 \end{cases}
\]
If $b\le z<v(t)$, then $f'(z)<f'(t)/2$.
By continuity, $f'(z)<f'(t')/2$ for $t'$ close to $t$, whence $z<v(t')$.
Thus $v$ is lower semicontinuous. Since $L_0$ is continuous and nondecreasing,
$W$ is lower semicontinuous on $(b_1,S)$. At $b_1$ use $W(b_1)=0\le W$.
Also $L_0(v)\le L_0(t)$ gives $W\le f'\Phi$ everywhere.

For $t>b_1$, use \eqref{hi:weights} and $f'(t)-f'(v)=f'(t)/2$ to get
\begin{align*}
 f'(t)\Phi(t)-f(t)g(t)
 &= f(t)(Z(t)-g(t))\\
 &\ge (1-\nu^2) f(t)\int_v^t L_0(z) f''(z)\,dz\\
 &\ge (1-\nu^2) f(t)L_0(v)(f'(t)-f'(v))
 =\tfrac12(1-\nu^2) W(t).
\end{align*}
The lower cutoff gives $B\le\tau/\eta$, including where $B=0$. Hence
\begin{align*}
 J_B(t)-J_B(v)&\le\eta^{-1}\int_v^t\rho\tau
   =\eta^{-1}\log\frac{f'(t)}{f'(v)}=\eta^{-1}\log 2,\\
 \frac{L_0(v)}{L_0(t)}
 &=\frac{f(v)}{f(t)}e^{-2\nu(J_B(t)-J_B(v))}
 \ge 2^{-2\nu/\eta}\frac{f(v)}{f(t)}.
\end{align*}
It follows from this inequality and \eqref{hi:growth} that
\begin{align}
 W(t)&=f'(t)\frac{f(t)}{f(v)}\Phi(v)\ge f'(t)\Phi(v),\nonumber\\
 W(t)&=f'(t)\frac{L_0(v)}{L_0(t)}\Phi(t)
 \ge 2^{-2\nu/\eta} f'(t)\frac{f(v)}{f(t)}\Phi(t)
 \nonumber\\
 &\ge c [f'(t)]^\delta\Phi(t),\nonumber\\
 \frac{g(t)}{W(t)}
 &\le\frac{f'(t)L_0(t)}{f'(t) f(t)L_0(v)}
 \le \frac{2^{2\nu/\eta}}{f(v)}
 \le C [f'(t)]^{-a_0}. \label{hi:abs}
\end{align}

\proofstep{Step 3. Verification of \eqref{hi:criterion1} and \eqref{hi:criterion2}.}
First suppose $t>b_1$ and $[f'(t)]^{a_0}\ge C_0(1+A)$.
By \eqref{hi:abs}, choose $C_0$ so large that
\[
 \frac{dAg(t)}{W(t)}
 \le CdA[f'(t)]^{-a_0}\le \frac{Cd}{C_0}
 \le\tfrac18\kappa_s(1-\nu^2).
\]
Hence for $\lambda\ge1/2$,
\[
 \kappa_s\lambda(f'\Phi-fg)-dAg
 \ge \tfrac14\kappa_s(1-\nu^2)W-dAg
 \ge\tfrac18\kappa_s(1-\nu^2)W.
\]
If $t>b_1$ and $[f'(t)]^{a_0}< C_0(1+A)$, then
\[
 W(t)+dAg(t)
 \le f'(t)\Phi(t)\left(1+\frac{dA}{f(t)}\right)
 \le C(1+A)^{1+P/a_0} f'(t)
\]
by \eqref{hi:P} and $f(t)\ge f(b)>1$. For $t\le b_1$, $W=0$ and $g$ is bounded.
Since $f'\Phi-fg\ge0$ everywhere, this proves \eqref{hi:criterion1}
with $m_1=1+P/a_0$.

For $t>b_1$ and $c [f'(t)]^\delta\ge1/\epsilon$, \eqref{hi:abs} gives
$\Phi(t)\le\epsilon W(t)$. Otherwise \eqref{hi:P} and boundedness below
the height $b_1$ give $\Phi(t)\le C(1+\epsilon^{-P/\delta})$.
Thus \eqref{hi:criterion2} holds with $m_2=P/\delta$.
Lemma~\ref{hi:test} gives
\begin{equation}\label{hi:intW}
 W(u)\in L^1_{\mathrm{loc}}(\Omega)
 \quad\text{for each fixed choice of }\nu,\eta,N .
\end{equation}

\proofstep{Step 4. Passage to the exponents.}
For $x\ge0$,
\[
 0\le x-\min\{x,N\}{\bf1}_{\{x\ge\eta\}}
 \le\eta+(x-N)_+\le\eta+\frac{x^2}{4N}.
\]
The last bound follows from $(x-2N)^2\ge0$. Multiply by $\rho$ and
integrate with $x=\sqrt\tau$. We get
\begin{equation}\label{hi:loss}
 0\le J(t)-J_B(t)\le
 \eta\log\frac{f(t)}{f(b)}
 +\frac1{4N}\log\frac{f'(t)}{f'(b)} .
\end{equation}
Since $\log\Phi=2\log(f/f(b))+2\nu J_B$,
\[
 0\le 2(\log f+J)-\log\Phi
 =2\log f(b)+2(1-\nu)J+2\nu(J-J_B).
\]
Divide by $\log f'(t)$, apply \eqref{hi:ratios} and \eqref{hi:loss},
and pass to the lower limit. It follows that
\[
 \liminf_{t\uparrow S}\frac{\log\Phi(t)}{\log f'(t)}
 \ge q_f-1-C(1-\nu+\eta+N^{-1})
\]
with $C$ independent of $\nu,\eta,N$.
Given $1<q<q_f$, fix the parameters so that the right side exceeds $q-1$.
For all $t$ sufficiently close to $S$,
\[
 \Phi(v(t))\ge [f'(v(t))]^{q-1},\qquad
 W(t)\ge f'(t)\Phi(v(t))\ge 2^{1-q}[f'(t)]^q.
\]
By \eqref{hi:intW} and monotonicity of $f'$, this proves the claim for $f'(u)$.

For the source, the bound for $L_0(v)/L_0(t)$ gives
\[
 W(t)\ge
 \frac{2^{-2\nu/\eta}}{f(b)^2}\,
 f'(t) f(v(t)) f(t)\exp(2\nu J_B(t)).
\]
Take logarithms and divide by $\log f(t)$. The constant term tends to zero
for each fixed choice of the parameters. By \eqref{hi:src},
\eqref{hi:ratios} and \eqref{hi:loss},
\[
 \liminf_{t\uparrow S}\frac{\log W(t)}{\log f(t)}
 \ge p_{\rm src}-C(1-\nu+\eta+N^{-1}) .
\]
For $1\le\ell<p_{\rm src}$ choose $\nu,\eta,N$ again.
Then $f(t)^\ell\le W(t)$ near $S$. Away from $S$, $f$ is bounded by monotonicity.
Applying \eqref{hi:intW} finishes the proof.
\end{proof}

\begin{remark}[A finite endpoint]
For $f(t)=(S-t)^{-p}$, $p>0$, set $l(t)=\log(1/(S-t))$.
Then
\begin{align*}
 \log f(t)&=pl(t), &\log f'(t)&=(p+1)l(t)+\log p,\\
 J(t)&=\sqrt{p(p+1)}\,\big(l(t)-l(b)\big),&
 S-v(t)&=2^{1/(p+1)}(S-t).
\end{align*}
Thus $\log f(v(t))=\log f(t)-(p/(p+1))\log2$.
Equations \eqref{hi:def} and \eqref{hi:src} give
\[
 q_f=1+2\frac{p+\sqrt{p(p+1)}}{p+1},
 \qquad p_{\rm src}=3+\frac1p+2\sqrt{1+\frac1p}.
\]
\end{remark}


\section{Hausdorff estimates}\label{sec:dim}

\begin{proof}[Proof of Theorem~\ref{thm:dimension}]
Write $d=2s$ and $\omega_n=|B_1|$. Fix a compact $K\subset\Omega$.
Theorem~\ref{thm:eps} gives $\varepsilon=\varepsilon(n,s)>0$ such that
\[
 \limsup_{r\downarrow0}r^{d-n}\int_{B_r(x)}f'(u)\ge\varepsilon
 \qquad (x\in\Sigma).
\]
For every $x\in\Sigma\cap K$ there are arbitrarily small $r>0$ with
$\overline B_r(x)\subset\Omega$ and
\[
 (\varepsilon/2)^q r^{q(n-d)}
 \le\left(\int_{B_r(x)} f'(u)\right)^q
 \le(\omega_n r^n)^{q-1}\int_{B_r(x)}[f'(u)]^q .
\]
Rearranging gives
\begin{equation}\label{di:mass}
 c r^{n-dq}\le\int_{B_r(x)}[f'(u)]^q,\qquad
 c=(\varepsilon/2)^q\omega_n^{1-q}.
\end{equation}
If $dq\ge n$, the left side is at least $c$ for $r<1$. The right side tends
to zero as $r\downarrow0$ since $[f'(u)]^q\in L^1_{\mathrm{loc}}$.
Thus $\Sigma\cap K=\varnothing$ for every compact $K\subset\Omega$.

Suppose $h=n-dq>0$. Since $u^\sharp=u<S$ a.e., $|\Sigma|=0$.
The set $\Sigma\cap K$ is compact. Given $\delta,\eta>0$,
take an open $O\Subset\Omega$ with
\[
 \Sigma\cap K\subset O,\qquad \int_O [f'(u)]^q<\delta.
\]
For each $x\in\Sigma\cap K$, choose one radius $r_x<\eta$ as in
\eqref{di:mass} with $\overline B_{r_x}(x)\subset O$.
Take a finite subcover. Select a largest ball and discard all balls meeting it.
Repeat until none remain. Each discarded ball lies in the concentric triple
of the ball which removed it. Thus the selected balls $B_{r_i}(x_i)$
are disjoint and
\[
 \Sigma\cap K\subset\bigcup_i B_{3r_i}(x_i),\qquad
 \mathcal H^h_{6\eta}(\Sigma\cap K)
 \le C_h\sum_i r_i^h
 \le\frac{C_h}{c}\sum_i\int_{B_{r_i}(x_i)}[f'(u)]^q
 \le\frac{C_h\delta}{c}.
\]
Let $\eta\downarrow0$, then $\delta\downarrow0$, and exhaust $\Omega$ by
compact sets. This gives \eqref{di:strong}.

If $q_f=1$, take $q=1$. For $1<q_f\le n/d$, Theorem~\ref{thm:high} and
\eqref{di:strong} give
\[
 \dim_{\mathcal H}\Sigma\le n-dq\qquad (1\le q<q_f).
\]
Let $q\uparrow q_f$. At $dq_f=n$ this gives $\dim_{\mathcal H}\Sigma\le0$.
Applying \eqref{di:strong} with $q=q_f$ would require $f'(u)\in L^{q_f}_{\rm loc}$.
If $q_f>1$ and $dq_f>n$, choose $1\le q<q_f$ with $dq>n$.
Then \eqref{di:strong} gives $\Sigma=\varnothing$.
\end{proof}

\subsection{Growth along a sequence of heights}

For the rest of this section let $S=+\infty$.
We retain the standing assumptions on $f$. No second derivative is required.
The next estimate uses the size of $f$ along a single sequence.

\begin{theorem}[Growth along a sequence]\label{di:sparse}
Let $(u,f)\in\mathcal S_s(\Omega)$ with $S=+\infty$. Suppose $u\in H^\beta_{\mathrm{loc}}(\Omega)$ for some $\beta>0$.
\begin{enumerate}
\item If $2\beta>n$, then $\Sigma=\varnothing$.
If $2\beta\le n$, then $\dim_{\mathcal H}\Sigma\le n-2\beta$.
\item Let $0\le h<n-2\beta$ and set $e=n-2\beta-h$.
If there exist $C<\infty$ and $T_j\to\infty$ such that
\begin{equation}\label{di:growth}
 f(T_j)\le C T_j^{\,1+2d/e},
\end{equation}
then $\mathcal H^h(\Sigma)=0$. In particular, $h=0$ gives $\Sigma=\varnothing$.
\end{enumerate}
\end{theorem}

\begin{proof}
If $2\beta>n$, local Sobolev embedding gives $u\in L^\infty_{\mathrm{loc}}$.
Since $S=+\infty$, this gives $\Sigma=\varnothing$. We first treat
$0<2\beta<n$.

\proofstep{Step 1. Estimate of the half-ball averages.}
Let $K\subset\Omega$ be compact. Choose $0\le\chi\le1$ in $C_c^\infty(\Omega)$
with $\chi=1$ in a neighborhood of $K$. For $x\in K$, $|x-y|<r<r_K$ and $0<t<r$,
separation from $\operatorname{supp}(1-\chi)$ gives
\[
 \int P_{s,t}(y-z)|(1-\chi(z))u(z)|\,dz
 \le C_K t^d\int\frac{|u(z)|}{(1+|z|)^{n+d}}\,dz
\]
if $r_K>0$ is small enough. Write
\[
 \overline P_r(z)=\frac1{\mu(\mathcal B_r^+(0))}
   \int_{\mathcal B_r^+(0)} P_{s,t}(y-z)t^a\,dy\,dt.
\]
This kernel has mass one. If $|z|\le2r$, use $\int P_{s,t}(y-z)\,dy=1$.
If $|z|>2r$, use $P_{s,t}(y-z)\le C r^d|z|^{-n-d}$.
Since $\mu(\mathcal B_r^+)=C_{n,s}r^{n+1+a}$, we obtain
\begin{equation}\label{di:pk}
 \overline P_r(z)\le
 \begin{cases}
 C r^{-n-1-a}\int_0^r t^a\,dt=C' r^{-n},& |z|\le 2r,\\
 C r^d |z|^{-n-d},& |z|>2r.
 \end{cases}
\end{equation}

Set $F=(1-\Delta)^{\beta/2}(\chi u)\in L^2(\mathbb R^n)$.
Then $\chi u=G_\beta*F$. Indeed, for $b=\beta/2$,
\[
 (1+|\xi|^2)^{-b}=\frac1{\Gamma(b)}
 \int_0^\infty t^{b-1}e^{-t}e^{-t|\xi|^2}\,dt.
\]
The heat kernel formula gives, for $z\ne0$,
\begin{align*}
 0\le G_\beta(z)
 &=\frac1{(4\pi)^{n/2}\Gamma(b)}
 \int_0^\infty t^{b-1-n/2}e^{-t-|z|^2/(4t)}\,dt\\
 &\le C |z|^{\beta-n}\int_0^\infty
       w^{(n-\beta)/2-1}e^{-w}\,dw
 \le C'|z|^{\beta-n},
\end{align*}
where $w=|z|^2/(4t)$.

Put $k_r(z)=(r+|z|)^{\beta-n}$. We claim that
$\overline P_r*G_\beta\le C k_r$.
If $|z|\le2r$, split the convolution at $|z-y|=4r$. By \eqref{di:pk},
\[
 (\overline P_r*G_\beta)(z)
 \le C r^{-n}\int_{B_{4r}}|w|^{\beta-n}\,dw
     +C r^{\beta-n}\|\overline P_r\|_1
 \le C' r^{\beta-n}.
\]
For $|z|>2r$, split at $|z-y|=|z|/2$.
On the inner part $|y|\ge |z|/2>r$, so \eqref{di:pk} gives
$\overline P_r(y)\le C r^d|z|^{-n-d}$. Thus
\[
 (\overline P_r*G_\beta)(z)
 \le C r^d|z|^{-n-d}\int_{B_{|z|/2}}|w|^{\beta-n}\,dw
    +C|z|^{\beta-n}
 \le C'|z|^{\beta-n}.
\]
Using $O_r(x)\le2\fint_{\mathcal B_r^+(x)}|U|\,d\mu$ and the exterior
estimate at the start of Step 1, we obtain by Tonelli's theorem
\begin{align}
 |Q_r(x)|
 &\le (1+2M)\fint_{\mathcal B_r^+(x)}|U|\,d\mu\nonumber\\
 &\le C_K+C(\overline P_r*|\chi u|)(x)\nonumber\\
 &\le C_K+C(\overline P_r*G_\beta*|F|)(x)
 \le C_K+C(k_r*|F|)(x). \label{di:convol}
\end{align}

\proofstep{Step 2. Integration over the singular set.}
Suppose $\mathcal H^h(\Sigma)>0$ for some $h\in[0,n]$.
Since $\Sigma$ is relatively closed, a compact subset $K\subset\Sigma$
has positive $\mathcal H^h$ measure. By Frostman's lemma \cite[Theorem~8.8]{mattila}
there is a probability measure $\nu$ on $K$ such that
\[
 \nu(B_\rho(y))\le C\rho^h\qquad (y\in\mathbb R^n,\ \rho>0).
\]
For $h=0$, take a point mass on $K$.

We bound $k_r*k_r$ for $0<2\beta<n$. If $|z|\le 2r$, then
\[
 (k_r*k_r)(z)\le\|k_r\|_2^2
 =r^{2\beta-n}\int(1+|y|)^{2\beta-2n}\,dy
 \le C r^{2\beta-n}.
\]
If $|z|>2r$, rotation and dilation yield
\[
 (k_r*k_r)(z)
 \le\int |y|^{\beta-n}|z-y|^{\beta-n}\,dy
 = |z|^{2\beta-n}\int |y|^{\beta-n}|e_1-y|^{\beta-n}\,dy.
\]
The last integral is finite at $0,e_1$ by $\beta>0$ and at infinity by $2\beta<n$.
Consequently $(k_r*k_r)(z)\le C(r+|z|)^{2\beta-n}$.
For $0<r<1/2$, put $J=\lfloor\log_2(1/r)\rfloor$.
Splitting into $|x-y|<r$, $2^jr\le |x-y|<2^{j+1}r$ ($0\le j\le J$)
and $|x-y|\ge2^{J+1}r$ gives
\begin{align}
 \|k_r*\nu\|_2^2
 &=\iint(k_r*k_r)(x-y)\,d\nu(y)\,d\nu(x)\nonumber\\
 &\le C\int\left[1+r^{2\beta-n}\nu(B_r(x))+
 \sum_{j=0}^{J}(2^jr)^{2\beta-n}\nu(B_{2^{j+1}r}(x))\right]d\nu(x)
 \nonumber\\
 &\le C\left(1+\sum_{j=0}^{J}(2^jr)^{h+2\beta-n}\right)
 \le\begin{cases}
 C,&h>n-2\beta,\\
 C(1+|\log r|),&h=n-2\beta,\\
 C r^{-e},&e=n-2\beta-h>0 .
 \end{cases}\label{di:fr}
\end{align}

If $h>n-2\beta$, \eqref{di:convol} and \eqref{di:fr} imply
\[
 \int_K |Q_r|\,d\nu
 \le C_K+C\int |F|(k_r*\nu)
 \le C_K+C\|F\|_2\|k_r*\nu\|_2
 \le C'_K .
\]
On $K$ we have $Q_r\ge A_r\to+\infty$, contradicting Fatou's lemma.
Thus $\dim_{\mathcal H}\Sigma\le n-2\beta$. When $2\beta=n$, apply this
bound to $0<\beta'<\beta$ and let $\beta'\uparrow\beta$. This completes part (i).

Now suppose $e>0$. Choose $F_m\in C_c^\infty(\mathbb R^n)$ with
$\|F_m-F\|_2\to0$. For fixed $m$,
\[
 (k_r*|F_m|)(x)\le
 \|F_m\|_\infty\int_{B_1}|z|^{\beta-n}\,dz+\|F_m\|_1 .
\]
Applying \eqref{di:convol} and \eqref{di:fr} to the two terms gives
\begin{align*}
 \int_K|Q_r|\,d\nu
 &\le C_{m,K}+C\|F-F_m\|_2\|k_r*\nu\|_2\\
 &\le C_{m,K}+Cr^{-e/2}\|F-F_m\|_2 .
\end{align*}
Hence $\limsup_{r\downarrow0}r^{e/2}\int_K|Q_r|\,d\nu\le C\|F-F_m\|_2$.
Letting $m\to\infty$ gives
\begin{equation}\label{di:vanish}
 \lim_{r\downarrow0}r^{e/2}\int_K|Q_r|\,d\nu=0 .
\end{equation}

\proofstep{Step 3. Use of the growth assumption.}
If $f'$ is bounded, then $D(r,x)\le C r^d$ and
Theorem~\ref{thm:eps} gives $\Sigma=\varnothing$.
Otherwise $f'(t)\to\infty$. With $\lambda_0$ from Theorem~\ref{thm:eps}, set
\[
 b_j=T_j/2,\qquad r_j^d=\frac{\lambda_0}{2(1+f'(b_j))}.
\]
By convexity, nonnegativity and \eqref{di:growth},
\[
 f'(b_j)\le\frac{f(T_j)-f(b_j)}{T_j-b_j}
 \le\frac{2 f(T_j)}{T_j}\le 2C T_j^{2d/e}.
\]
Consequently $r_j\to0$ and, for large $j$,
\[
 r_j^{e/2} b_j
 \ge\frac{T_j}{2}
 \left(\frac{\lambda_0}{2(1+2C T_j^{2d/e})}\right)^{e/(2d)}
 \ge c>0.
\]
For $r_j<r_K$, if some $x\in K$ satisfies $Q_{r_j}(x)\le b_j$, then
$r_j^d f'(Q_{r_j}(x))<\lambda_0$.
This gives $u^\sharp(x)\le Q_{r_j}(x)<\infty$, contradicting $x\in K\subset\Sigma$.
Thus $Q_{r_j}>b_j$ on $K$. Since $\nu(K)=1$,
\[
 r_j^{e/2}\int_K|Q_{r_j}|\,d\nu\ge r_j^{e/2} b_j\ge c.
\]
This contradicts \eqref{di:vanish} and proves part (ii).
\end{proof}

\begin{theorem}[A lower growth exponent]\label{di:order}
Let $(u,f)\in\mathcal S_s(\Omega)$ with $S=+\infty$. Set
\[
 \beta_*=s+\min\{2s,1\},\qquad
 p_-=\liminf_{t\to\infty}\frac{\log(1+f(t))}{\log t}.
\]
If $f$ is constant or $p_-=1$, then $\Sigma=\varnothing$.
In all other cases $p_-\in(1,\infty]$. Put
\[
 c_*=2\beta_*+\frac{4s}{p_--1},\qquad 1/\infty=0.
\]
Then
\[
 \begin{cases}
 \Sigma=\varnothing,&n<c_*,\\
 \dim_{\mathcal H}\Sigma\le n-c_*,&n\ge c_* .
 \end{cases}
\]
\end{theorem}

\begin{proof}
If $f$ is constant then $f'=0$, so Theorem~\ref{thm:eps} applies at every point.
Otherwise take $b$ with $f'(b)>0$. Since $f(t)\ge f(b)+f'(b)(t-b)$,
we have $p_-\ge1$. By Theorem~\ref{thm:sob},
\[
 u\in H^\beta_{\mathrm{loc}}(\Omega)\qquad(0<\beta<\beta_*).
\]
If $n<2\beta_*$, take $n/2<\beta<\beta_*$. Theorem~\ref{di:sparse}(i) gives $\Sigma=\varnothing$.
For $n\ge2\beta_*$ and $p_-=\infty$, the same theorem gives
$\dim_{\mathcal H}\Sigma\le n-2\beta$. Let $\beta\uparrow\beta_*$ to obtain
$\dim_{\mathcal H}\Sigma\le n-2\beta_*=n-c_*$.

It remains to consider $n\ge2\beta_*$ and $p_-<\infty$.
For each $p>p_-$ there is a sequence $T_j\to\infty$ with
$1+f(T_j)\le T_j^p$. For $0<\beta<\beta_*$ and $0\le h<n-2\beta$,
\[
 n-2\beta-h<\frac{4s}{p-1}
 \ \Longrightarrow\
 p<1+\frac{4s}{n-2\beta-h}
 \ \Longrightarrow\
 \mathcal H^h(\Sigma)=0
\]
by Theorem~\ref{di:sparse}(ii). If $p_-=1$, fix $\beta$ and choose $p$ close
to $1$ so that $n-2\beta<4s/(p-1)$. Taking $h=0$ gives $\Sigma=\varnothing$.
If $1<p_-<\infty$ and $n<c_*$, choose $\beta$ near $\beta_*$ and $p$ near
$p_-$ with $n-2\beta<4s/(p-1)$. Again take $h=0$.

Finally let $1<p_-<\infty$ and $n\ge c_*$. For each $h>n-c_*$ choose
$\beta<\beta_*$ and $p>p_-$ with
\[
 h>n-2\beta-\frac{4s}{p-1},\qquad h\ne n-2\beta .
\]
For $h<n-2\beta$ the preceding implication applies. For $h>n-2\beta$
use Theorem~\ref{di:sparse}(i). Thus $\mathcal H^h(\Sigma)=0$ in either case.
\end{proof}


\section{Rescaling and dimension reduction}\label{mo:sec}

We prove Theorem~\ref{mo:main}. Throughout this section $S=+\infty$, $h=f(u)$ and $\Sigma=\Sigma(u)$.

\begin{proof}
\pdfbookmark[2]{Step 1. The low-dimensional estimate}{modelstep1}
\proofstep{Step 1. The low-dimensional estimate.}
We use Xiao's estimate for locally bounded stable solutions
\cite[Theorem~1.1]{xiao}. It applies when
\[
 n=1,\qquad\text{or}\qquad n\ge2,\quad A_{n,s}>H_{n,s}.
\]
Let $n<m_s$. Fix concentric balls $B_{2R}(x)\Subset D\Subset\Omega$.
Take $u_j$ from Theorem~\ref{thm:approx} in $D$.
The reaction $\lambda_j f$ is nonnegative, convex and $C^1$ on $\mathbb R$.
Each $u_j$ is locally bounded and stable in $D$. Its energy equation gives
the distributional equation by testing against $C^\infty_c(D)$.
Hence, for some $\eta=\eta(n,s)>0$,
\begin{equation}
 \|u_j\|_{L^\infty(B_R(x))}+R^\eta[u_j]_{C^\eta(B_R(x))}
 \le C_{n,s}\int_{\mathbb R^n}\frac{|u_j(x+Rz)|}{1+|z|^{n+d}}\,dz .
 \label{mo:xiao}
\end{equation}
Since $|u_j|\le |u_1|+|u|$ and $u_j\to u$ a.e., the right side converges.
Arzel\`a--Ascoli gives \eqref{mo:xiao} for $u$ and proves (i).
The same argument applies in dimension one for every $s$.
In particular $m_s,N_{s,p}\ge2$. Otherwise one of the explicit profiles
in Subsection~\ref{mo:profiles} would contradict the one-dimensional bound.

\pdfbookmark[2]{Step 2. Integrability}{modelstep2}
\proofstep{Step 2. Integrability.}
Assume first that $\tau(t)\to1$ in \eqref{mo:exp-cond}.
As $f'$ is positive and nondecreasing on a tail, $f(t)\to\infty$.
Hence
\[
 \frac{d\log f'}{d\log f}=\tau\to1
 \quad\Longrightarrow\quad
 \frac{\log f'}{\log f}\to1,\qquad f'(t)\to\infty .
\]
We may now choose $b$ and $J$ as in \eqref{hi:def}. Since
\[
 \frac{dJ}{d\log f}=\sqrt\tau\to1,\qquad
 \frac{J}{\log f}\to1,
\]
we have $q_f=5$. Theorem~\ref{thm:high} gives
$f'(u)\in L^q_{\mathrm{loc}}$ for $1\le q<5$.
For $q<q'<5$, $f(t)^q\le C+f'(t)^{q'}$. This proves the claim for $h$.

For the other two cases we give the tests explicitly. Take $b>0$ large.
With a locally Lipschitz weight $H$ constant below $b$, put
\[
 \Phi=H^2,\qquad g(t)=\int_b^{\max(t,b)}|H'(z)|^2\,dz,\qquad
 G(t)=\int_b^{\max(t,b)}g(z)\,dz .
\]
In both tests $\Phi$ is convex and nondecreasing, and $0\le G\le C\Phi$.
We verify the two inequalities of Lemma~\ref{hi:test}.

\emph{Case 1.} Suppose $f'/f\to\beta\in(0,\infty)$. For $0<\gamma<2\beta$ take
\[
 H(t)=e^{\gamma(t-b)_+},\qquad
 g=\tfrac{\gamma}{2}(\Phi-1),\qquad
 G=\tfrac14(\Phi-1)-\tfrac\gamma2(t-b)_+,\qquad D_0=f\Phi .
\]
Then
\[
 \frac{f'\Phi-fg}{D_0}\to\beta-\frac{\gamma}{2}>0,\quad
 \frac{g}{D_0}\le\frac{\gamma}{2f},\quad
 \frac{\Phi}{D_0}=\frac1f\qquad(t>b).
\]
Also $\log f(t)/t\to\beta$, by integration of $f'/f$. Hence
$\Phi\le C(1+f)^P$ for some $P$.

\emph{Case 2.} Suppose \eqref{mo:rv-cond} holds. By convexity, for
$0<\epsilon<1$ and $t$ large,
\[
 \frac{1-f((1-\epsilon)t)/f(t)}{\epsilon}
 \le D_f(t):=\frac{tf'(t)}{f(t)}
 \le \frac{f((1+\epsilon)t)/f(t)-1}{\epsilon}.
\]
Let $t\to\infty$ and then $\epsilon\downarrow0$. We obtain $D_f(t)\to p$.
As $\log(f(z)/f(y))=\int_y^z D_f(t)\,dt/t$, we have
$\log f(t)/\log t\to p$. For any $1<a_0<p<b_0$,
\begin{equation}
 (z/y)^{a_0}\le f(z)/f(y)\le (z/y)^{b_0}
 \qquad(z\ge y,\ y\ \text{large}).
 \label{mo:potter}
\end{equation}
For $1<\gamma<\gamma_*$ take
\[
 H(t)=(t-b)_+^\gamma,\qquad
 g(t)=c_\gamma(t-b)_+^{2\gamma-1},\qquad
 G=\frac{c_\gamma}{2\gamma}\Phi,\qquad
 c_\gamma=\frac{\gamma^2}{2\gamma-1}.
\]
Since $p-\sqrt{p(p-1)}<1<\gamma<\gamma_*$, $c_\gamma<p$.
For $D_0(t)=f(t)(t-b)_+^{2\gamma-1}$,
\[
 \frac{f'\Phi-fg}{D_0}=\frac{(t-b)f'}{f}-c_\gamma\to p-c_\gamma>0,\quad
 \frac g{D_0}=\frac{c_\gamma}{f},\quad
 \frac{\Phi}{D_0}\le Ct^{1-a_0}\qquad(t\gg1).
\]

In both cases replace $D_0$ by $D=D_0\mathbf 1_{(T_0,\infty)}$
for a large fixed $T_0>b$. For some $P<\infty$, uniformly in $\tfrac12\le\lambda<1$,
$A\ge0$ and $0<\epsilon<1$,
\begin{align}
 \kappa_s\lambda(f'\Phi-fg)-dAg&\ge cD-C(1+A)^P,\nonumber\\
 \Phi&\le\epsilon D+C\epsilon^{-P}.\label{mo:cutoff}
\end{align}
Indeed, for $t>T_0$ and some $c_0>0$,
\[
 \kappa_s\lambda(f'\Phi-fg)-dAg
 \ge (c_0-CA/f)D\ge \tfrac12 c_0D
 \qquad\text{if }f\ge 2C(1+A)/c_0.
\]
On the remaining set with $t>T_0$, we have $f\le C'(1+A)$.
The lower growth bounds on $f$ give
\[
 \begin{array}{lll}
 t\le C'\log(2+A)&\text{in Case 1},&
 \Phi+g+D\le C''(1+A)^{P'},\\
 t\le C'(1+A)^{1/a_0}&\text{in Case 2},&
 \Phi+g+D\le C''(1+A)^{P'} .
 \end{array}
\]
Thus $fg+Ag+D$ is bounded by a power of $1+A$ times a constant.
For the second inequality it suffices to consider $t>T_0$ with $\Phi/D_0>\epsilon$.
Then $f\le\epsilon^{-1}$ in Case 1, or $t\le C\epsilon^{-1/(a_0-1)}$ in Case 2.
In either case $\Phi\le C\epsilon^{-P}$ for large $P$.
For $t\le T_0$ use $D=0$ and boundedness of $\Phi,g,f$.

Now $D$ is lower semicontinuous, including at $T_0$. By
Lemma~\ref{hi:test} and \eqref{mo:cutoff}, $D(u)\in L^1_{\mathrm{loc}}$.
In Case 1,
\[
 \frac{(\log D,\log f',\log f)}{t}\to(\beta+2\gamma,\beta,\beta).
\]
Thus $f'(u),h\in L^q_{\mathrm{loc}}$ for $q<1+2\gamma/\beta$,
$1\le q$. Let $\gamma\uparrow2\beta$. In Case 2,
\[
 \frac{(\log D,\log f',\log f)}{\log t}
 \to(p+2\gamma-1,p-1,p).
\]
For either strict inequality in \eqref{mo:power-int}, choose $\gamma$
sufficiently close to $\gamma_*$. Comparing with $D$ proves the claim.

\pdfbookmark[2]{Step 3. Rescaling for power growth}{modelstep3}
\proofstep{Step 3. Rescaling for power growth.}
By Step 1 we may assume $n\ge2$. In particular $n>d$.
Fix $K\Subset\Omega$ and $x\in K$. Write $X_x=(x,0)$ and
\[
 \langle v\rangle_{r,x}=\fint_{B_r(x)}v,\quad
 \langle Z\rangle^+_{r,x}=\fint_{\mathcal B_r^+(x)} Z\,d\mu,\quad
 \mathcal M_{r,x}(Z)=\langle |Z(\cdot,0)|\rangle_{r,x}
                       +\langle |Z|\rangle^+_{r,x}.
\]
For $r_0$ small use \eqref{eq:riesz} on a finite cover of $K$. For
each $x$ we have, in $\mathcal B_{2r_0}^+(x)$,
\[
 U(X)=H(X)+b_{n,s}\int |X-X_y|^{d-n}\chi(y)h(y)\,dy,
 \qquad \chi=1\ \text{on } B_{2r_0}(x),\quad 0\le\chi\le1.
\]
The pairs $(H,\chi)$ range over a finite family. The tangential bounds
and \eqref{eq:normalH} give
\[
 |H(X_x)|\le C_K,\qquad
 \sup_{\mathcal B_r^+(x)} |H-H(X_x)|\le C_K(r+r^2)\qquad(0<r\le r_0).
\]
We use two kernel estimates. For $\mathcal K_y(X)=|X-X_y|^{d-n}$,
\begin{align}
 \mathcal M_{r,x}(\mathcal K_y)&\le C r^{d-n}
      &&(|y-x|\le2r),\nonumber\\
 \sup_{\mathcal B_r^+(x)}|\mathcal K_y-\mathcal K_y(X_x)|
 &\le C r |y-x|^{d-n-1} &&(|y-x|\ge2r). \label{mo:kernel}
\end{align}
For the first bound enlarge both integration regions to radius $3r$
about $y$. The two integrals are bounded by
\[
 C\int_0^{3r}\rho^{d-1}\,d\rho=C' r^d,\qquad
 C\int_0^{3r}\rho^{n+a+d-n}\,d\rho=C' r^2.
\]
Divide by the masses $c r^n$ and $c' r^{n+2-d}$. The second bound follows
by differentiating the kernel.

For later use, if $a_*>0$ and $b_*\in\mathbb R$, then
\[
 w(z)=\frac{u(x+rz)-b_*}{a_*},\qquad
 W(X)=\frac{U(X_x+rX)-b_*}{a_*},\qquad
 g(v)=\frac{r^d}{a_*}f(b_*+a_*v)
\]
satisfy $W=P_{s,t}*w$ and $Lw=g(w)$ on $(\Omega-x)/r$.
Indeed the Poisson kernel has mass one. Testing with
$\phi_{x,r}(y)=\phi((y-x)/r)$ gives
\[
 \mathcal E(w,\phi)=a_*^{-1}r^{d-n}\mathcal E(u,\phi_{x,r})
     =\int g(w)\phi,\qquad
 \int g'(w)\phi^2=r^{d-n}\int f'(u)\phi_{x,r}^2
     \le [\phi]^2_{\dot H^s}.
\]

In the power case choose $B=B(r)$ large with $f(B)/B=r^{-d}$.
By \eqref{mo:potter}, $f(t)/t$ increases strictly to infinity on a tail.
Using \eqref{mo:potter} once more gives
\begin{align*}
 \left(\frac{B(r)}{B(Rr)}\right)^{a_0-1}
 \le\frac{f(B(r))/B(r)}{f(B(Rr))/B(Rr)}
 =R^d\le\left(\frac{B(r)}{B(Rr)}\right)^{b_0-1}.
\end{align*}
Hence, after reducing $r_0$,
\begin{equation}
 R^{-d/(a_0-1)}\le B(Rr)/B(r)\le R^{-d/(b_0-1)}
 \qquad(R\ge1,\ Rr\le r_0). \label{mo:powscale}
\end{equation}
Take $a_*=B(r)$ and $b_*=0$. Write
\[
 w_{x,r}(z)=\frac{u(x+rz)}{B(r)},\quad
 W_{x,r}(X)=\frac{U(X_x+rX)}{B(r)},\quad
 g_r(v)=\frac{f(B(r)v)}{f(B(r))}.
\]
By \eqref{mo:rv-cond}, $g_r(v)\to v^p$ for $v>0$.
For $v\le0$, $0\le g_r(v)\le f(0)/f(B(r))\to0$. Thus
$g_r(v)\to g(v)=(v_+)^p$. For every $z>0$,
\[
 \frac{g_r(v)-g_r(v-z)}z\le g'_r(v)\le
 \frac{g_r(v+z)-g_r(v)}z.
\]
Let $r\downarrow0$ and then $z\downarrow0$. This proves
$g'_r(v)\to g'(v)$ even at $0$. Both families $g_r,g'_r$ are
nondecreasing in $v$. On each compact interval use a finite partition
with oscillations of $g,g'$ below $\epsilon$ on every subinterval.
Bounding by endpoint values gives $g_r\to g$ in $C^1_{\mathrm{loc}}(\mathbb R)$.

We next bound the mass. Put $M_x(r)=\langle h\rangle_{r,x}$.
For $y,z\in B_r(x)$ we have $|z-y|^{d-n}\ge(2r)^{d-n}$. Thus
\[
 u(z)\ge c r^d M_x(r)-C_K\quad\text{a.e. in }B_r(x),
 \qquad M_x(r)\ge f(c r^d M_x(r)-C_K).
\]
Write $Z=r^d M_x(r)/B(r)=M_x(r)/f(B(r))$.
If $cZ-C_K/B(r)\ge1$, then
\[
 Z\ge\frac{f(B(r)[cZ-C_K/B(r)])}{f(B(r))}
   \ge [cZ-C_K/B(r)]^{a_0}.
\]
As $a_0>1$, both alternatives give $Z\le C_K$.

Split the potential into $B_{2r}(x)$, annuli of radii $2^jr$ and
a region at distance at least $r_0/2$. On each annulus
$2^{j-1}r<|y-x|\le 2^jr$, $j\ge2$, the kernel is at most $C(2^jr)^{d-n}$.
By \eqref{mo:kernel} and \eqref{mo:powscale}, with $\delta_0=d/(b_0-1)$,
\begin{equation}
 \begin{aligned}
 \mathcal M_{r,x}(U)
 &\le C_K+C\sum_{j\ge1,\ 2^jr\le r_0}(2^jr)^d M_x(2^jr)\\
 &\le C_K+C_K B(r)\sum_{j\ge1}2^{-j\delta_0}\le C_K B(r)
       \qquad(0<r<r_0/4).
 \end{aligned}\label{mo:powmean}
\end{equation}
By increasing the constant this holds up to $r_0$, using local integrability.
These mass and mean bounds require only \eqref{mo:potter}.

Let $R\ge1$ and $\rho=2^jR$, $j\ge0$. If $2\rho r\le r_0$, then
\begin{align*}
 \int_{\rho<|z|\le2\rho}\frac{|w_{x,r}(z)|}{|z|^{n+d}}\,dz
 &\le C\rho^{-d}\frac{\langle |u|\rangle_{2\rho r,x}}{B(r)}
 \le C_K\rho^{-d-\delta_0}.
\end{align*}
On the remaining annuli $r|z|>r_0/2$. The corresponding integral is bounded by
\[
 \frac{r^d}{B(r)}
 \int_{|y-x|>r_0/2}\frac{|u(y)|}{|y-x|^{n+d}}\,dy
 \le C_{K,u}\frac{r^d}{B(r)} .
\]
Summing the series gives
\begin{equation}
 \limsup_{r\downarrow0}\sup_{x\in K}
 \int_{|z|>R}\frac{|w_{x,r}(z)|}{|z|^{n+d}}\,dz
 \le C_K R^{-d-\delta_0} .\label{mo:powtail}
\end{equation}

\pdfbookmark[2]{Step 4. Rescaling for exponential growth}{modelstep4}
\proofstep{Step 4. Rescaling for exponential growth.}
In both cases of \eqref{mo:exp-cond}, $f'(t)\to\infty$. Put
\[
 \mathfrak a(t)=\frac{f(t)}{f'(t)},\quad
 b_r=\min\{t:f'(t)=r^{-d}\},\quad a_r=\mathfrak a(b_r)=r^d f(b_r).
\]
These quantities are defined for large $t$ and small $r$, respectively.
The minimum exists by continuity and monotonicity of $f'$.
It makes $b_r$ nonincreasing in $r$, even if $f'$ has constant intervals.
No derivative of $b_r$ is used.
Take $a_*=a_r$, $b_*=b_r$ in Step 3. Thus
\[
 w_{x,r}(z)=\frac{u(x+rz)-b_r}{a_r},\quad
 W_{x,r}(X)=\frac{U(X_x+rX)-b_r}{a_r},\quad
 g_r(v)=\frac{f(b_r+a_rv)}{f(b_r)} .
\]
If $f'/f\to\beta$, then $\mathfrak a\to1/\beta$. If $\tau\to1$, then
$\mathfrak a'=1-\tau\to0$ and $\mathfrak a(t)/t\to0$. In either case
$b_r-La_r\to\infty$ for fixed $L>0$ and
\[
 \sup_{|v|\le L}\left|\frac{\mathfrak a(b_r+a_rv)}{a_r}-1\right|\to0.
\]
In the second case the supremum is at most
$L\sup_{t\ge b_r-La_r}|1-\tau(t)|$. Consequently
\[
 \log g_r(v)=\int_0^v\frac{a_r}{\mathfrak a(b_r+a_rz)}\,dz\to v,\qquad
 g'_r(v)=g_r(v)\frac{a_r}{\mathfrak a(b_r+a_rv)}\to e^v
\]
locally uniformly.

For every $\eta>0$, after reducing $r_0$, we have for $R\ge1$, $Rr\le r_0$,
\begin{equation}
 C_\eta^{-1}R^{-\eta}\le\frac{a_{Rr}}{a_r}\le C_\eta R^\eta,\qquad
 0\le b_r-b_{Rr}\le C_\eta a_r R^\eta .\label{mo:expscale}
\end{equation}
Indeed, if $f'/f\to\beta$, then $a_r\asymp1$ and
\[
 \tfrac{\beta}{2}(b_r-b_{Rr})\le
 \log\frac{f(b_r)}{f(b_{Rr})}
 =d\log R+\log(a_r/a_{Rr})\le C+d\log R .
\]
If $\tau\to1$, $f'$ is eventually strictly increasing and
\[
 \left|\frac{d\log\mathfrak a}{d\log f'}\right|
 =\left|\frac{1-\tau}{\tau}\right|\le\eta/d,\qquad
 \frac{dt}{d\log f'}=\frac{\mathfrak a}{\tau}\le2\mathfrak a.
\]
Put $q=\log(f'(b_r)/f'(t))$. Integrating the two inequalities gives
\[
 e^{-\eta q/d}\le\frac{\mathfrak a(t)}{a_r}\le e^{\eta q/d},\qquad
 b_r-b_{Rr}\le2a_r\int_0^{d\log R} e^{\eta q/d}\,dq .
\]
This proves \eqref{mo:expscale}. Taking $R=r_0/r$ and first using exponent
$\eta/2$, we obtain
\begin{equation}
 a_r+a_r^{-1}+|b_r|\le C_\eta r^{-\eta}
 \qquad(\eta>0). \label{mo:slow}
\end{equation}

We claim a uniform bound on $S_x(r):=\langle h/f(b_r)\rangle_{r,x}$.
First use stability with $\psi((\cdot-x)/r)$, where $\psi\in C_c^\infty(B_2)$
equals one on $B_1$. Then
\[
 \int_{B_r(x)}f'(u)\le r^{n-d}[\psi]_{\dot H^s}^2.
\]
Also
\[
 \left(\frac{f(z)}{f(b_r)}\right)^{1/2}
 \le C(1+r^d f'(z))\qquad(z\in\mathbb R).
\]
For $z\le b_r$ use monotonicity. For $z>b_r$, use $f'\asymp f$
in the first case. In the second case integrate $d\log f'/d\log f=\tau\ge1/2$.

Put $A_r=\langle U\rangle^+_{r,x}$, $O_r=\langle|U-A_r|\rangle^+_{r,x}$
and $H_r=h/f(b_r)$. Apply Theorem~\ref{thm:sob} to
$u(x+2r\,\cdot)-A_{2r}$ in $B_1$.
Its reaction is $(2r)^d f(A_{2r}+\cdot)$, so
\[
 (2r)^d\langle h^2\rangle_{r,x}^{1/2}\le C O_{2r}.
\]
Since $a_r=r^df(b_r)$, H\"older's inequality gives
\begin{equation}
 \begin{aligned}
 \langle H_r^{1/2}\rangle_{r,x}&\le C,\qquad
 \langle H_r^2\rangle_{r,x}^{1/2}\le C O_{2r}/a_r,\\
 S_x(r)&\le\langle H_r^{1/2}\rangle_{r,x}^{2/3}
             \langle H_r^2\rangle_{r,x}^{1/3}
       \le C(O_{2r}/a_r)^{2/3}.
 \end{aligned}\label{mo:interp}
\end{equation}

We now estimate $O_{2r}$. For $r<r_0/8$, subtract the constant
\[
 c_{x,r}=H(X_x)+b_{n,s}\int_{|y-x|>4r}
                  |x-y|^{d-n}\chi(y)h(y)\,dy .
\]
By \eqref{mo:kernel}, the contribution from $B_{4r}(x)$ is bounded by
\[
 C r^{d-n}\int_{B_{4r}(x)}h
 =C' a_{4r}S_x(4r).
\]
If $4r\le\rho=2^j r\le r_0/2$, the contribution from
$\rho<|y-x|\le2\rho$ is at most
\[
 C(r/\rho)\rho^{d-n}\int_{B_{2\rho}(x)}h
 \le C2^{-j}a_{2\rho}S_x(2\rho).
\]
The remaining region has distance at least $r_0/2$, so its contribution
is at most $C_Kr$. Use \eqref{mo:expscale} and \eqref{mo:slow} with
$0<\eta<1$. Then
\begin{align*}
 \mathcal M_{2r,x}(U-c_{x,r})
 &\le C_Kr+C a_{4r}S_x(4r)
   +C\sum_{4r\le 2^jr\le r_0/2}2^{-j}a_{2^{j+1}r}S_x(2^{j+1}r)\\
 &\le C_K a_r\left(1+\sup_{4r\le\rho\le r_0} S_x(\rho)\right),
\end{align*}
since $\sum_{j\ge2}2^{-j(1-\eta)}<\infty$ and $r/a_r\le C r^{1-\eta}$.
Replacing $c_{x,r}$ by $A_{2r}$ costs at most a factor three.
For $0<\delta<r_0$ put $Z_\delta=\sup_{x\in K,\ \delta\le r\le r_0}S_x(r)$.
It is finite by local integrability. For $r_0/8\le r\le r_0$
the same argument using only the integral of $h$ bounds $S_x(r)$ uniformly.
For smaller $r$, insert the estimate for $O_{2r}$ in \eqref{mo:interp}.
Thus
\[
 Z_\delta\le C_K(1+Z_\delta)^{2/3}
 \quad\Longrightarrow\quad \sup_\delta Z_\delta<\infty .
\]
Returning to the oscillation estimate at $r/2$, we get
\[
 O_r+\langle |u-A_r|\rangle_{r,x}\le C_Ka_r
\]
by \eqref{mo:expscale}, enlarging $C_K$ on fixed outer scales.

Now let $x\in K\cap\Sigma$. Take $L_0>0$ with $e^{-L_0}<\lambda_0/2$,
where $\lambda_0$ is from Theorem~\ref{thm:eps}.
For small $r$, $r^d f'(b_r-L_0a_r)=g'_r(-L_0)<\lambda_0$.
If $Q_r\le b_r-L_0a_r$, the point criterion gives $u^\sharp(x)<\infty$.
Hence
\[
 A_r=Q_r-M O_r>b_r-L_0a_r-M O_r\ge b_r-C_Ka_r.
\]
Choose $L_1$ so large that $g_r(L_1)>2(1+\sup_\delta Z_\delta)$
for small $r$. Then
\[
 \begin{aligned}
 \frac{|\{u>b_r+L_1a_r\}\cap B_r(x)|}{|B_r|}
 &\le\frac{S_x(r)}{g_r(L_1)}\le\tfrac12,\\
 \tfrac12(A_r-b_r-L_1a_r)_+&\le \langle |u-A_r|\rangle_{r,x}.
 \end{aligned}
\]
Thus $A_r\le b_r+C_Ka_r$. Combining both bounds gives
\begin{equation}
 \mathcal M_{r,x}(U-b_r)\le C_K a_r\qquad(x\in K\cap\Sigma).
 \label{mo:center}
\end{equation}
Finally take $0<\eta<\min\{1,d/4\}$, $R\ge1$ and $\rho=2^jR$.
For $2\rho r\le r_0$, \eqref{mo:center} and \eqref{mo:expscale} give
\[
 \int_{\rho<|z|\le2\rho}\frac{|w_{x,r}(z)|}{|z|^{n+d}}\,dz
 \le C_K\rho^{-d}\frac{a_{2\rho r}+|b_{2\rho r}-b_r|}{a_r}
 \le C_{K,\eta}\rho^{-d+\eta}.
\]
The sum over annuli with $2\rho r>r_0$ is bounded by
$C_{K,u}r^d(1+|b_r|)/a_r=o(1)$ by \eqref{mo:slow}.
We have proved
\begin{equation}
 \limsup_{r\downarrow0}\sup_{x\in K\cap\Sigma}
 \int_{|z|>R}\frac{|w_{x,r}(z)|}{|z|^{n+d}}\,dz
 \le C_{K,\eta} R^{-d+\eta} .\label{mo:exptail}
\end{equation}

\pdfbookmark[2]{Step 5. Compactness and persistence of singular points}{modelstep5}
\proofstep{Step 5. Compactness and persistence of singular points.}
Let $x_j\in K\cap\Sigma$ and $r_j\downarrow0$.
Write $(w_j,W_j,g_j)=(w_{x_j,r_j},W_{x_j,r_j},g_{r_j})$.
For every fixed $R\ge1$ and all sufficiently large $j$,
\begin{equation}
 \mathcal M_{2R,0}(W_j)\le
 \begin{cases}
 C_K B(2Rr_j)/B(r_j)\le C_K R^{-\delta_0},\\[1mm]
 C_K(a_{2Rr_j}+|b_{2Rr_j}-b_{r_j}|)/a_{r_j}\le C_{K,\eta} R^\eta ,
 \end{cases}
 \label{mo:meanscaled}
\end{equation}
for power and exponential growth, respectively. This follows from
\eqref{mo:powmean}, \eqref{mo:powscale}, \eqref{mo:center} and
\eqref{mo:expscale}. The constants are independent of $R$.
By Theorem~\ref{thm:closed} on increasing balls, pass to one subsequence
such that for every $R$,
\begin{align*}
 W_j&\to W &&\text{in }H^1(\mathcal B_R^+,d\mu),\\
 w_j&\to w=\operatorname{Tr}W &&\text{in }H^s(B_R)\ \text{and a.e.},\\
 g_j(w_j)&\to g(w)&&\text{in }L^2(B_R).
\end{align*}
Indeed, Theorem~\ref{thm:closed} gives strong $L^2$ compactness of the sources.
At every point of finite convergence of $w_j$, the sequence of heights is bounded.
Thus $g_j(w_j)\to g(w)$ there, since $g_j\to g$ locally uniformly,
with $g(v)=(v_+)^p$ or $e^v$. This identifies the strong limit.

By Fatou, the bounds \eqref{mo:powtail} and \eqref{mo:exptail}
hold for $w$ as well. Consequently
\[
 \limsup_j\|w_j-w\|_{L_s^1}
 \le\limsup_j\int_{|z|>R}(|w_j|+|w|)|z|^{-n-d}\,dz
 \xrightarrow[R\to\infty]{}0 .
\]
For fixed $(z,t)$ with $t>0$, $P_{s,t}(z-y)\le C_{z,t}(1+|y|)^{-n-d}$.
Hence $W=P_{s,t}*w$. For $\phi\in C_c^\infty(\mathbb R^n)$,
$|L\phi(y)|\le C_\phi(1+|y|)^{-n-d}$. Therefore
\[
 \begin{aligned}
 \int w L\phi&=\lim_j\int w_j L\phi=\lim_j\int g_j(w_j)\phi=\int g(w)\phi,\\
 \int g'(w)\phi^2&\le\liminf_j\int g'_j(w_j)\phi^2\le[\phi]^2_{\dot H^s}.
 \end{aligned}
\]

To recover the full interaction energy, apply Theorem~\ref{thm:sob} to
$w_j(2R\,\cdot)$ on $B_1$. Its reaction is $(2R)^d g_j$. By
\eqref{mo:meanscaled} we obtain, with a constant independent of $R$,
\[
 \langle |w|^2\rangle_{R,0}^{1/2}
 =\lim_j\langle |w_j|^2\rangle_{R,0}^{1/2}
 \le C\limsup_j\mathcal M_{2R,0}(W_j)
 \le\begin{cases}C_K R^{-\delta_0},&\text{power},\\
                  C_{K,\eta}R^\eta,&\text{exponential}.\end{cases}
\]
In particular, since $2\eta<d$,
\[
 \int_{|z|>1}\frac{|w(z)|^2}{|z|^{n+d}}\,dz
 \le C\sum_{i\ge0}2^{-id}\langle |w|^2\rangle_{2^{i+1},0}
 \le C_{K,\eta}\sum_{i\ge0}2^{-i(d-2\eta)}<\infty .
\]
For $R\ge1$, split $B_R\times\mathbb R^n$ at $|y|=2R$. This gives
\[
 [w]_{B_R}^2
 \le C\|w\|_{H^s(B_{2R})}^2
 +C_R\int_{|y|>2R}\frac{|w(y)|^2}{|y|^{n+d}}\,dy <\infty .
\]
For $\phi\in C_c^\infty(B_R)$, symmetrization gives
$\int wL\phi=\mathcal E(w,\phi)$. Indeed, truncate the kernel at $|x-y|=\epsilon$.
The truncated pairings converge by Cauchy--Schwarz.
The truncated operators on $\phi$ are bounded by $C_\phi(1+|x|)^{-n-d}$,
uniformly for $0<\epsilon<1$, by Taylor's formula.
Thus $w$ is a stable entire energy solution. In the power case,
$w_j\ge-C_K/B(r_j)$ on each fixed ball for large $j$, whence $w\ge0$.

Suppose $y_j\to y$ and $x_j+r_jy_j\in\Sigma$. If $y$ were regular
for $w$, then $m=w^\sharp(y)<\infty$.
Lemma~\ref{lem:rep} gives $A_\rho(W;y)\to m$ and
$\liminf_{X\to(y,0),\,t>0}W(X)\ge m$. Hence
\[
 \begin{aligned}
 O_\rho(W;y)
 &\le 2\fint_{\mathcal B_\rho^+(y)}|W-m|\,d\mu\\
 &=2(A_\rho(W;y)-m)+4\fint_{\mathcal B_\rho^+(y)}(m-W)_+\,d\mu
 \longrightarrow0 .
 \end{aligned}
\]
Thus $Q_\rho(W;y)\to m$.
Fix $\rho>0$ so small that $\rho^d g'(Q_\rho(W;y))<\lambda_0$.
For $Z_j(X)=W_j(X+(y_j-y,0))$,
\[
 \begin{aligned}
 \|Z_j-W\|_{L^1(\mathcal B_\rho^+(y),d\mu)}
 &\le \|W_j-W\|_{L^1(\mathcal B_{2\rho}^+(y),d\mu)}\\
 &\quad+\|W(\cdot+(y_j-y,0))-W\|_{L^1(\mathcal B_\rho^+(y),d\mu)}
 \longrightarrow0.
 \end{aligned}
\]
Indeed horizontal translations preserve $d\mu$ and are continuous in
local $L^1(d\mu)$. It follows that
\[
 \begin{aligned}
 |Q_\rho(W_j;y_j)-Q_\rho(W;y)|
 &\le (1+2M)\langle |Z_j-W|\rangle^+_{\rho,y}\longrightarrow0,\\
 \rho^d g'_j(Q_\rho(W_j;y_j))
 &\longrightarrow \rho^d g'(Q_\rho(W;y))<\lambda_0.
 \end{aligned}
\]
The pointwise criterion now implies $y_j\in\mathrm{Reg}(w_j)$ for large $j$.
Since the change of height is affine with positive slope, this is impossible.
We have proved
\begin{equation}
 x_j+r_j y_j\in\Sigma,\quad y_j\to y
 \quad\Longrightarrow\quad y\in\Sigma(w).
 \label{mo:persist}
\end{equation}
In particular $0\in\Sigma(w)$.

\pdfbookmark[2]{Step 6. Monotonicity for the pure models}{modelstep6}
\proofstep{Step 6. Monotonicity for the pure models.}
Fix $x\in\Omega$. Put $X_x=(x,0)$,
$B^+=\mathcal B_1^+$, $S^+=\partial\mathcal B_1\cap\{t>0\}$ and
$d\sigma_a=t^a\,d\mathcal H^n$. Write $\dot g=r\,dg/dr$. We use the following scalings.
\[
\begin{array}{c|c|c|c|c}
 f & W_r(X)&\ell&J_0(z)&\Phi(z)\\ \hline
 (z_+)^p&r^\alpha U(X_x+rX)&\alpha&z^2/2&(z_+)^{p+1}/(p+1)\\
 e^z&U(X_x+rX)+d\log r&d&z&e^z
\end{array}
\]
Write $w_r=W_r(\cdot,0)$. Let $0<r_1<r_2<{\rm dist}(x,\Omega^c)$. We claim
\begin{align}
 E(r)&=\frac12\int_{B^+}|\nabla W_r|^2\,d\mu
 -\kappa_s\int_{B_1}\Phi(w_r)
 +\ell\int_{S^+}J_0(W_r)\,d\sigma_a,\nonumber\\
 E(r_2)-E(r_1)
 &=\int_{r_1}^{r_2}\int_{S^+}
 |\partial_\nu W_r+\ell J_0'(W_r)|^2\,d\sigma_a\,\frac{dr}{r}.
 \label{mo:weiss}
\end{align}
For the model formulas see the proof of \cite[Theorem~1.4]{ddw}
for powers and \cite[Theorem~1.3]{hyclass} for the exponential.
We justify the identities in the present energy class.
In the power case the coefficient of $\int_{S^+}W_r^2\,d\sigma_a$
is $\alpha/2=s/(p-1)$, as in the calculation in \cite[Section~4]{ddw}.
Indeed, on $S^+$ we have $\dot W_r=\partial_\nu W_r+\alpha W_r$, so
\[
 \partial_\nu W_r\,\dot W_r
 =|\dot W_r|^2-\frac{\alpha}{2}\,\partial_{\log r}(W_r^2).
\]

We give the calculation also for the two changes of scale in Step~9.
Allow $\ell=\ell(r)$, $\Phi=\Phi_r$, and write
\[
 W_r(X)=c(r)U(X_x+rX)+b_0(r),\quad c(r)>0,\quad
 \Phi_r(z)=r^d c(r)^2 F\left(\frac{z-b_0(r)}{c(r)}\right),\quad F'=f .
\]
The scale parameters are $C^1$ on the interval under consideration.
For Step~9 we restrict $r_2$ to the range of those normalizations. In the two rows above choose
$F(z)=(z_+)^{p+1}/(p+1)$ and $F(z)=e^z$, respectively.
Then $\Phi_r=\Phi$. In all four cases one has
\begin{align*}
 \dot W_r&=X\cdot\nabla W_r+\frac{\dot c}c(W_r-b_0)+\dot b_0
          =X\cdot\nabla W_r+\ell J_0'(W_r),\\
 \partial_\nu^a W_r&=\kappa_s r^d c f(u(x+r\,\cdot))
                 =\kappa_s\Phi_r'(w_r).
\end{align*}
Use $(\partial_{\log r}\Phi_r)(z)$ for the derivative at fixed $z$.
With these choices in the first line of \eqref{mo:weiss}, we have
\begin{align}
 \dot E(r)&=\mathcal D(r)+\mathcal R(r),\qquad
 \mathcal D(r)=\int_{S^+}|\partial_\nu W_r+\ell J'_0(W_r)|^2\,d\sigma_a,
 \nonumber\\
 \mathcal R(r)&=\dot\ell\int_{S^+}J_0(W_r)\,d\sigma_a
    -\kappa_s\int_{B_1}(\partial_{\log r}\Phi_r)(w_r).
 \label{mo:varE}
\end{align}
More precisely, we claim that
\[
 E(r_2)-E(r_1)=\int_{r_1}^{r_2}(\mathcal D(r)+\mathcal R(r))\,\frac{dr}{r}.
\]
The radial derivatives on spheres are needed only for a.e.\ radius.

First let $u$ be locally bounded. We work in dimension $n\ge2$ by Step~1.
Since $f(u)$ is locally bounded, first
$u\in C^\delta_{\rm loc}$ for $0<\delta<\min\{d,1\}$.
For each exponent below one, $f(u)$ inherits this regularity.
The interior estimates used in Section~\ref{sec:sob} thus increase the exponent
by at least $d/4$ at each step, avoiding integers, until $u\in C^1_{\rm loc}$.
Locally uniformly at the base,
\[
 \nabla_z W_r\to\nabla w_r,\qquad
 -t^a\partial_tW_r\to\kappa_s\Phi_r'(w_r),\qquad
 t\partial_tW_r=O(t^d).
\]
Indeed, use the decomposition \eqref{eq:riesz}. In its potential term,
differentiate the compactly supported density for the tangential derivatives.
For the flux use the Poisson kernel of order $1-s$.
For the homogeneous remainder use the zero flux estimate.
All bounds are uniform for $r_1\le r\le r_2$.

Put $B^+_\epsilon=B^+\cap\{t>\epsilon\}$, $S^+_\epsilon=S^+\cap\{t>\epsilon\}$
and $D_\epsilon=\{|z|^2<1-\epsilon^2\}$. Integration by parts gives
\begin{align*}
 \frac12\partial_{\log r}\int_{B^+_\epsilon}|\nabla W_r|^2\,d\mu
 &=\int_{B^+_\epsilon}\nabla W_r\cdot\nabla\dot W_r\,d\mu\\
 &=\int_{S^+_\epsilon}\partial_\nu W_r\,\dot W_r\,d\sigma_a
  -\int_{D_\epsilon}(\epsilon^a\partial_tW_r\,\dot W_r)(z,\epsilon)\,dz .
\end{align*}
Integrate in $dr/r$ and send $\epsilon\downarrow0$. The flat term tends to
$+\kappa_s\int_{B_1}\Phi'_r(w_r)\dot w_r$ under this integral.
For the curved term use polar coordinates. With $D_w=n+2-d$,
\begin{equation}
 \int_{r_1}^{r_2}\!\int_{S^+}|G(X_x+r\omega)|^2\,d\sigma_a(\omega)\frac{dr}r
 =\int_{r_1<|Y|<r_2,\ t>0}
   \frac{|G(X_x+Y)|^2}{|Y|^{D_w}}\,d\mu(Y).
 \label{mo:polar}
\end{equation}
Apply this to $G=U,\nabla U$. The spherical factors are in $L^2$ in angle and scale.
On the other hand,
\begin{align*}
 \partial_{\log r}\int_{B_1}\Phi_r(w_r)
 &=\int_{B_1}\Phi'_r(w_r)\dot w_r+\int_{B_1}(\partial_{\log r}\Phi_r)(w_r),\\
 \partial_{\log r}\left(\ell\int_{S^+}J_0(W_r)\,d\sigma_a\right)
 &=\int_{S^+}\big(\ell J'_0(W_r)\dot W_r+\dot\ell J_0(W_r)\big)\,d\sigma_a .
\end{align*}
The last formula follows along almost every ray and then by \eqref{mo:polar}.
The flat terms cancel. On $S^+$,
$\dot W_r=\partial_\nu W_r+\ell J'_0(W_r)$. This proves \eqref{mo:varE}.

Next take $u_j$ from Theorem~\ref{thm:approx} on $B_R(x)\Subset\Omega$ with $R>r_2$. Use the same $c,b_0,\ell$ and replace $\Phi_r$ by
$\lambda_j\Phi_r$. By Theorems~\ref{thm:approx} and \ref{thm:closed}, locally,
\[
 U_j\to U\ \text{in }H^1(d\mu),\quad u_j\to u\ \text{in }L^2,\quad
 f(u_j)\to f(u)\ \text{in }L^2
\]
along a subsequence. Indeed the limit extension is fixed by local $L^1(d\mu)$
convergence, and $\lambda_j\to1$. Also $u_1\le u_j\le u$ and $u_1$ is locally
bounded. Thus
\[
 \begin{aligned}
 |F(u_j)-F(u)|&\le f(u)|u_j-u|,\\
 \|u_j f(u_j)-u f(u)\|_1
 &\le\|u_j-u\|_2\|f(u_j)\|_2+\|u\|_2\|f(u_j)-f(u)\|_2.
 \end{aligned}
\]
Both differences tend to zero in local $L^1$. These are precisely the
products needed on the flat boundary. In fact, for $v=(z-b_0)/c$,
\[
 (\partial_{\log r}\Phi_r)(z)
 =r^dc^2\left[\left(d+2\frac{\dot c}{c}\right)F(v)
               -\left(\frac{\dot b_0}c+\frac{\dot c}c v\right)f(v)\right].
\]
The coefficients and the change of variables on the flat disks are bounded
on $[r_1,r_2]$. Fix $0<l<r_1<r_2<L<R$ and take any $\rho\in[r_1,r_2]$. The one-dimensional trace inequality gives
\begin{align}
 \int_{S^+}|Z(X_x+\rho\omega)|^2\,d\sigma_a(\omega)
 &\le C_{l,L}\int_{S^+}\int_l^L(|Z|^2+|\partial_q Z|^2)(X_x+q\omega)
                          q^{D_w-1}dq\,d\sigma_a(\omega) \nonumber\\
 &\le C_{l,L}\int_{\mathcal B_L^+(x)}(|Z|^2+|\nabla Z|^2)\,d\mu .
 \label{mo:sphere}
\end{align}
Apply \eqref{mo:sphere} to $U_j-U$ at both endpoints.
Apply \eqref{mo:polar} to $U_j-U,\nabla(U_j-U)$ in the scale integral.
In particular the expressions inside the square in $\mathcal D_j$ converge
in $L^2(d\sigma_a\,dr/r)$, since $J_0'$ is affine.
The spherical terms in $\mathcal R_j$ converge in $L^1(dr/r)$ since
$J_0$ is linear or quadratic and $\dot\ell$ is bounded on $[r_1,r_2]$.
The flat terms converge by the preceding product estimates and $\lambda_j\to1$.
This proves the integral identity for every pair $r_1,r_2$ in the range of the scaling.
In particular $E$ is locally absolutely continuous and \eqref{mo:varE} holds a.e.
In the first two cases $\mathcal R=0$, and \eqref{mo:weiss} follows.

Let $x\in\Sigma$ for one of the two pure equations.
Here the normalizations coincide with those in Steps~3--5.
By the compactness there and \eqref{mo:sphere},
\[
 \sup_{0<r<r_0}\left(\|W_r\|_{H^1(B^+,d\mu)}
  +\|W_r\|_{L^2(S^+,d\sigma_a)}
  +\|w_r\|_{L^2(B_1)}+\|f(w_r)\|_{L^2(B_1)}\right)<\infty.
\]
For the power term use
$\int_{B_1}(w_r)_+^{p+1}\le\|w_r\|_2\|f(w_r)\|_2$.
Hence $|E(r)|\le C$ and $E(0+)$ is finite.
Fix $0<A<B$ and $r_j\downarrow0$. Then
\[
 0\le\int_A^B\mathcal D(qr_j)\frac{dq}q
   =E(Br_j)-E(Ar_j)\longrightarrow0 .
\]
On $S^+$ the expression squared in $\mathcal D(qr_j)$ equals, at $X=q\omega$,
\[
 q^\alpha(X\cdot\nabla W_{r_j}+\alpha W_{r_j})(X)
 \quad\text{or}\quad
 (X\cdot\nabla W_{r_j}+d)(X).
\]
By \eqref{mo:polar} and strong local $H^1(d\mu)$ convergence, the limit vanishes
on each half-annulus. Integration along rays gives, for every $\lambda>0$,
\begin{align}
 X\cdot\nabla W+\alpha W=0
 &\quad\Longrightarrow\quad W(\lambda X)=\lambda^{-\alpha}W(X),\nonumber\\
 X\cdot\nabla W+d=0
 &\quad\Longrightarrow\quad W(\lambda X)=W(X)-d\log\lambda .
 \label{mo:hom}
\end{align}
The trace inherits the same identities. We call such limits at a fixed
singular center homogeneous blow-ups.

\pdfbookmark[2]{Step 7. Removal of one spatial variable}{modelstep7}
\proofstep{Step 7. Removal of one spatial variable.}
Let $W$ be the Poisson extension of a stable entire energy solution $w$
of a pure equation in dimension $n\ge2$. Assume \eqref{mo:hom}.
Let $0\ne y\in\Sigma(w)$. Write $Y=(y,0)$ and rescale $W$ about $Y$
on scales $r_j\downarrow0$ as in Step~6. Denote the rescalings by $Z_j$.
By Step~5, $Z_j\to Z$ locally in $H^1(d\mu)$ along a subsequence.
For $\tau\in\mathbb R$ put $c_j=1+r_j\tau$. For large $j$, $c_j>0$ and
\[
 Y+r_j(X+\tau Y)=c_j(Y+r_jX/c_j).
\]
Therefore
\[
 Z_j(X+\tau Y)=
 \begin{cases}
 c_j^{-\alpha}Z_j(X/c_j),&\text{power},\\
 Z_j(X/c_j)-d\log c_j,&\text{exponential}.
 \end{cases}
\]
For each $R>0$ and large $j$,
\[
 \|Z_j(\cdot/c_j)-Z\|_{L^2(\mathcal B_R^+,d\mu)}
 \le c_j^{D_w/2}\|Z_j-Z\|_{L^2(\mathcal B_{2R}^+,d\mu)}
     +\|Z(\cdot/c_j)-Z\|_{L^2(\mathcal B_R^+,d\mu)}\to0 .
\]
For the second term approximate $Z$ by continuous functions.
Thus $Z(\cdot+\tau Y)=Z$ in local $L^2(d\mu)$ for all $\tau$.
After rotation $\partial_{x_n}Z=0$ in distributions. Write
$Z(x',x_n,t)=Z_0(x',t)$ and $z(x',x_n)=z_0(x')$ for its trace.

We verify the equation and stability in dimension $n-1$.
By integration in the last variable,
\begin{align*}
 \int_{\mathbb R}P^{(n)}_{s,t}(x',b)\,db&=P^{(n-1)}_{s,t}(x'),\\
 \int_{\mathbb R}(1+|(x',b)|)^{-n-d}\,db&\asymp(1+|x'|)^{-(n-1)-d}.
\end{align*}
The first formula follows by scaling and unit mass. Thus $Z_0=P^{(n-1)}_{s,t}*z_0$.
The second gives the weighted square tail of $z_0$ from Step~5.
The local trace theorem gives $z_0\in H^s_{\rm loc}$. Together these bounds
give finite interaction energy on bounded balls.
Testing with $\Phi(x',t)\chi(x_n)$, $\int\chi=1$, in the weak extension equation gives
\[
 \int\nabla Z_0\cdot\nabla\Phi\,d\mu_{n-1}
 =\kappa_s\int f(z_0)\Phi(\cdot,0),\qquad d\mu_{n-1}=t^a dx'\,dt .
\]
Since $Z_0$ is the Poisson extension, the pairing identity \eqref{pr:pair} gives
$\mathcal E^{(n-1)}(z_0,\phi)=\int f(z_0)\phi$.
Local integrability of $f(z_0),f'(z_0)$ follows by integrating over a unit interval
in $x_n$.
For stability take $\phi(x')R^{-1/2}\chi(x_n/R)$, now with $\|\chi\|_2=1$.
Plancherel and dominated convergence give
\begin{align*}
 \int_{\mathbb R^{n-1}}f'(z_0)\phi^2
 &\le\iint (|\xi'|^2+|\eta|^2/R^2)^s
        |\widehat\phi(\xi')|^2|\widehat\chi(\eta)|^2\,d\xi'\,d\eta\\
 &\longrightarrow [\phi]^2_{\dot H^s(\mathbb R^{n-1})}.
\end{align*}
Here $\phi,\chi$ are smooth and compactly supported. Finally,
\[
 \Sigma(z)=\Sigma(z_0)\times\mathbb R,\qquad 0\in\Sigma(z_0).
\]
The first assertion follows from local essential boundedness. The second
follows from \eqref{mo:persist} at $y$.

\pdfbookmark[2]{Step 8. Dimension reduction}{modelstep8}
\proofstep{Step 8. Dimension reduction.}
Let $m=m_s$ in the exponential case and $m=N_{s,p}$ in the power case.
We first consider the pure equations in dimension $k$.

\emph{The case $k<m$.}
For the exponential equation apply Step~1. Consider the power equation.
Step~1 treats $k=1$. Let $2\le k<N_{s,p}$.
At a singular point take a blow-up $W$. By Steps~5 and 6,
$w\ge0$, $0\in\Sigma(w)$ and $W$ is homogeneous.

Let $A^+=\mathcal B_1^+\setminus\overline{\mathcal B_{1/2}^+}$. If $k\le d+2\alpha$, then
\[
 \int_{\mathcal B_1^+}|\nabla W|^2\,d\mu
 =\sum_{j=0}^\infty 2^{-j(k-d-2\alpha)}
   \int_{A^+}|\nabla W|^2\,d\mu .
\]
Finiteness forces $\nabla W=0$ on $A^+$. By \eqref{mo:hom}, $W=0$,
contrary to $0\in\Sigma(w)$.
If $k>d+2\alpha$, then
\[
 p>\frac{k+d}{k-d},\qquad pK_{k,s}(\alpha)>H_{k,s}.
\]
Indeed the second inequality follows from $k<N_{s,p}$ and \eqref{mo:dimensions}.
In this range the homogeneous classification is due to
D\'avila, Dupaigne and Wei \cite[Theorem~5.1]{ddw}.
For clarity, Lemma~\ref{mo:radial} below gives the needed implication
directly for nonnegative homogeneous energy solutions. Its proof uses
only the power kernel identity, stability and the sharp Hardy inequality.
It requires no boundedness on annuli.
Here $w^p\in L^2_{\rm loc}$ by Step~5. Thus $w=0$,
contrary to $0\in\Sigma(w)$.

\emph{The case $k=m$.}
Step~7 and the result for $k=m-1$ imply
\begin{equation}
 W\text{ homogeneous and stable in dimension }m
 \quad\Longrightarrow\quad \Sigma(w)\subset\{0\}
 \label{mo:off}
\end{equation}
for either pure equation. Suppose distinct singular points $x_j$ tend to
$x\in\Omega$. Theorem~\ref{thm:eps} gives $x\in\Sigma$.
Choose a subsequence with $x_j\ne x$ and
\[
 r_j=|x_j-x|\downarrow0,\qquad (x_j-x)/r_j\to y,\qquad |y|=1 .
\]
By Steps~5 and 6 a further subsequence gives a homogeneous limit
singular at $y$, contrary to \eqref{mo:off}. Thus the singular set
meets every compact subset in finitely many points.

\emph{Hausdorff content under rescaling.}
For $h>0$ let
\[
 C_h(E)=\inf\left\{\sum_i r_i^h:E\subset\bigcup_i B_{r_i}(x_i)\right\}
\]
with countable open ball covers. Then $C_h(E)=0$ if and only if
$\mathcal H^h(E)=0$, since $r_i^h\le\sum_jr_j^h$.
If $E$ is compact with $C_h(E)>0$, there exist $x\in E$ and
$r_j\downarrow0$ such that
\begin{equation}
 C_h(E\cap B_{r_j}(x))\ge 2^{-h-2}r_j^h.
 \label{mo:density}
\end{equation}
Indeed, otherwise $E$ is the union over $l\ge1$ of sets $E_l$ on which
the reverse strict inequality holds for every $0<r<1/l$.
Take a finite initial cover of $E_l$ by balls centered in $E_l$ of such radii.
Cover $E_l\cap B_r$ in each parent at cost $<2^{-h-1}r^h$.
Discard empty intersections with $E_l$. Recenter on $E_l$ and double the radii.
The new cost is $<r^h/2$, so all child radii are $<r$. Iteration gives
$C_h(E_l)=0$ for each $l$, a contradiction.

Apply this fact to a compact $E\subset\Sigma$.
Take any limit given by Step~5 on a subsequence of the radii in \eqref{mo:density}.
By \eqref{mo:persist}, every open neighborhood of
$\Sigma(w)\cap\overline B_1$ contains $((E-x)/r_j)\cap B_1$ for large $j$.
Otherwise a subsequence outside the neighborhood would converge to a point in it.
Since $C_h(((E-x)/r_j)\cap B_1)\ge2^{-h-2}$, taking open covers gives
\begin{equation}
 C_h(\Sigma(w)\cap\overline B_1)\ge 2^{-h-2}.
 \label{mo:transfer}
\end{equation}

\emph{The case $k>m$.}
Suppose the bound holds in dimension $k-1$ and take
$k-m<h<\dim_{\mathcal H}\Sigma$. Exhaust $\Omega$ by compact sets.
As $\Sigma$ is relatively closed, there is a compact $E\subset\Sigma$
with $\mathcal H^h(E)>0$. Steps~5 and 6 and \eqref{mo:transfer}
give a homogeneous limit $W$ with
$\mathcal H^h(\Sigma(w)\cap\overline B_1)>0$.
Since $h>0$, for some $l\ge2$ we have
\[
 \mathcal H^h\big(\Sigma(w)\cap\{1/l\le |y|\le1\}\big)>0 .
\]
Apply \eqref{mo:density}--\eqref{mo:transfer} to this compact set.
The next limit $Z$ satisfies $\dim_{\mathcal H}\Sigma(z)\ge h$.
Its center of rescaling is nonzero. Hence Step~7 gives
$\Sigma(z)=\Sigma(z_0)\times\mathbb R$ up to rotation.
For every $M>0$, $B_\rho\times[-M,M]$ is covered by
$C_M/\rho$ balls of radius $2\rho$ if $0<\rho<1$.
Covering the first factor and exhausting the second gives
\[
 h\le \dim_{\mathcal H}\Sigma(z)
 \le\dim_{\mathcal H}\Sigma(z_0)+1
 \le k-1-m+1=k-m .
\]
This contradiction proves the pure-model bounds.

\emph{Return to \eqref{mo:exp-cond} and \eqref{mo:rv-cond}.}
At any singular point, Step~5 gives a singular entire solution of the
corresponding pure equation. This excludes singularities for $n<m$.
For $n\ge m$, if $n-m<h<\dim_{\mathcal H}\Sigma$, use
\eqref{mo:transfer} once. It gives a pure solution with singular set
of dimension at least $h$, contrary to the preceding bounds.
Here the first limit may be inhomogeneous. At $n=m$ we have proved
$\dim_{\mathcal H}\Sigma\le0$.

\pdfbookmark[2]{Step 9. Local finiteness at the critical dimension}{modelstep9}
\proofstep{Step 9. Local finiteness at the critical dimension.}
Let $n=m$ and $x\in\Sigma$.
We change the normalization at $x$ and prove
\begin{equation}
 \sup_{0<r<r_0}|E(r)|<\infty,\qquad
 \int_0^{r_0}|\mathcal R(r)|\,\frac{dr}r<\infty
 \label{mo:errgoal}
\end{equation}
for \eqref{mo:varE}. Write $u_r(z)=u(x+rz)$. All sets involving $u_r$ below
are subsets of $B_1$. On $B_1$, $u_r\ge-C_x$ by the local lower bound.

\emph{The exponential case.}
Assume \eqref{mo:expBV} and $f'/f\to\beta\in(0,\infty)$. Put $\psi=F/f$.
By l'H\^opital's rule, $\psi\to1/\beta$. For small $r$ choose the unique
$b=b(r)$ on the increasing tail of $F$ such that $r^d F(b)=1$. Then
\begin{align*}
 W_r&=U(X_x+rX)-b,&
 \Phi_r(z)&=r^d F(b+z),\\
 J_0(z)&=z,&
 \ell&=-\dot b=d F(b)/f(b)=d\psi(b).
\end{align*}
We compare this choice with $f'(b_r)=r^{-d}$, $a_r=f(b_r)/f'(b_r)$ of Step~4.
Since $f'/f\to\beta$,
\[
 r^df(b)\to\beta,\qquad
 \frac{f(b)}{f(b_r)}\to\beta^2,\qquad
 \int_{b_r}^b\frac{f'}f\to 2\log\beta .
\]
It follows that $b-b_r\to 2\log(\beta)/\beta$, $a_r\to1/\beta$. Thus
\[
 W_r=a_r W_{x,r}+b_r-b .
\]
Steps~4--5 and \eqref{mo:sphere} give
\[
 \|W_r\|_{H^1(B^+,d\mu)}+\|W_r\|_{L^2(S^+,d\sigma_a)}
   +\|r^d f(u_r)\|_{L^2(B_1)}\le C.
\]
In the last term use $r^df(b_r)=a_r$. Since $|F|\le C_x(1+f)$
on the range of $u_r$, the energy is bounded.
Moreover,
\[
 \int_0^{r_0}|\dot\ell|\frac{dr}r
 =d\int_{b(r_0)}^\infty|\psi'(t)|\,dt<\infty.
\]
Thus the spherical part of $\mathcal R$ is integrable.

Differentiation at fixed argument followed by evaluation at $w_r$ gives
\begin{equation}
 -(\partial_{\log r}\Phi_r)(w_r)
 =d r^d\{\psi(b)f(u_r)-F(u_r)\}.
 \label{mo:expdefect}
\end{equation}
Increase the lower cutoff $T$ in the estimates so that $f'/f\ge c>0$
there. Keep the original primitive $F$ fixed.
On $\{u_r<T\}$ the right hand side is $O(r^d)$.
On $\{u_r\ge T\}$ use
\[
 |\psi(b)-\psi(u_r)|
 \le\int_{\min\{b,u_r\}}^{\max\{b,u_r\}}|\psi'(t)|\,dt .
\]
For $T\le t\le b$ and $t\ge b$, respectively, we have
\begin{align*}
 \int_{\{T\le u_r\le t\}}r^df(u_r)
 &\le |B_1|r^df(t)\le C e^{-c(b-t)},\\
 \int_{\{u_r\ge t\}}r^df(u_r)
 &\le\frac{\int_{B_1}(r^df(u_r))^2}{r^df(t)}
 \le C e^{-c(t-b)}.
\end{align*}
By Tonelli's theorem,
\[
 \int_{B_1}|(\partial_{\log r}\Phi_r)(w_r)|
 \le Cr^d+C\int_T^\infty e^{-c|t-b|}|\psi'(t)|\,dt.
\]
Since $|\dot b|\to d/\beta>0$,
\[
 \sup_{t\ge T}\int_0^{r_0} e^{-c|t-b(r)|}\frac{dr}r
 \le C\int_{\mathbb R}e^{-c|y|}\,dy<\infty .
\]
A second application of Tonelli proves \eqref{mo:errgoal}.

\emph{The power case.}
Assume \eqref{mo:powBV}. Put $P(t)=tf(t)/F(t)$. By Step~2 and
l'H\^opital's rule,
\[
 \lim_{t\to\infty}P(t)
 =\lim_{t\to\infty}(1+D_f(t))=p+1>2.
\]
Hence $(\log(F(t)/t^2))'=(P(t)-2)/t\ge c/t$ for large $t$.
For small $r$ choose the unique $b=b(r)$ on that tail as follows.
\begin{gather*}
 r^dF(b)/b^2=1/(p+1),\qquad
 W_r=U(X_x+rX)/b,\qquad \Phi_r(z)=r^dF(bz)/b^2,\\
 J_0(z)=z^2/2,\qquad \ell=-\dot b/b=d/(P(b)-2)\longrightarrow\alpha .
\end{gather*}
By definition $r^df(B(r))/B(r)=1$, whereas $r^df(b)/b=P(b)/(p+1)\to1$.
The bound $(\log(f(t)/t))'\ge(a_0-1)/t$ gives
\[
 (a_0-1)\left|\log\frac b{B(r)}\right|
 \le\left|\log\frac{f(b)/b}{f(B(r))/B(r)}\right|\to0 .
\]
Thus $W_r=(B(r)/b)W_{x,r}$. By Steps~3 and 5 and \eqref{mo:sphere},
\[
 \|W_r\|_{H^1(B^+,d\mu)}+\|W_r\|_{L^2(S^+,d\sigma_a)}
  +\|f(u_r)/f(b)\|_{L^2(B_1)}\le C .
\]
Here $f(b)/f(B(r))\to1$ by the preceding ratios. Moreover,
\[
 \int_0^{r_0}|\dot\ell|\,\frac{dr}r
 \le C\int_{b(r_0)}^\infty |P'(t)|\,dt<\infty .
\]
Since $d+2\ell=\ell P(b)$, differentiation gives
\begin{equation}
 -(\partial_{\log r}\Phi_r)(w_r)
 =\frac{\ell}{p+1}\frac{u_r f(u_r)-P(b)F(u_r)}{F(b)} .
 \label{mo:powdefect}
\end{equation}
On $\{u_r<T\}$ this is $O(1/F(b))$. On $\{u_r\ge T\}$ bound it by
\[
 C\frac{F(u_r)}{F(b)}
 \int_{\min\{u_r,b\}}^{\max\{u_r,b\}}|P'(t)|\,dt .
\]
Choose $\epsilon>0$ so small that
$\theta=(p+1+\epsilon)/(p-\epsilon)<2$. Increase $T$ if necessary.
Integrating the bounds for $D_f$ and $P$, we obtain for $z\ge t\ge T$,
\begin{align*}
 (z/t)^{p-\epsilon}\le f(z)/f(t)&\le(z/t)^{p+\epsilon},\\
 (z/t)^{p+1-\epsilon}\le F(z)/F(t)&\le(z/t)^{p+1+\epsilon}.
\end{align*}
Thus for $T\le t\le b$,
\[
 \int_{\{T\le u_r\le t\}}\frac{F(u_r)}{F(b)}
 \le C(t/b)^{p+1-\epsilon}.
\]
For $t\ge b$ we have $F(z)/F(b)\le(f(z)/f(b))^\theta$ on $z\ge t$. Hence
\[
 \int_{\{u_r\ge t\}}\frac{F(u_r)}{F(b)}
 \le\left(\frac{f(t)}{f(b)}\right)^{\theta-2}
 \int_{B_1}\left(\frac{f(u_r)}{f(b)}\right)^2
 \le C(t/b)^{-(p-\epsilon)(2-\theta)} .
\]
Taking $t=b$ in both estimates gives $\int_{B_1}|\Phi_r(w_r)|\le C$.
It follows that $E$ is bounded. By Tonelli,
\[
 \int_{B_1}|(\partial_{\log r}\Phi_r)(w_r)|
 \le \frac C{F(b)}+C\int_T^\infty e^{-c|\log t-\log b|}|P'(t)|\,dt.
\]
Since $-d\log b/d\log r\to\alpha>0$ and $F(b)\ge c b^{p+1-\epsilon}$,
\[
 \int_0^{r_0}\frac{dr}{rF(b(r))}<\infty,\qquad
 \sup_{t\ge T}\int_0^{r_0}e^{-c|\log t-\log b(r)|}\frac{dr}r
 \le C\int_{\mathbb R}e^{-c|y|}\,dy.
\]
This proves \eqref{mo:errgoal}.

\emph{Conclusion at the critical dimension.}
By \eqref{mo:varE} and \eqref{mo:errgoal},
\[
 \widetilde E(r)=E(r)-\int_0^r\mathcal R(t)\,\frac{dt}t
 \quad\text{is bounded},\qquad
 \partial_{\log r}\widetilde E=\mathcal D\ge0\quad\text{a.e.}
\]
The integral form of \eqref{mo:varE} gives local absolute continuity.
Thus $\widetilde E$ is nondecreasing and $\widetilde E(0+)$ exists.
For $r_j\downarrow0$ and $0<A<B$,
\[
 \int_A^B\mathcal D(r_j q)\,\frac{dq}q
 =\widetilde E(Br_j)-\widetilde E(Ar_j)\to0 .
\]
In the exponential case, write $W_{r_j}\to W$ along a subsequence.
The corresponding Step~5 limit is $\beta W+2\log\beta$.
On $S^+$ the expression squared in $\mathcal D(r_jq)$ is
\[
  (X\cdot\nabla W_{r_j})(X)+\ell(r_jq),\qquad X=q\omega.
\]
As $\ell(r_jq)\to d/\beta$ uniformly on $[A,B]$, \eqref{mo:polar} gives
$X\cdot\nabla W+d/\beta=0$ on the half-annulus.
Thus $\beta W+2\log\beta$ is logarithmically homogeneous.
In the power case the limit $W$ equals the Step~5 limit. The expression is
\[
 \frac{b(r_j)}{b(r_jq)}
 (X\cdot\nabla W_{r_j}+\ell(r_jq)W_{r_j})(X),\qquad X=q\omega .
\]
Here $\ell(r_jq)\to\alpha$. Also
\[
 \log\frac{b(r_j)}{b(r_jq)}
 =\int_1^q\ell(r_jt)\,\frac{dt}t\longrightarrow\alpha\log q
\]
uniformly on $[A,B]$. Thus $X\cdot\nabla W+\alpha W=0$.
In both cases we used strong $H^1(d\mu)$ convergence on the half-annulus.

If distinct singular points $x_j$ converged to $x\in\Omega$, take
$r_j=|x_j-x|$ as in Step~8. By \eqref{mo:persist} the Step~5 limit
would be singular on the unit sphere. Its homogeneity contradicts
\eqref{mo:off}. This proves local finiteness.
\end{proof}

\subsection{Explicit stable solutions and sharpness of the dimensions}\label{mo:profiles}
Let $k>d$ and $L_k=(-\Delta_{\mathbb R^k})^s$. We use the sharp fractional
Hardy inequality \cite[Theorem~1.1]{fs} in the normalization
\[
 H_{k,s}\int_{\mathbb R^k}|z|^{-d}\phi^2\le[\phi]^2_{\dot H^s(\mathbb R^k)}
 \qquad(\phi\in C_c^\infty(\mathbb R^k)).
\]
For the unitary Fourier transform, $0<\sigma<k$ gives
\[
 \widehat{|z|^{-\sigma}}(\xi)
 =c(\sigma)|\xi|^{\sigma-k},\qquad
 c(\sigma)=2^{k/2-\sigma}\Gamma((k-\sigma)/2)/\Gamma(\sigma/2).
\]
Indeed insert
$|z|^{-\sigma}=\Gamma(\sigma/2)^{-1}
\int_0^\infty v^{\sigma/2-1}e^{-v|z|^2}\,dv$.
Transform the Gaussian and set $w=|\xi|^2/(4v)$. Both integrals
converge against Schwartz functions by $0<\sigma<k$.
To apply $L_k$, pair the Gaussian representation with $L_k\phi$,
$\phi\in C_c^\infty(\mathbb R^k)$. For $0<\alpha<k-d$ the needed bounds are
\[
 \int |z|^{-\alpha}|L_k\phi(z)|\,dz<\infty,\qquad
 \int |\xi|^{\alpha+d-k}|\widehat\phi(\xi)|\,d\xi<\infty .
\]
The first follows from $|L_k\phi(z)|\le C_\phi(1+|z|)^{-k-d}$.
Thus we may use Plancherel for each Gaussian and integrate in $v$ by Fubini.
We obtain in distributions
\begin{align*}
 L_k|z|^{-\alpha}
 &=\frac{c(\alpha)}{c(\alpha+d)}|z|^{-\alpha-d}
   =K_{k,s}(\alpha)|z|^{-\alpha-d},\\
 L_k(-d\log|z|)
 &=d\lim_{\alpha\downarrow0}\frac{K_{k,s}(\alpha)}\alpha\,|z|^{-d}
   =A_{k,s}|z|^{-d}.
\end{align*}
For the second identity use $\Gamma(t)\sim1/t$ at zero and
$L_k1=0$. For $0<\alpha\le\alpha_0<k-d$ the difference quotient on the left
is bounded before applying $L_k$ by $(1+|z|^{-\alpha_0})|\log|z||$.
For a compactly supported smooth test, $|L_k\phi(z)|\le C_\phi(1+|z|)^{-k-d}$.
This justifies passage to the limit.

Both profiles in the table therefore satisfy $L_k u_*=f(u_*)$.
\[
\begin{array}{c|c|c}
 f(t)&u_*(z)&f'(u_*(z))\\ \hline
 e^t&-d\log|z|+\log A_{k,s}&A_{k,s}|z|^{-d}\\
 (t_+)^p&K_{k,s}(\alpha)^{1/(p-1)}|z|^{-\alpha}
  &pK_{k,s}(\alpha)|z|^{-d}
\end{array}
\]
In the power case take $\alpha=d/(p-1)$ and $k>d+2\alpha$.
In both cases $f(u_*),f'(u_*)\in L^1_{\rm loc}$ and $u_*\in L^2_{\rm loc}$.
We check the interaction energy near zero. Put
\[
 A_j=\{2^{-j-1}<|z|<2^{-j}\},\qquad
 I_{j,l}=\int_{A_j}\int_{A_l}
 \frac{|u_*(z)-u_*(y)|^2}{|z-y|^{k+d}}\,dy\,dz .
\]
For $l=j,j+1$ rescale both variables by $2^{-j}$.
The rescaled profiles on $1/4<|z|<1$ are Lipschitz, after subtracting
a constant in the logarithmic case or dividing by $2^{j\alpha}$ in the power case.
Since $\int_0^1 r^{1-d}\,dr<\infty$, we get
\[
 I_{j,j}+I_{j,j+1}\le
 \begin{cases}
 C2^{-j(k-d)},&\text{logarithm},\\
 C2^{-j(k-d-2\alpha)},&\text{power}.
 \end{cases}
\]
For $l=j+m$, $m\ge2$, we have $|z-y|\ge2^{-j-2}$.
Bound the difference by $C(1+m)$ or $C2^{(j+m)\alpha}$, respectively. Thus
\[
 I_{j,j+m}\le
 \begin{cases}
 C2^{-j(k-d)}2^{-mk}(1+m)^2,&\text{logarithm},\\
 C2^{-j(k-d-2\alpha)}2^{-m(k-2\alpha)},&\text{power}.
 \end{cases}
\]
These bounds are summable for $j\ge0$. Away from zero use local smoothness.
For the far part observe that $\int_{|z|>1}|u_*|^2|z|^{-k-d}\,dz<\infty$.

By sharpness in Hardy's inequality the two stability conditions are exactly
\[
 A_{k,s}\le H_{k,s},\qquad pK_{k,s}(\alpha)\le H_{k,s}.
\]
See also \cite{ddw} for the power criterion.
Take $k=m_s$ or $k=N_{s,p}$, respectively, and $n\ge k$.
Put $v(z,y)=u_*(z)$ on $\mathbb R^k\times\mathbb R^{n-k}$.
Integrating the kernels in the extra variables gives
\[
 \int_{\mathbb R^{n-k}}P^{(n)}_{s,t}(z,y)\,dy=P^{(k)}_{s,t}(z),\qquad
 \int_{\mathbb R^{n-k}}(|z|^2+|y|^2)^{-(n+d)/2}\,dy=C|z|^{-k-d}
\]
when $n>k$. These identities give the equation and finite energy on bounded balls.
For the latter, by symmetry put one point in the ball and integrate first in
the free coordinates of the other point. Slicing and Plancherel give stability, since
\[
 \int_{\mathbb R^n}f'(v)\phi^2
 \le\iint |\xi|^d|\widehat\phi(\xi,\eta)|^2\,d\xi\,d\eta
 \le [\phi]^2_{\dot H^s(\mathbb R^n)}.
\]
Thus $\Sigma(v)=\{0\}\times\mathbb R^{n-k}$ and
$\dim_{\mathcal H}\Sigma(v)=n-k$. This proves sharpness over each class
containing the corresponding pure model. In dimension $k$, for
$f'(u_*)=C_*|z|^{-d}$ the density in Theorem~\ref{thm:eps} is
\[
 r^{d-k}\int_{B_r}f'(u_*)=\frac{|\mathbb S^{k-1}|C_*}{k-d}>0 .
\]

\subsection{A Hardy test for homogeneous power solutions}

Here is the energy argument used in Step~8. It gives the necessary inequality
of \cite[Theorem~5.1]{ddw} in the nonnegative case.

\begin{lemma}\label{mo:radial}
Let $p>1$, $\alpha=d/(p-1)$ and $k>d+2\alpha$.
Suppose that $w\ge0$ is a nonzero stable entire energy solution of
$L_kw=w^p$, that $w^p\in L^2_{\rm loc}$, and that
\[
 w(x)=|x|^{-\alpha}\psi(x/|x|)\qquad\text{a.e.}
\]
Then $pK_{k,s}(\alpha)\le H_{k,s}$.
\end{lemma}
\begin{proof}
Write $b(x)=|x|^{-\alpha}$, $K=K_{k,s}(\alpha)$ and
$M_q=\fint_{\mathbb S^{k-1}}\psi^q$.
We have $0<M_q<\infty$ for $1\le q\le 2p$, by integration on an annulus.
Section~\ref{mo:profiles} gives
\[
 L_kb=K|x|^{-d}b=K b^p .
\]
Average the equation of $w$ over $O(k)$ with Haar probability $dR$.
The pairings are integrable by local integrability and the weighted tail.
Rotation invariance gives
\[
 M_1 L_kb=M_p b^p,\qquad M_p=K M_1 .
\]
For independent uniform points $\theta,\omega$ on the sphere, let
$X=\psi(\theta)$ and $Y=\psi(\omega)$. Then
\[
 2(M_1M_{p+1}-M_2M_p)
 =\mathbb E\big[XY(X-Y)(X^{p-1}-Y^{p-1})\big]\ge0 .
\]
Thus $M_{p+1}\ge K M_2$.

Fix a radial $\eta\in C_c^\infty(\mathbb R^k\setminus\{0\})$.
Test stability with $w\eta$ and the equation with $w\eta^2$.
These tests belong to $H^s$ and have compact support away from zero.
Mollify in a fixed annulus. Use Fatou for stability and
$w^p\in L^2_{\rm loc}$ for the equation. Subtraction gives
\begin{align*}
 (p-1)\int w^{p+1}\eta^2
 &\le [w\eta]_{\dot H^s}^2-\mathcal E(w,w\eta^2)\\
 &=\frac{c_{k,s}}2\iint
 \frac{w(x)w(y)(\eta(x)-\eta(y))^2}{|x-y|^{k+d}}\,dx\,dy
 =:I(w).
\end{align*}
By Cauchy--Schwarz,
\[
 \int_{O(k)}w(Rx)w(Ry)\,dR
 \le M_2 b(x)b(y)\qquad\text{for a.e. }x,y .
\]
Since $\eta$ is radial, Tonelli gives $I(w)\le M_2 I(b)$.
Set $D_\eta=\int |x|^{-d}b^2\eta^2$. We obtain
\begin{align*}
 (p-1)K M_2D_\eta
 &\le(p-1)M_{p+1}D_\eta=(p-1)\int w^{p+1}\eta^2\\
 &\le M_2 I(b)
 =M_2\big([b\eta]_{\dot H^s}^2-KD_\eta\big).
\end{align*}
Cancel $M_2>0$. As $b\eta$ ranges over all radial smooth tests
supported in compact annuli, we have proved
\[
 pK\int |x|^{-d}\phi^2\le [\phi]^2_{\dot H^s}
 \quad\text{for each such }\phi .
\]

We check that this test class gives the full Hardy constant.
First let $\varphi\in C_c^\infty(\mathbb R^k\setminus\{0\})$ and set
$\phi(x)=\big(\int_{O(k)}\varphi(Rx)^2\,dR\big)^{1/2}$.
The reverse triangle inequality in $L^2(O(k))$ gives
\[
 |\phi(x)-\phi(y)|^2\le
 \int_{O(k)}|\varphi(Rx)-\varphi(Ry)|^2\,dR .
\]
Hence $[\phi]_{\dot H^s}\le[\varphi]_{\dot H^s}$ and
$\int |x|^{-d}\phi^2=\int |x|^{-d}\varphi^2$.
Radial mollification in a slightly larger annulus permits the test $\phi$.
Thus the bound holds for $\varphi$.

Finally, for arbitrary $\varphi\in C_c^\infty(\mathbb R^k)$ choose
$\chi\in C_c^\infty(B_2)$ equal to one on $B_1$.
Let $e_\epsilon=\varphi\chi(\cdot/\epsilon)$. For $0<\epsilon<1$,
\[
 \begin{aligned}
 &[e_\epsilon]^2_{\dot H^s}+\int |x|^{-d}e_\epsilon^2\\
 &\qquad=\epsilon^{k-d}\left(
  [\varphi(\epsilon\,\cdot)\chi]^2_{\dot H^s}
  +\int |x|^{-d}\varphi(\epsilon x)^2\chi(x)^2\,dx\right)
 \le C\epsilon^{k-d}.
 \end{aligned}
\]
Here the rescaled products have fixed compact support and bounded $C^1$ norm.
Test with $\varphi-e_\epsilon$ and let $\epsilon\downarrow0$.
Sharpness of $H_{k,s}$ now gives $pK\le H_{k,s}$.
\end{proof}

\subsection{Thresholds for the half-Laplacian and examples of reactions}\label{mo:half}
For $s=1/2$ write $x=(k-1)/4$ and $G(y)=\Gamma(y+1/2)/\Gamma(y)$.
The three constants are
\[
 H_{k,1/2}=2G(x)^2,\quad A_{k,1/2}=\sqrt\pi\,G(2x),\quad
 2K_{k,1/2}(1)=4G(2x-1/2)/\sqrt\pi.
\]
Here the last formula concerns $p=2$. For clarity we give rational bounds
sufficient to compare the constants. By strict log-convexity,
$G(y)^2<y$ for $y>0$. Use $G(y)G(y+1/2)=y$ for the lower bound.
With $P_N(y)=\prod_{i=0}^{N-1}((y+i)/(y+i+1/2))^2$ this yields
\[
 \frac{(y+N)^2}{y+N+1/2}P_N(y)<G(y)^2<(y+N)P_N(y).
\]
This follows by iterating $G(y)=yG(y+1)/(y+1/2)$.
Use $N=128$ and $3.14159<\pi<3.14160$. Substitution in
$\pi G(2x)^2/(4G(x)^4)$ and $4G(2x-1/2)^2/(\pi G(x)^4)$ gives
\[
 \begin{array}{c|c|c}
 &\text{smaller admissible dimensions}&\text{first stable dimension}\\ \hline
 A/H&2\le k\le8,\quad A/H>1.04& k=9,\quad 0.96<A/H<0.99\\
 2K/H&4\le k\le11,\quad 2K/H>1.02& k=12,\quad 0.97<2K/H<0.99 .
 \end{array}
\]
In particular $m_{1/2}=9$ and $N_{1/2,2}=12$.

For $f(t)=\exp(e^t)$ we have
$1-ff''/(f')^2=(f/f')'=-e^{-t}$. Thus the second limit in \eqref{mo:exp-cond} holds.
Since $f'/f=e^t$, the local finiteness assertion of Theorem~\ref{mo:main}(ii)
does not apply to this example.
We give two examples satisfying the respective variation assumptions.
Allow $\gamma\in\mathbb R$. Each prescribed tail can be extended from a large
$t_0$ by setting
\[
 f(t)=f(t_0)\exp\left(\frac{f'(t_0)}{f(t_0)}(t-t_0)\right),\qquad t<t_0 .
\]
This preserves $C^1$ regularity, positivity, monotonicity and convexity.

For $f(t)=e^{\beta t}t^\gamma$, $\beta>0$, let $L_0=f'/f=\beta+\gamma/t$.
Integrating $(f/L_0)'=f-fL_0'/L_0^2$ gives
\[
 \left|\frac Ff-\frac1{L_0}\right|(t)
 \le \frac C{f(t)}
 \left(1+\int_{t_0}^t f(z)z^{-2}\,dz\right)
 \le C\left(\frac{1+f(t/2)}{f(t)}+\frac{F(t)}{t^2f(t)}\right)
 \le Ct^{-2}.
\]
Here $L_0\ge\beta/2$ on the tail and $F/f$ is bounded.
Thus $(F/f)'=1-L_0 F/f=O(t^{-2})$, proving \eqref{mo:expBV}.

For $f(t)=t^p(\log t)^\gamma$, $p>1$, set
$L_0=1+D_f=p+1+\gamma/\log t$. Then
\[
 (tf/L_0)'=f-tfL_0'/L_0^2,\qquad
 |tL_0'|\le C(\log t)^{-2},\qquad F(t)\asymp tf(t).
\]
Integration from $t_0$ to $t$, splitting the error at $\sqrt t$, gives
\[
 \left|1-\frac{tf(t)}{L_0(t)F(t)}\right|
 \le C\left(\frac{1+F(\sqrt t)}{F(t)}+(\log t)^{-2}\right)
 \le C(\log t)^{-2}.
\]
Consequently
\[
 P-L_0=O((\log t)^{-2}),\qquad
 tP'=P(L_0-P),\qquad |P'|\le C/(t(\log t)^2).
\]
This verifies \eqref{mo:powBV}.

\subsection{Power behavior along intervals of heights}
\begin{theorem}[Power growth on a sequence of intervals]\label{mo:windows}
Let $u$ be a stable energy solution with $S=+\infty$.
Assume that $f>0$ on a right half-line and that, on this half-line,
\[
 1<a_0\le D_f(t)=tf'(t)/f(t)\le b_0<\infty .
\]
Suppose that for some $p>1$ and some $T_j,L_j\to\infty$,
\[
 T_j^{1/L_j}\longrightarrow\infty,\qquad
 \sup_{T_j^{1/L_j}\le t\le T_j^{L_j}}|D_f(t)-p|\longrightarrow0.
\]
Then $\Sigma=\varnothing$ for $n<N_{s,p}$ and
$\dim_{\mathcal H}\Sigma\le n-N_{s,p}$ for $n\ge N_{s,p}$.
\end{theorem}
\begin{proof}
For $n=1$ use Step~1 in the proof of Theorem~\ref{mo:main}. Let $n\ge2$.
Integrating $a_0\le D_f\le b_0$ gives \eqref{mo:potter}.
Thus the estimates \eqref{mo:powscale}, \eqref{mo:powmean} and
\eqref{mo:powtail} of Step~3 hold at all small radii.
We prove convergence of the rescaled reactions only on the following intervals.
Restrict $r$ by
\[
 T_j^{1/\sqrt{L_j}}\le B(r)\le T_j^{\sqrt{L_j}} .
\]
Since $f(t)/t$ is eventually strictly increasing, this is equivalent to
$A_j\le\log(1/r)\le C_j$. More precisely,
\[
 \begin{gathered}
 d\log(1/r)=\log(f(B(r))/B(r)),\\
 (a_0-1)\log t-O(1)\le\log(f(t)/t)\le (b_0-1)\log t+O(1).
 \end{gathered}
\]
It follows that
$A_j\asymp(\log T_j)/\sqrt{L_j}\to\infty$ and
$C_j\asymp\sqrt{L_j}\log T_j$. In particular $C_j/A_j\to\infty$.

For every $0<a<b<\infty$ and large $j$,
\[
 T_j^{1/L_j}\le B(r)\min(1,a)\le B(r)\max(1,b)\le T_j^{L_j}.
\]
Thus, uniformly for $a\le z\le b$ and all these radii,
\[
 \log\frac{f(B(r)z)}{f(B(r))}
 =\int_1^z D_f(B(r)y)\,\frac{dy}y\longrightarrow p\log z.
\]
The derivative converges by the same bound on $D_f$. On $z\le a$ both the
function and its derivative are nonnegative and bounded by their respective
values at $a$. Let $a\downarrow0$. This gives
$g_r\to(z_+)^p$ in $C^1_{\rm loc}(\mathbb R)$ along the indicated radii.
Consequently Step~5 gives entire pure power limits and \eqref{mo:persist}.
For $n<N_{s,p}$ a singular center would yield a singular limit, contrary to Step~8.

Suppose $n\ge N_{s,p}$. Fix $h>n-N_{s,p}$ and a compact $K\subset\Omega$.
Put $E=\Sigma\cap K$. We claim that some $\sigma\in(0,1/2)$ and $j_0$
have the following property. For $j\ge j_0$, $A_j\le\log(1/r)\le C_j$
and $x\in E$, there is a finite cover
\begin{equation}
 E\cap B_r(x)\subset\bigcup_i B_{r_i}(x_i),\quad x_i\in E,\quad
 \sigma r\le r_i\le r/2,\qquad\sum_i r_i^h\le r^h/2 .
 \label{mo:windowcover}
\end{equation}
Otherwise take counterexamples with $\sigma_l\downarrow0$, $j_l\to\infty$,
centers $x_l$ and radii $r_l$. Pass to a limit as above.
By Step~8 its singular set has zero $\mathcal H^h$ measure.
Cover its compact part in $\overline B_1$ by finitely many open balls
with radii $\rho_i<1/4$ and $\sum_i\rho_i^h<2^{-h-1}$.
By \eqref{mo:persist} these cover $((E-x_l)/r_l)\cap B_1$ for large $l$.
Discard each ball missing this set. Recenter each remaining ball in this
set and double its radius. Eventually $\sigma_l<\min_i 2\rho_i$.
Rescaling back gives \eqref{mo:windowcover}, a contradiction.

A maximal $(e^{-A_j}/2)$-separated subset of $E$ yields a cover by
at most $C_K e^{nA_j}$ balls of radius $e^{-A_j}$ centered in $E$.
Iterate \eqref{mo:windowcover}
$m_j=\lfloor(C_j-A_j)/|\log\sigma|\rfloor$ times.
Every radius at generation $l\le m_j$ belongs to
$[\sigma^l e^{-A_j},2^{-l}e^{-A_j}]\subset[e^{-C_j},e^{-A_j}]$.
The final radii satisfy
\[
 \max_i r_i\le 2^{-m_j}e^{-A_j}\to0,\qquad
 \sum_i r_i^h\le C_K e^{(n-h)A_j}2^{-m_j}\to0
\]
since $m_j/A_j\to\infty$. Thus $\mathcal H^h(E)=0$.
Exhaust $\Omega$ by compact sets and let $h\downarrow n-N_{s,p}$.
\end{proof}

\medskip

\medskip
\noindent\textit{Use of AI tools.}
The original ideas and proof strategies are due to the authors.
Building on these ideas, OpenAI's ChatGPT was used to assist
in developing and checking the proofs, improving the English
and preparing the \LaTeX{} source.
The authors take full responsibility for the content of this paper.

\end{document}